\documentclass[a4paper,fleqn]{cas-sc}

\usepackage[numbers,sort&compress]{natbib}
\usepackage{amsmath,amssymb,amsfonts,mathtools}
\usepackage{amsthm}
\newtheorem{proposition}{Proposition}
\usepackage{booktabs}
\usepackage{multirow}
\usepackage{subcaption}
\usepackage{algorithm}
\usepackage{algpseudocode}
\usepackage{tikz}
\usetikzlibrary{arrows.meta,positioning,calc,fit,backgrounds}

\newcommand{\Rbb}{\mathbb{R}}
\newcommand{\qv}{\boldsymbol{q}}              
\newcommand{\av}{\boldsymbol{a}}              
\newcommand{\Phimat}{\boldsymbol{\Phi}}       
\newcommand{\Ohat}{\widehat{\boldsymbol{O}}}  
\newcommand{\dvec}{\boldsymbol{d}}            
\newcommand{\Tmat}{\boldsymbol{T}}            
\newcommand{\Hmat}{\boldsymbol{H}}            
\newcommand{\Pmat}{\boldsymbol{P}}            
\newcommand{\Lmat}{\boldsymbol{L}}            
\newcommand{\Cmat}{\boldsymbol{C}}            
\newcommand{\Gmat}{\boldsymbol{G}}            
\newcommand{\fv}{\boldsymbol{f}}
\newcommand{\zv}{\boldsymbol{z}}
\newcommand{\Old}{\mathrm{old}}
\newcommand{\New}{\mathrm{new}}
\newcommand{\Trans}{^{\top}}

\begin{document}
\let\WriteBookmarks\relax

\shorttitle{Adaptive operator inference via transport of learned dynamics across evolving subspaces}
\shortauthors{Hedayat et al.}

\title[mode = title]{Adaptive operator inference via transport of learned dynamics across evolving subspaces}

\author[1,3]{Amirpasha Hedayat}[orcid=0009-0001-5229-9396]
\cormark[1]
\ead{ahedayat@umich.edu}
\affiliation[1]{organization={Department of Aerospace Engineering, University of Michigan},
                city={Ann Arbor}, state={MI}, country={USA}}

\author[2,3]{Laura Balzano}[orcid=0000-0003-2914-123X]
\ead{girasole@umich.edu}
\affiliation[2]{organization={Department of Electrical Engineering and Computer Science,
                University of Michigan},
                city={Ann Arbor}, state={MI}, country={USA}}
\affiliation[3]{organization={Michigan Institute for Computational Discovery \& Engineering,
                University of Michigan},
                city={Ann Arbor}, state={MI}, country={USA}}

\author[1,3]{Karthik Duraisamy}[orcid=0000-0002-3519-8147]
\ead{kdur@umich.edu}

\cortext[1]{Corresponding author}

\begin{abstract}
Operator inference (OpInf) is a procedure to construct reduced-order models by learning low-dimensional
polynomial operators directly from data. An appealing aspect of this method is that it is non-intrusive in the sense that explicit high-fidelity operators are not needed to construct the corresponding low-dimensional operators. Like other \emph{static} surrogates, however, an OpInf model is
predictive only while the dynamics remain within the regime represented by its offline training
data. We develop an \emph{adaptive} OpInf framework in which the reduced subspace and the
learned dynamics are co-adapted online from occasional correction signals. We identify the
transport of the learned operator and its regression memory across evolving subspaces as the
central challenge, since naive transport can lead to severe amplification and divergence when the reduced
subspace changes substantially. We derive two transport rules that differ in what they
project onto the updated subspace: the \emph{orthogonal}
rule projects the accumulated regression data directly, whereas the
\emph{oblique} rule projects the learned dynamics themselves
and transports the regression memory accordingly. We show that the latter is substantially more robust under large subspace changes. A
square-root realization of recursive least squares further improves numerical robustness during
repeated transport and updating of the regression memory. Across a
variety of nonlinear partial differential equations, our adaptive OpInf framework improves trajectory
accuracy over static OpInf by one to two orders of magnitude, enabling accurate
prediction far beyond the offline training window. We further show that a static model given the same full-order training budget still falls well short
of the adaptive model, demonstrating that the gain comes from online adaptation,
not simply from having more data. We then extend the framework to a
digital twin setting by replacing full-order corrections with noisy sparse sensor measurements,
where we show adaptation remains effective with only a handful of sensors when their locations
change over time.
\end{abstract}


\maketitle

\section{Introduction}\label{sec:intro}

High-fidelity simulation of large-scale nonlinear systems is central to modern computational
science, but its cost often prevents it from being used inside workflows that require many
solves, such as design optimization, uncertainty quantification, control
\citep{benner2015survey,peherstorfer2018survey}, and real-time decision making in digital twins
\citep{niederer2021scaling,nasem2024foundational}. Projection-based reduced-order models (ROMs) \citep{benner2015survey,antoulas2020interpolatory,
rowley2017model} address this by restricting the
dynamics to a low-dimensional subspace, typically obtained by proper orthogonal
decomposition (POD) of a set of training snapshots \citep{lumley1967structure,
sirovich1987turbulence,holmes1996turbulence}, and then evolving a small system of equations in
place of the original one.

ROMs can naturally be classified into intrusive and non-intrusive formulations. An intrusive ROM obtains its reduced
dynamics by projecting the governing equations, through Galerkin or
Petrov--Galerkin projections \citep{carlberg2011efficient,carlberg2017galerkin}, and therefore
requires direct access to the full-order residual, its Jacobian, and usually a hyper-reduction
mechanism such as the discrete empirical interpolation method (DEIM) \citep{chaturantabut2010nonlinear}. That
access is exactly what is unavailable for commercial or legacy solvers, for coupled multiphysics
codes maintained by different groups, and for systems known only through measurements. A
non-intrusive ROM instead learns the reduced model from data alone
\citep{schmid2010dynamic,hesthaven2018non,xu2020multi,rezaian2023data}, so it can be built
around any solver that can be run and sampled. Intrusive models are frequently the more
accurate of the two when they can be constructed at all, since they inherit the structure of the
governing equations, but the non-intrusive route applies far more broadly.
Among non-intrusive approaches, operator inference (OpInf)
\citep{peherstorfer2016data,kramer2020operator,kramer2024learning} is particularly appealing because it retains the
polynomial structure of many governing equations and reduces model identification to a
regularized linear least-squares problem, with a closed-form solution and no iterative training.
OpInf has been applied to combustion \citep{mcquarrie2021data,swischuk2020learning}, to problems
requiring variable transformations \citep{qian2020lift}, to parametric settings
\citep{mcquarrie2023nonintrusive}, and to
quadratic manifolds \citep{geelen2023operator}.

Whatever the formulation, most ROMs are built and deployed statically. An offline stage collects
snapshots over a prescribed window, extracts a subspace, identifies the reduced dynamics in it,
and then freezes the model for online use. This mirrors the usual machine learning paradigm and
inherits its central limitation, namely that the model is predictive only while the trajectory
stays in distribution with respect to the training manifold. Static ROMs therefore behave as
interpolators rather than predictors, and their accuracy degrades quickly once the dynamics
leave the training regime \citep{hedayat2026nitrom,huang2023predictive}. The difficulty is
acute for advection-dominated, shock-dominated, and reacting flows, whose slowly decaying
Kolmogorov $N$-width means that no fixed low-dimensional subspace can represent the whole
trajectory efficiently \citep{peherstorfer2022breaking}. One response is to replace the linear
trial subspace altogether, for example through deep convolutional autoencoders \citep{lee2020model} or
quadratic manifolds \citep{geelen2023operator}, which enriches the representation but still leaves it
fixed after training.

A large body of work has sought to restore predictive capability beyond the training regime.
Adaptive model reduction is the direction we pursue here, in which the subspace and the reduced
operators are updated online as the simulation proceeds. Early adaptive schemes interpolated
between bases computed at different parameter values \citep{amsallem2008interpolation} or switched
between local bases tailored to different regions of the solution space
\citep{amsallem2012nonlinear}, an idea later extended to the
hyper-reduction stage \citep{peherstorfer2014localized}. Truly online formulations were
developed by Peherstorfer and collaborators through adaptive DEIM
\citep{peherstorfer2015online} and its
transport-dominated successor \citep{peherstorfer2020model}, with related developments including
lookahead data-gathering \citep{singh2023lookahead}, rank-one adaptive sampling for chaotic
reacting flows \citep{huang2023predictive}, feature-guided sampling
\citep{mohaghegh2026feature}, geometric subspace updates \citep{zimmermann2018geometric}, basis
refinement and sieving \citep{carlberg2015adaptive,etter2020online}, time-dependent bases
\citep{ramezanian2021fly,jung2025accelerating}, hybrid snapshot strategies
\citep{zucatti2024adaptive}, and on-the-fly reduction for optimization
\citep{yano2021globally}. More recently, history-aware adaptive ROMs based on the incremental singular value decomposition (iSVD)
were introduced in \citep{hedayat2026history}, demonstrating long-horizon prediction from a
negligible offline training window on a stiff nonlinear system. In-span learning \citep{hedayat2026inspan} subsequently showed that a ROM can also be adapted using its own predictions.
The essential point about these adaptive ROMs is that they are almost entirely intrusive.
In an intrusive ROM the reduced operators are functions of the basis $\Phimat$, so replacing
$\Phimat^{\Old}$ by $\Phimat^{\New}$ rebuilds the reduced dynamics automatically and adaptation
reduces to the single problem of updating the subspace. Nothing of the sort happens in a
non-intrusive ROM. The reduced operator is learned, not projected, so it does not follow the
basis anywhere; after a basis update it is still expressed in coordinates that no longer mean
what they meant, and it must be updated by a separate mechanism. Adaptive non-intrusive model
reduction therefore has to solve two coupled problems rather than one, and this is the gap the
present work addresses.

Attempts at non-intrusive adaptivity remain comparatively few and mostly partial. Dynamic
data-driven ROMs \citep{peherstorfer2015dynamic} update a POD basis and the reduced operators of a
steady linear problem directly from sensor data, but still rely on the full-order matrices of the
initial configuration. Recursive dynamic mode decomposition \citep{bouhamdan2023tracking} tracks a
POD basis together with a linear model, and other works update the basis and a latent
regression model separately from online data \citep{tang2025systematic,tiba2026online}. Geelen and
Willcox \citep{geelen2022localized} train several local OpInf models offline and switch between
them online with a classifier, so the adaptation mechanism selects among pretrained operators
rather than updating them online. Aretz and Willcox \citep{aretz2025nested} exploit hierarchical
structure in the reduced space to enable efficient offline updates and warm-started refinement of
learned operators. Mondal, Tezaur and Gruber \citep{mondal2026adaptive} trained a reinforcement-learning policy to assign either a
full-order solver or a pretrained OpInf ROM to each subdomain, so the reduced operators themselves remain fixed. Earlier work formalized the adaptive non-intrusive problem \citep{hedayat2026nitrom} and proposed three
formulations, namely a sequential-refit adaptive OpInf, a manifold-optimization approach
built on NiTROM \citep{padovan2024data}, and a hybrid of both, which established feasibility while
leaving the mechanics of online operator updating largely open. A closely related recent
development is streaming operator inference \citep{koike2026streaming}, and the distinction from
the present work is worth stating precisely because the ingredients look similar. That work
targets the situation in which the training data are too large to hold in memory, and it
combines an iSVD with recursive least squares (RLS) so that an OpInf model can be
identified from sequentially arriving snapshots. The recursive operator updates there
commence after the incremental basis construction has completed, so the operators are learned in
a basis that is no longer changing. The goal is memory-efficient identification from streaming
data, not adaptation during prediction, and because the two stages are sequential the difficulty
that dominates the present paper never arises.

If the basis is tracked and the operator is learned at the
same time, then every regression quantity accumulated so far (i.e., the operator itself and whatever
statistical memory supports it) is attached to a set of coordinates that the next basis update
will change. Carrying that information forward requires a transport rule, and we investigate two choices,
which we call \emph{orthogonal} and \emph{oblique} transport. The first follows from asking how the previously
observed regression data would be expressed after the basis change, and the second from asking
how the previously learned dynamics should be represented in the new subspace. For linear dynamics, the two coincide
when the basis merely rotates within the same subspace and differ as soon as the subspace itself
moves, at which point the first rule involves a pseudo-inverse of the transition matrix between the
old and new bases and can
amplify the transported quantities severely. After transport, newly acquired correction
data, obtained either from a high-fidelity solver or from sensors, are assimilated into the model through
an RLS module. We show that a square-root variant of RLS is
numerically more stable than the direct form under repeated transport and updating.
To the best of our knowledge, this yields the first adaptive OpInf framework
in which the basis and the learned dynamics are co-adapted recursively at every adaptation event,
without refitting over a stored window of full-order data.

We now remark on how the resulting model should be understood. A static surrogate is
extremely fast and, in the regimes considered here, not accurate. On the other hand, a high-fidelity solver is
accurate but expensive. The adaptive models developed in this work sit deliberately between the two.
They evolve reduced dynamics for most of the simulation but interact with the governing
equations occasionally, once every $z_s$ steps, in order to re-align themselves with the
dynamics as these evolve. They are therefore slower than a frozen surrogate and faster than the
solver, and the useful way to read our results is as \emph{solver acceleration} rather than as
conventional reduced-order modeling. The exception is the digital twin configuration, where the
correction comes from measurements and no solve is performed online at all; there the framework
does act as a genuine fast surrogate.

We assess the framework on five nonlinear partial differential equations spanning advection,
reaction, and buoyancy-driven convection, using two different full-order correction sources. We
also give static OpInf the same total number of full-order snapshots that the adaptive model uses
offline and online, and find that the extra data barely helps it, because snapshots from the
start of a trajectory do not span the states the solution reaches later. We
then take a benchmark problem from the operator inference literature, shorten the offline
window until the static model fails, and measure what adaptation recovers.
Finally, we replace the numerical correction by noisy readings from a
sparse sensor array, which places the method in a digital
twin setting \citep{niederer2021scaling,kapteyn2021probabilistic}.
An open-source implementation of the framework, together with notebooks that reproduce the
main results of this paper, is available at \url{https://github.com/APHedayat/adaptive-opinf}.

The remainder of the paper is organized as follows. Section~\ref{sec:static} sets up the
full-order model and static OpInf. Section~\ref{sec:adaptive} develops the adaptive
framework and contains the main technical content, namely the correction signal, the basis
update, and the operator adaptation.
Section~\ref{sec:algorithm} states the complete algorithm and analyzes its computational cost.
Section~\ref{sec:results} presents the results, and Section~\ref{sec:conclusions}
closes with a discussion of what the results establish and what remains open. Six appendices provide additional methodological details,
theoretical analysis, test-case specifications, and extensive ablation studies.

\section{Full-order model and static operator inference}\label{sec:static}

\subsection{Full-order model}\label{ssec:fom}

Consider a high-dimensional dynamical system with state $\qv(t)\in\Rbb^{N}$ and, where present,
a prescribed input $\boldsymbol{u}(t)\in\Rbb^{m}$, governed by
$\dot{\qv}=\boldsymbol{f}(\qv,\boldsymbol{u})$, where $\boldsymbol{f}$ arises from the spatial
discretization of a system of partial differential equations. After time discretization with
step $\Delta t$ we write the full-order model (FOM) as
\begin{equation}
    \qv_{k+1}=\mathcal{F}_{\Delta t}(\qv_k;\boldsymbol{u}_k),
    \label{eq:fom}
\end{equation}
where $\mathcal{F}_{\Delta t}$ denotes the discrete flow map over one step.
For high-dimensional and complex systems, repeatedly advancing the state through \eqref{eq:fom}
can be computationally expensive.
A ROM seeks a low-dimensional representation $\qv_k\approx\Phimat\av_k$ instead, with the
basis $\Phimat\in\Rbb^{N\times r}$ having orthonormal columns, $\av_k\in\Rbb^{r}$, and $r\ll N$. The
basis is built from an initial set of FOM snapshots, usually through POD, and therefore represents the dynamical regime contained in those snapshots and
little else.

\subsection{Operator inference}\label{ssec:opinf}

Operator inference postulates a polynomial form for the reduced dynamics and identifies its
operators from data. We use the discrete formulation throughout, in which the model
approximates the reduced flow map directly,
\begin{equation}
    \av_{k+1}\approx\Ohat\,\dvec(\av_k,\boldsymbol{u}_k),
    \qquad
    \Ohat\in\Rbb^{r\times d},
    \label{eq:opinf}
\end{equation}
where $\dvec$ is a prescribed feature map and $\Ohat$ collects the learned operators. We
state the model for a general polynomial degree, since the adaptation machinery developed later
does not depend on that choice. Let $\av^{(p)}\in\Rbb^{d_p}$ denote the vector of
\emph{distinct} monomials of degree $p$ in the entries of $\av$, so that
$\av^{(1)}=\av$, $\av^{(2)}=\av\,\widehat{\otimes}\,\av$ (the compressed Kronecker square), and
\begin{equation}
    d_p:=\binom{r+p-1}{p},
    \qquad
    \dvec(\av,\boldsymbol{u})
    :=
    \big[\,1\,;\;\av^{(1)}\,;\;\av^{(2)}\,;\;\ldots\,;\;\av^{(\ell)}\,;\;\boldsymbol{u}\,\big],
    \qquad
    d=1+\sum_{p=1}^{\ell}d_p+m ,
    \label{eq:features}
\end{equation}
for a model of degree $\ell$ with $m$ inputs. Partitioning $\Ohat$ according to these feature blocks gives
$\Ohat=[\widehat{\boldsymbol{c}}\;\widehat{\boldsymbol{A}}_1\;\widehat{\boldsymbol{A}}_2
\,\cdots\,\widehat{\boldsymbol{A}}_{\ell}\;\widehat{\boldsymbol{B}}]$, with a constant term,
one operator block per polynomial degree, and an input block. Two specializations are of main interest in
this paper. Setting $\ell=1$ and $m=0$ gives the linear-affine autonomous model
$\dvec(\av)=[1;\av]$ with $d=1+r$ and
$\Ohat=[\widehat{\boldsymbol{c}}\;\widehat{\boldsymbol{A}}_1]$, which is what the five
solver-acceleration problems of Section~\ref{ssec:acceleration} use. Setting $\ell=2$ and $m=1$
gives a quadratic model with one input, $d=1+r+\tfrac{1}{2}r(r+1)+1$, which the
FitzHugh--Nagumo study of Section~\ref{ssec:fhn} requires. Everything below is written for the
general case of arbitrary $\ell$ and $m$, and therefore covers both aforementioned settings.

Given reduced training pairs $(\av_j,\av_{j+1})$ obtained by projecting the initial FOM
snapshots onto the initial basis, with the corresponding inputs $\boldsymbol{u}_j$, let the rows of $\boldsymbol{D}$
contain $\dvec(\av_j,\boldsymbol{u}_j)\Trans$ and the rows of $\boldsymbol{Z}$ contain
$\av_{j+1}\Trans$. The initial model follows from the regularized least-squares problem
\begin{equation}
    \Ohat_0
    :=
    \arg\min_{\boldsymbol{O}}
    \|\boldsymbol{D}\boldsymbol{O}\Trans-\boldsymbol{Z}\|_F^2
    +
    \|\boldsymbol{\Gamma}\boldsymbol{O}\Trans\|_F^2 ,
    \label{eq:opinf_training}
\end{equation}
which has a closed-form solution. The Tikhonov matrix $\boldsymbol{\Gamma}\succeq0$ is chosen
block diagonal, with one weight per block of $\dvec$,
\begin{equation}
    \boldsymbol{\Gamma}
    :=
    \mathrm{blkdiag}\big(\gamma_0,\;
    \gamma_1\boldsymbol{I}_{d_1},\;\ldots,\;
    \gamma_{\ell}\boldsymbol{I}_{d_{\ell}},\;
    \gamma_u\boldsymbol{I}_{m}\big).
    \label{eq:tikhonov}
\end{equation}
Blockwise weighting is a requirement once $\ell>1$, because
$\|\av^{(p)}\|$ scales as $\|\av\|^{p}$, so the blocks of $\boldsymbol{D}$ differ in magnitude by
orders of magnitude and a single scalar weight penalizes them incomparably. For $\ell=1$ the two blocks
are already comparable and a single scalar suffices, which is what the linear-affine studies
use.

The property of \eqref{eq:opinf_training} that matters for everything that follows is that
$\Ohat_0$ is tied to the coordinate system induced by the basis used during training. If the
basis is later updated, the reduced coordinates change meaning, and the
model becomes inconsistent with its own state representation. In the intrusive setting this
cannot happen, since there the reduced operator is a function of the basis; for instance Galerkin
projection gives $\dot{\av}=\Phimat\Trans\boldsymbol{f}(\Phimat\av)$, which is rebuilt
automatically from whatever basis is current. Adaptive operator inference must therefore solve
two coupled problems, namely adapting the subspace to newly observed dynamics and updating the
learned operator consistently with that changing representation.

\section{Adaptive operator inference}\label{sec:adaptive}

\begin{figure}
\centering
\begin{tikzpicture}[
  font=\small,
  box/.style={draw, rounded corners=2pt, align=center, inner sep=4pt, minimum height=8mm},
  rom/.style={box, fill=blue!7, draw=blue!45},
  cor/.style={box, fill=red!7, draw=red!45},
  upd/.style={box, fill=green!8, draw=green!45},
  off/.style={box, fill=gray!8, draw=gray!55},
  stage/.style={draw=gray!55, dashed, rounded corners=4pt, inner sep=2.2mm},
  tag/.style={font=\footnotesize, text=gray!50!black, inner sep=1pt},
  ar/.style={-{Latex[length=2mm]}, thick}]

\node[rom] (rom) at (0,0) {advance ROM $z_s$ steps\\[1pt]
        $\av_{k}=\Ohat\,\dvec(\av_{k-1})$};
\node[cor, right=6.5mm of rom] (cor) {obtain correction signal\\[1pt]
$\qv_k^{\mathrm{corr}}$};
\node[upd, right=6.5mm of cor] (bas) {update basis\\[1pt]
        $\Phimat^{\Old}\!\rightarrow\!\Phimat^{\New}$};
\node[upd, below=8mm of bas] (tra) {transport $\Ohat$ and\\[1pt] regression memory to $\Phimat^{\New}$};
\node[upd, left=6.5mm of tra] (ass) {update operator\\[1pt]
        $\Ohat^{\Old}\!\rightarrow\!\Ohat^{\New}$};
\node[rom] (rep) at (rom |- ass) {re-project\\[1pt]
        $\av_k=(\Phimat^{\New})\Trans\qv_k^{\mathrm{ROM}}$};
\draw[ar] (rom) -- (cor);
\draw[ar] (cor) -- (bas);
\draw[ar] (bas) -- (tra);
\draw[ar] (tra) -- (ass);
\draw[ar] (ass) -- (rep);
\draw[ar] (rep) -- (rom);

\begin{scope}[on background layer]
  \node[stage, fit=(rom)(cor)(bas)(tra)(ass)(rep)] (online) {};
\end{scope}
\node[off, anchor=east] (pod) at ([xshift=-7.5mm]online.west |- rom)
      {POD of $M$ snapshots\\[1pt] $\Phimat_0$};
\node[off] (ls) at (pod |- rep)
      {least-squares fit\\[1pt] $\Ohat_0$};
\draw[ar] (pod) -- (ls);
\begin{scope}[on background layer]
  \node[stage, fit=(pod)(ls)] (offline) {};
\end{scope}
\draw[ar] (offline.east) -- (offline.east -| online.west);
\node[tag, anchor=south west] at (offline.north west) {offline};
\node[tag, anchor=south west] at (online.north west) {online};
\end{tikzpicture}
\caption{Offline training and online adaptation cycle of adaptive operator inference. The
offline stage builds the initial basis $\Phimat_0$ from a POD of the first $M$ FOM snapshots and
fits the initial operator $\Ohat_0$ by the regularized least-squares problem
\eqref{eq:opinf_training}. Online, the reduced model runs
unassisted for $z_s$ steps and then receives a correction signal, from which both the
basis and the learned dynamics are updated. The transport step in the lower right is what
distinguishes the non-intrusive setting, since a learned operator does not follow the basis on
its own.}
\label{fig:schematic}
\end{figure}
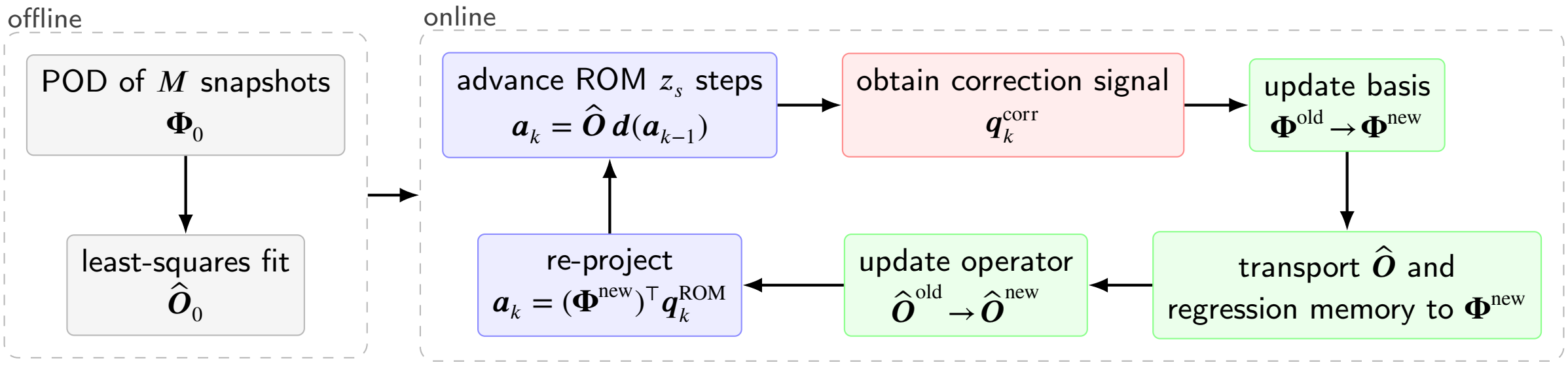

Any adaptive ROM must answer two questions, namely where new information about the system comes
from, and how that information is used to modify the model. Once both are specified the
procedure has a common structure, sketched in Figure~\ref{fig:schematic}. The ROM advances on
its own for $z_s$ steps, a correction state is obtained at the cost of one interaction with the
FOM or from sensors, the basis is updated from that state, the learned operator and its
regression memory are transported into the updated basis and then refreshed with the new
information, and the reduced state is re-projected before the ROM resumes. The integer $z_s$
controls the entire cost structure of the method, since exactly one correction is obtained per
$z_s$ reduced steps.

\subsection{Where the correction comes from}\label{ssec:correction}

We consider three sources of correction information, which differ in what they presuppose about
online access to the system.

\begin{enumerate}

    \item \textbf{Coarse-step FOM correction}:
    A separate full-order trajectory is maintained at the adaptation times only, chained from its own
    previous state. If the previous adaptation occurred at step $k-z_s$, one coarse solve of size
    $z_s\Delta t$ supplies
    \begin{equation}
        \qv_k^{\mathrm{corr}}
        :=
        \mathcal{F}_{z_s\Delta t}\!\left(\qv_{k-z_s}^{\mathrm{corr}};
        \boldsymbol{u}_{k-z_s}\right).
        \label{eq:coarse}
    \end{equation}
    This chain is decoupled from the ROM trajectory, so its own accuracy is fixed by the coarse time
    step alone and is independent of how the ROM is behaving. This is the mechanism considered in \cite{mohaghegh2026feature} and \cite{hedayat2026history}.

    \item \textbf{ROM-initialized FOM correction}:
    This alternative initializes the FOM from the ROM's own state and takes one ordinary step of
    \eqref{eq:fom},
    \begin{equation}
        \qv_k^{\mathrm{corr}}
        :=
        \mathcal{F}_{\Delta t}\!\left(\qv_{k-1}^{\mathrm{ROM}};\boldsymbol{u}_{k-1}\right).
        \label{eq:fine}
    \end{equation}
    The correction now depends on the ROM trajectory, which makes the scheme a coupled
    ROM--FOM method. It carries no temporal discretization penalty, since one step of size
    $\Delta t$ reproduces the reference flow map, but the state it is launched from inherits
    whatever drift the ROM has accumulated. This mechanism is used in \cite{hedayat2026inspan}.

    \item \textbf{Sensor measurements}:
    In a digital twin setting the correction comes from the physical asset rather than from a
    solver. Let $\boldsymbol{y}_k=\boldsymbol{S}\qv_k^{\mathrm{true}}+\boldsymbol{\eta}_k$ denote
    readings at $p$ instrumented locations selected by $\boldsymbol{S}\in\Rbb^{p\times N}$, with
    independent noise
    $\boldsymbol{\eta}_k\sim\mathcal{N}\!\big(\boldsymbol{0},(\sigma\,\mathrm{rms}(\qv_k))^2
    \boldsymbol{I}\big)$ scaled by the relative noise level $\sigma$. A full-order field estimate is
    required before the basis and operator can be updated using this sparse information signal.
    We fuse the reading with the ROM prediction, which acts as the prior, through the
    gradient-regularized reconstruction \cite{hansen2010discrete,ebtehaj2013variational},
    \begin{equation}
        \qv_k^{\mathrm{corr}}
        :=
        \qv_k^{\mathrm{ROM}}
        +
        \arg\min_{\boldsymbol{\Delta q}}
        \left\|\boldsymbol{S}\!\left(\qv_k^{\mathrm{ROM}}+\boldsymbol{\Delta q}\right)
        -\boldsymbol{y}_k\right\|_2^2
        +
        \beta\|\nabla\boldsymbol{\Delta q}\|_2^2 ,
        \label{eq:reconstruction}
    \end{equation}
    whose normal equations are sparse and are solved by preconditioned conjugate gradients. The
    weight $\beta$ trades fidelity to the readings against smoothness of the correction and is
    calibrated offline on the training window.
    
\end{enumerate}

The correction state $\qv_k^{\mathrm{corr}}$ is, by itself, sufficient to update the reduced
subspace. Updating the learned dynamics, however, requires a
state-transition pair. To remain consistent with the temporal resolution of the one-step map in
\eqref{eq:opinf}, we pair the correction with the ROM state from the preceding time step and use
$
    \left(\qv_{k-1}^{\mathrm{ROM}},\,\qv_k^{\mathrm{corr}}\right).
$
Expressed in the updated basis, it gives the feature and target of the incoming regression sample,
\begin{equation}
    \fv:=\dvec\big((\Phimat^{\New})\Trans\qv_{k-1}^{\mathrm{ROM}},\boldsymbol{u}_{k-1}\big),
    \qquad
    \zv:=(\Phimat^{\New})\Trans\qv_{k}^{\mathrm{corr}} .
    \label{eq:pair}
\end{equation}

\subsection{Basis adaptation}\label{ssec:basis}

Given the correction snapshot $\qv_{k}^{\mathrm{corr}}$, the subspace is updated by an online
subspace-tracking rule. Since this component is shared with intrusive adaptive ROMs and is not
the contribution of this work, we summarize it only briefly. All results in the main text use
iSVD \citep{bunch1978updating,brand2006fast}, which updates the basis
together with its singular values. The retained singular values carry a compressed summary of
every correction seen so far, so the tracker is history-aware without storing past snapshots,
and a forgetting factor $\gamma\in(0,1]$ discounts them at each update to control how quickly
that history fades. This choice follows our earlier work on history-aware adaptive ROMs
\citep{hedayat2026history}, where iSVD proved effective for adapting the
subspace from occasional corrections. Its update formulas are given in Appendix~\ref{app:basis}.
Online subspace tracking is a mature subject in signal processing and streaming data analysis
\citep{comon1990tracking,balzano2018streaming}, and we have also tested several other trackers
from that literature and from the adaptive ROM literature
\citep{oja1982simplified,huang2023predictive,balzano2010online,yang1995projection,chi2013petrels,mohaghegh2026feature}.
Their formulations and costs are collected in Appendix~\ref{app:basis}, and the ablation of
Appendix~\ref{app:ablation} identifies iSVD as the most robust choice across
problems.

\subsection{Operator adaptation}\label{ssec:operator_adaptation}

Once the reduced basis has been updated, the learned dynamics must also be adapted. Since
OpInf is a linear regression problem in the operator coefficients, a natural way to assimilate
the new pair is RLS. An alternative is to retain a window of
full-order transition data and refit the operator after every adaptation, but this requires
storing those snapshots and repeatedly solving a batch regression problem. We summarize that
alternative in Appendix~\ref{app:refit} and use it as a baseline for comparison. The formulation developed
here instead retains a fixed-size regression memory and updates the operator recursively.

\paragraph{Recursive least squares in a fixed basis.}
In a fixed coordinate system, RLS starts from the offline operator $\Ohat_0$ and a
positive-definite initial information matrix $\Cmat_0$. After $n$ assimilated corrections,
the exponentially weighted feature-information matrix is
$\Cmat_n:=\lambda^n\Cmat_0+
\sum_{j=1}^{n}\lambda^{\,n-j}\fv_j\fv_j\Trans$, where $0<\lambda\leq1$ is the forgetting
factor. RLS carries its inverse $\Pmat_n:=\Cmat_n^{-1}$, which we refer to as the
inverse-information matrix. After $n$ corrections, the RLS estimate is the minimizer of the
exponentially weighted least-squares objective
\begin{equation}
    \Ohat_n
    :=
    \arg\min_{\boldsymbol{O}}
    \left[
    \lambda^{n}
    \big\|
        (\boldsymbol{O}-\Ohat_0)\Cmat_0^{1/2}
    \big\|_F^2
    +
    \sum_{j=1}^{n}
    \lambda^{n-j}
    \left\|
        \zv_j-\boldsymbol{O}\fv_j
    \right\|_2^2
    \right].
    \label{eq:rls_objective}
\end{equation}
Here $n$ counts assimilated corrections rather than time steps. The first term provides a
prior centered on the offline fit $\Ohat_0$ from \eqref{eq:opinf_training}. We initialize
$\Cmat_0=\delta^{-1}\boldsymbol{I}$, equivalently
$\Pmat_0=\delta\boldsymbol{I}$, with a hyperparameter $\delta>0$; thus larger $\delta$
places less confidence in the offline model and allows incoming corrections to influence the
estimate more strongly.
Rather than solving \eqref{eq:rls_objective} from scratch after every new correction, RLS
updates its minimizer recursively. Given a new pair $(\fv,\zv)$ from \eqref{eq:pair}, it
computes the gain and updates the operator and inverse-information matrix through
\begin{equation}
    \boldsymbol{g}
    :=
    \frac{\Pmat\fv}{\lambda+\fv\Trans\Pmat\fv},
    \qquad
    \Ohat
    \leftarrow
    \Ohat+(\zv-\Ohat\fv)\boldsymbol{g}\Trans,
    \qquad
    \Pmat
    \leftarrow
    \frac{\Pmat-\boldsymbol{g}\fv\Trans\Pmat}{\lambda}.
    \label{eq:rls_update}
\end{equation}

The difficulty in adaptive OpInf is that these expressions assume a fixed coordinate system.
After a basis update, both $\Ohat$ and the accumulated regression memory $\Pmat$ remain
expressed in the old coordinates and must be reconciled with the new representation before
the incoming pair can be assimilated. This basis dependence is the central complication
relative to standard RLS.

\paragraph{Transport across a basis change.}
Define the transition matrix between the old and new bases as
\begin{equation}
    \Tmat:=(\Phimat^{\New})\Trans\Phimat^{\Old}
    \in\Rbb^{r\times r},
    \label{eq:T}
\end{equation}
so that an old reduced vector projected
into the new basis satisfies $\av^{\New}=\Tmat\av^{\Old}$.
An induced feature map is needed because the OpInf formulation acts on the feature vector
$\dvec(\av,\boldsymbol{u})$, rather than directly on the reduced state $\av$. We define this
induced map $\Hmat$ through
\begin{equation}
    \dvec(\Tmat\av,\boldsymbol{u})
    =
    \Hmat\,\dvec(\av,\boldsymbol{u}).
    \label{eq:H}
\end{equation}
For the polynomial feature map used here, $\Hmat$ inherits the
block structure of \eqref{eq:features}. We write
$\Hmat=\mathrm{blkdiag}(1,\Hmat_1,\allowbreak\ldots,\allowbreak\Hmat_\ell,\boldsymbol{I}_m)$, where
$\Hmat_1=\Tmat$ and each higher-order block is defined by
$(\Tmat\av)^{(p)}=\Hmat_p\av^{(p)}$. Thus, the quadratic block maps the compressed quadratic
features $\av^{(2)}$ to $(\Tmat\av)^{(2)}$ and is the compressed counterpart of
$\Tmat\otimes\Tmat$. Appendix~\ref{app:H} details the construction of every block for an
arbitrary degree. The constant block remains unchanged, as does the prescribed input because
it does not depend on the reduced basis. For the linear-affine case this reduces simply to
$\Hmat=\mathrm{blkdiag}(1,\Tmat,\boldsymbol{I}_m)$.
Throughout the
derivations we assume $\Tmat$ is nonsingular, so that $\Tmat^\dagger=\Tmat^{-1}$. Applying
\eqref{eq:H} with $\Tmat^{-1}$ in place of $\Tmat$ then shows that $\Hmat$ is invertible and that
$\Hmat^{-1}$ is the induced feature map of $\Tmat^{-1}$. For the linear-affine case, $\Hmat^{-1}=\mathrm{blkdiag}(1,\Tmat^{-1},\boldsymbol{I}_m)$.

The question is now how both the learned operator and its regression memory should cross this
basis change. We answer it by asking which regression problem the transported operator and memory
should solve in the new basis. To obtain this problem, we take the RLS objective
\eqref{eq:rls_objective} and carry each of its terms over to the new coordinates. The targets
$\zv_j$ are reduced states, so they are transported by $\Tmat$ to $\Tmat\zv_j$. For the features we
define a general invertible map $\Gmat\in\Rbb^{d\times d}$, so that each $\fv_j$ becomes
$\Gmat\fv_j$. The prior is transported with the same two maps, so that its center becomes
$\Tmat\Ohat_0\Gmat^{-1}$ and its information matrix becomes $\Gmat\Cmat_0\Gmat\Trans$. The RLS
problem \eqref{eq:rls_objective} in the new basis then reads
\begin{equation}
    \Ohat^{\New}
    :=
    \arg\min_{\boldsymbol{O}}
    \left[
    \lambda^{n}
    \big\|
        (\boldsymbol{O}\Gmat-\Tmat\Ohat_0)\Cmat_0^{1/2}
    \big\|_F^2
    +
    \sum_{j=1}^{n}
    \lambda^{n-j}
    \left\|
        \Tmat\zv_j-\boldsymbol{O}\Gmat\fv_j
    \right\|_2^2
    \right].
    \label{eq:rls_objective_new}
\end{equation}
\begin{proposition}\label{prop:transport}
Let $\Ohat^{\Old}$ minimize \eqref{eq:rls_objective} in the old coordinates, with information
matrix $\Cmat^{\Old}$ and inverse-information matrix $\Pmat^{\Old}=(\Cmat^{\Old})^{-1}$, and let
$\Gmat$ be invertible. Then the minimizer $\Ohat^{\New}$ of \eqref{eq:rls_objective_new} and its
information and inverse-information matrices are
\begin{equation}
    \Ohat^{\New}=\Tmat\,\Ohat^{\Old}\,\Gmat^{-1},
    \qquad
    \Cmat^{\New}=\Gmat\,\Cmat^{\Old}\,\Gmat\Trans,
    \qquad
    \Pmat^{\New}=\Gmat^{-\top}\,\Pmat^{\Old}\,\Gmat^{-1}.
    \label{eq:transport_general}
\end{equation}
\end{proposition}

\begin{proof}
Setting the gradient of the objective in \eqref{eq:rls_objective_new} with respect to $\boldsymbol{O}$ to zero
gives
\[
    \boldsymbol{O}\Gmat
    \Big(\lambda^{n}\Cmat_0+\sum_{j=1}^{n}\lambda^{n-j}\fv_j\fv_j\Trans\Big)
    \Gmat\Trans
    =
    \Tmat
    \Big(\lambda^{n}\Ohat_0\Cmat_0+\sum_{j=1}^{n}\lambda^{n-j}\zv_j\fv_j\Trans\Big)
    \Gmat\Trans .
\]
The first bracket is $\Cmat^{\Old}$, and by the normal equations of \eqref{eq:rls_objective} the
second is $\Ohat^{\Old}\Cmat^{\Old}$. Hence
$\boldsymbol{O}\Gmat\Cmat^{\Old}\Gmat\Trans=\Tmat\Ohat^{\Old}\Cmat^{\Old}\Gmat\Trans$, and since
$\Cmat^{\Old}$ and $\Gmat$ are invertible, $\boldsymbol{O}=\Tmat\Ohat^{\Old}\Gmat^{-1}$. The matrix
$\Gmat\Cmat^{\Old}\Gmat\Trans$ on the left is the information matrix of the
problem \eqref{eq:rls_objective_new}, and inverting it gives $\Pmat^{\New}$.
\end{proof}

The transport is therefore determined by the choice of $\Gmat$. We consider two choices, which
differ in how the reduced state underlying each past pair is projected onto the new subspace.

\begin{figure}
\centering
\includegraphics[width=0.62\textwidth]{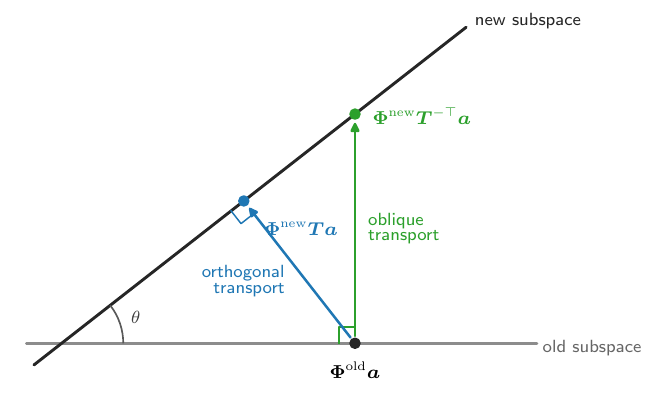}
\caption{Geometric view of the two transport rules for a one-dimensional subspace rotated by
$\theta$. Orthogonal transport carries a past state $\Phimat^{\Old}\av$ to the new subspace along
the normal of the new subspace, which gives its closest point $\Phimat^{\New}\Tmat\av$. Oblique
transport carries it along the normal of the old subspace, which gives the point
$\Phimat^{\New}\Tmat^{-\top}\av$ whose coordinates in the old basis are again $\av$. Past targets are
projected orthogonally onto the new subspace under both rules.}
\label{fig:transport_geometry}
\end{figure}

\begin{enumerate}
    \item \textbf{Orthogonal transport}:
    The first rule re-expresses the past data in the new basis. The orthogonal projection of the
    reduced state underlying a past pair onto the new subspace has coordinates $\Tmat\av$, and by
    \eqref{eq:H} its features are $\dvec(\Tmat\av,\boldsymbol{u})=\Hmat\fv$. The natural feature map
    is therefore $\Gmat=\Hmat$, for which the transformed history consists of the features and
    targets of the past reduced states projected orthogonally onto the new basis. Proposition~\ref{prop:transport} then gives
    \begin{equation}
        \Ohat^{\New}
        =
        \Tmat\,\Ohat^{\Old}\,\Hmat^{-1},
        \qquad
        \Pmat^{\New}
        =
        \Hmat^{-\top}\,\Pmat^{\Old}\,\Hmat^{-1} .
        \label{eq:memory_data}
    \end{equation}
    For the linear block,
    $\widehat{\boldsymbol{A}}^{\New}
    =\Tmat\widehat{\boldsymbol{A}}^{\Old}\Tmat^\dagger$,
    which is a similarity transformation when $\Tmat$ is invertible.

    \item \textbf{Oblique transport}:
    The second rule projects the learned dynamics rather than the data that produced them, which
    is what an intrusive ROM does after a basis change. For the linear block, lifting the old
    operator to the ambient space as
    $\widehat{\boldsymbol{A}}_{\mathrm{full}}
    :=\Phimat^{\Old}\widehat{\boldsymbol{A}}^{\Old}
    (\Phimat^{\Old})\Trans$
    and projecting it onto the new basis gives
    $\widehat{\boldsymbol{A}}^{\New}
    =\Tmat\widehat{\boldsymbol{A}}^{\Old}\Tmat\Trans$.
    Motivated by this projection, the transport we use for the general OpInf operator is
    $\Ohat^{\New}=\Tmat\Ohat^{\Old}\Hmat\Trans$. By Proposition~\ref{prop:transport}, this is the
    minimizer of \eqref{eq:rls_objective_new} for $\Gmat^{-1}=\Hmat\Trans$, that is, for
    $\Gmat=\Hmat^{-\top}$, and the same proposition supplies the compatible memory,
    \begin{equation}
        \Ohat^{\New}
        =
        \Tmat\,\Ohat^{\Old}\,\Hmat\Trans,
        \qquad
        \Pmat^{\New}
        =
        \Hmat\,\Pmat^{\Old}\,\Hmat\Trans .
        \label{eq:memory_operator}
    \end{equation}
    For the linear block, the operator transformation
    $\widehat{\boldsymbol{A}}^{\New}
    =\Tmat\widehat{\boldsymbol{A}}^{\Old}\Tmat\Trans$
    is a congruence transformation. For the general rectangular OpInf operator,
    \eqref{eq:memory_operator} is more appropriately viewed as a two-sided transport.
    The feature map $\Gmat=\Hmat^{-\top}$ also has a geometric meaning, which gives this rule its
    name and is illustrated in Figure~\ref{fig:transport_geometry}. For the linear-affine
    model its state block is $\Tmat^{-\top}$, and $\Tmat^{-\top}\av$ are the new-basis
    coordinates of the oblique projection of the old state $\Phimat^{\Old}\av$ onto the new
    subspace along the orthogonal complement of the old one. In other words,
    $\Phimat^{\New}\Tmat^{-\top}\av$ is the unique state in the new subspace whose coordinates
    in the old basis are again $\av$, since $(\Phimat^{\Old})\Trans\Phimat^{\New}\Tmat^{-\top}
    =\Tmat\Trans\Tmat^{-\top}=\boldsymbol{I}$. Oblique transport therefore projects the past
    targets orthogonally and the past features obliquely, whereas orthogonal transport projects
    both orthogonally with respect to the new basis.
\end{enumerate}

The distinction between the two rules is now immediate. By \eqref{eq:transport_general},
the operator crosses the basis change through $\Gmat^{-1}$ and the memory through
$\Gmat^{-\top}(\cdot)\Gmat^{-1}$. Orthogonal transport uses $\Gmat^{-1}=\Hmat^{-1}$, which
contains $\Tmat^\dagger$ and can therefore amplify the operator and the regression memory under
substantial subspace changes. Oblique transport uses $\Gmat^{-1}=\Hmat\Trans$ and
introduces no inverse-induced amplification.
The singular values of $\Tmat$ are the cosines of the principal angles between the two
subspaces. Let $\theta_{\max}$ denote the largest such angle. Then
$\|\Tmat\|_2\leq1$, while
$\|\Tmat^\dagger\|_2=1/\sigma_{\min}(\Tmat)=\sec\theta_{\max}$ can become arbitrarily
large as the subspace changes. For the linear-affine feature map,
$\|\Hmat\|_2=1$ and $\|\Hmat^{-1}\|_2=\sec\theta_{\max}$. Consequently, the two transport
rules satisfy
\begin{equation}
\begin{aligned}
    \|{\Ohat}^{\New}_{\text{orth.}}\|_2
    &\leq
    \sec\theta_{\max}\,
    \|{\Ohat}^{\Old}\|_2,
    &
    \|\Pmat^{\New}_{\text{orth.}}\|_2
    &\leq
    \sec^2\theta_{\max}\,
    \|\Pmat^{\Old}\|_2,
    \\
    \|{\Ohat}^{\New}_{\text{obl.}}\|_2
    &\leq
    \|{\Ohat}^{\Old}\|_2,
    &
    \|\Pmat^{\New}_{\text{obl.}}\|_2
    &\leq
    \|\Pmat^{\Old}\|_2 .
\end{aligned}
\label{eq:transport_bounds}
\end{equation}
By \eqref{eq:transport_bounds}, orthogonal transport can amplify the operator linearly, and the regression memory
quadratically, in $1/\sigma_{\min}(\Tmat)=\sec\theta_{\max}$. Oblique transport introduces no such
amplification through the basis change itself. These bounds concern only the transport step and
do not imply stability of the subsequently learned dynamics. Contraction from oblique transport can also discard useful
information associated with directions that are only weakly retained by the updated subspace. For the linear-affine feature map, the two transports coincide whenever the old and new bases span
the same subspace, since $\Tmat$ is then orthogonal and
$\Tmat^\dagger=\Tmat\Trans$.

\begin{figure}
\centering
\includegraphics[width=\textwidth]{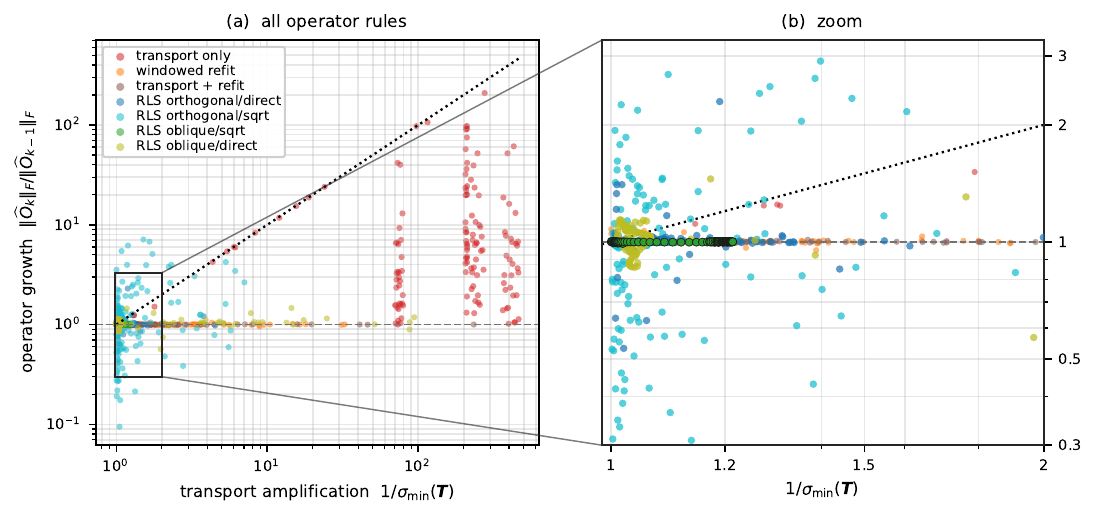}
\caption{Effect of transport conditioning on one of our test cases (the rotating Fisher--KPP problem) with
iSVD and ROM-initialized correction. The horizontal axis measures the potential
transport amplification $1/\sigma_{\min}(\Tmat)$, and the vertical axis measures the ratio of
operator norms across one adaptation. (a) All operator rules. (b) Zoom on the boxed region of
panel~(a) to closely inspect RLS variants. The dotted
line indicates growth proportional to
$1/\sigma_{\min}(\Tmat)$, while the dashed line indicates no operator growth. Orthogonal transport
alone can closely follow the amplification trend, and RLS with orthogonal transport reduces but does not
eliminate this sensitivity. RLS with oblique transport remains close to the dashed line even under poorly
conditioned basis changes because it does not invert $\Tmat$. Windowed refitting
and transport followed by refitting also remain near the dashed line.}
\label{fig:transport}
\end{figure}

Neither transport rule uses the incoming correction pair, so transport alone is not an
adaptation mechanism. It only reconciles previously learned information with the updated
representation. The new information enters when the correction pair is subsequently assimilated
through \eqref{eq:rls_update}.
Figure~\ref{fig:transport} shows how the conditioning of this transport affects the learned
operator, shown for one of our test cases. The horizontal axis measures
$1/\sigma_{\min}(\Tmat)$, which grows with the size of the subspace change, while the vertical axis measures the change in operator norm across
one adaptation. The dotted line corresponds to operator growth directly proportional to
$1/\sigma_{\min}(\Tmat)$, whereas the dashed line marks no change in operator norm.
Orthogonal transport alone (red points) follows the dotted trend over a wide range of basis
changes and can produce very large operator growth when the subspace changes substantially. Assimilating
the incoming pair through RLS with orthogonal transport (light and dark blue points) mitigates this behavior, but does not remove it
because the transport still contains $\Tmat^{\dagger}$ through $\Hmat^{-1}$. RLS with oblique
transport (green and olive points) behaves differently. Its points remain concentrated near the dashed line even for poorly
conditioned basis changes, since the transport uses $\Hmat$ rather than $\Hmat^{-1}$ and therefore
does not invert $\Tmat$. Windowed refitting and transport followed by refitting (orange and brown points) similarly avoid this
amplification by relearning the operator from re-projected data. The figure therefore isolates
the main advantage of oblique transport.

Appendix~\ref{app:exact_linear_transport} provides an exact
linear-FOM analysis of both transport rules, identifying the
orthogonal-complement contributions omitted by each approach
and showing how their difference depends on the alignment
between the old and new subspaces.

\paragraph{Numerical realization of RLS.}
The choice of transport rule and the numerical representation of the regression memory are
separate choices. The conventional implementation stores $\Pmat$ explicitly and applies
\eqref{eq:rls_update}, which we refer to as direct RLS. The recursion contains a subtractive
update, and in the adaptive setting $\Pmat$ is additionally transformed at every basis change,
so symmetry and positive definiteness can gradually degrade in finite precision.
A square-root realization instead stores a factor
$\Pmat=\Lmat\Lmat\Trans$ and never forms $\Pmat$ explicitly. The factor transports directly as
$\Lmat^{\New}=\Gmat^{-\top}\Lmat^{\Old}$, that is, $\Lmat^{\New}=\Hmat^{-\top}\Lmat^{\Old}$ under
orthogonal transport and $\Lmat^{\New}=\Hmat\Lmat^{\Old}$ under oblique transport, so that
 $\Lmat^{\New}(\Lmat^{\New})\Trans$ recovers the $\Pmat^{\New}$ of \eqref{eq:transport_general}. The recursive update
is then carried out by a QR factorization
\citep{kaminski1971discrete,haykin2002adaptive}. Given a new feature vector $\fv$, form
\begin{equation}
    \boldsymbol{\mathcal{A}}
    :=
    \begin{bmatrix}
        \sqrt{\lambda} & \fv\Trans\Lmat\\
        \boldsymbol{0} & \Lmat
    \end{bmatrix},
    \qquad
    \boldsymbol{\mathcal{A}}\Trans
    =
    \boldsymbol{Q}\boldsymbol{R},
    \qquad
    \boldsymbol{R}\Trans
    =
    \begin{bmatrix}
        \eta & 0\\
        \boldsymbol{\ell} & \Lmat_{*}
    \end{bmatrix},
    \label{eq:sqrt_rls}
\end{equation}
and set $\boldsymbol{g}=\boldsymbol{\ell}/\eta$ and
$\Lmat\leftarrow\Lmat_{*}/\sqrt{\lambda}$, with the operator updated as in
\eqref{eq:rls_update}. Matching the blocks of
$\boldsymbol{\mathcal{A}}\boldsymbol{\mathcal{A}}\Trans$ gives
$\eta^2=\lambda+\fv\Trans\Pmat\fv$ and
$\boldsymbol{\ell}\eta=\Pmat\fv$, so the gain is identical to
\eqref{eq:rls_update}, while
$\Lmat_{*}\Lmat_{*}\Trans
=\Pmat-\boldsymbol{g}\fv\Trans\Pmat$
reproduces the inverse-information update.
The square-root form therefore changes the numerical computation, not the exact-arithmetic
estimator. Positive semi-definiteness is preserved by construction because the memory is
represented only through a factor.

\begin{figure}
\centering
\includegraphics[width=\textwidth]{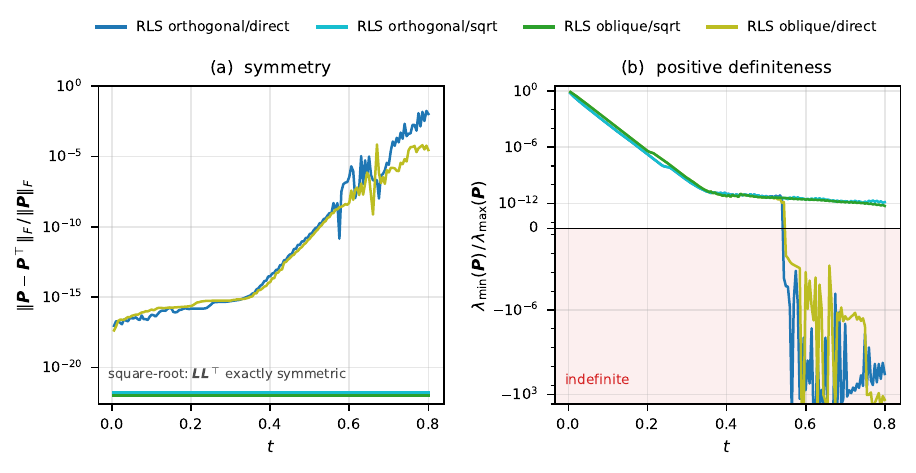}
\caption{Preservation of the inverse-information structure under direct and square-root RLS on the rotating Fisher--KPP problem, with iSVD, the coarse-step correction, and forgetting
factor $\lambda=0.7$. All four runs see the same sequence of basis changes, and within each
transport rule the direct and square-root runs share every hyperparameter. (a) Relative asymmetry
of the stored memory. The square-root memory $\Lmat\Lmat\Trans$ is exactly symmetric and is drawn
at the bottom of the axis. (b) Ratio of the smallest to the largest eigenvalue of $\Pmat$, taken
of its symmetric part for direct RLS, on a symmetric logarithmic scale. The shaded region marks an
indefinite memory, which both direct runs enter while both square-root runs remain positive
definite.}
\label{fig:sqrt}
\end{figure}

Figure~\ref{fig:sqrt} illustrates the difference on one of our test cases.
Within each transport rule, the direct and square-root runs share
all hyperparameters and differ only in whether $\Pmat$ or $\Lmat$ is stored.
In exact arithmetic, the two realizations would carry the same $\Pmat$. In finite
precision, the directly stored memory gradually loses its symmetry and eventually acquires
negative eigenvalues under both transport rules, after which the recursion no longer represents a
valid least-squares estimate. The factored memory remains exactly symmetric and positive definite
throughout.

As an additional safeguard, the memory can be rescaled after transport. If the Frobenius norm of
the information matrix $\Cmat=\Pmat^{-1}$ drifts by more than a factor of $10^3$ from its initial
value in either direction, $\Pmat$ (or equivalently $\Lmat$) is multiplied by the scalar that
restores this norm. The operator itself is left unchanged, and only the overall weight of the memory
relative to the incoming data is reset. We treat the use of this safeguard as a tuning option.

\paragraph{Prediction regularization.}
A final design choice concerns regularization. Even with a well-behaved recursion, some
feature directions may remain weakly informed when only one new pair arrives per adaptation.
Using the information and cross-moment matrices defined above, a ridge-regularized prediction
operator satisfies
$(\Cmat+\varepsilon\boldsymbol{I})\Ohat_{\mathrm{reg}}\Trans
=\boldsymbol{B}$.
Since $\boldsymbol{B}=\Cmat\Ohat\Trans$ and
$\Pmat=\Cmat^{-1}$, this gives
\begin{equation}
    \Ohat_{\mathrm{reg}}
    =
    \Ohat
    \left(
        \boldsymbol{I}+\varepsilon\Pmat
    \right)^{-1},
    \qquad
    \varepsilon\geq0 .
    \label{eq:ridge}
\end{equation}
This damps directions in which the accumulated regression information is weak. The
unregularized $\Ohat$ remains the recursive state, and only the operator used to advance the
ROM is regularized; feeding $\Ohat_{\mathrm{reg}}$ back into the recursion would define a
different estimator. Setting $\varepsilon=0$ recovers the unregularized model exactly.

The operator-adaptation framework therefore separates three choices. The transport
rule, that is, the choice of $\Gmat$, determines how previously learned information crosses between evolving
subspaces, the numerical realization of RLS determines whether the inverse-information
memory is represented by $\Pmat$ or its factor $\Lmat$, and the optional prediction ridge damps
weakly informed directions.
These choices are independent and are assessed separately in
Section~\ref{sec:results}.

\section{Algorithm and computational cost}\label{sec:algorithm}

\subsection{The complete algorithm}\label{ssec:alg}

Algorithm~\ref{alg:adaptive} summarizes the complete adaptive OpInf procedure. The offline
stage first constructs the initial reduced basis from FOM snapshots, fits the corresponding
OpInf operator, and initializes the RLS memory. The online stage then alternates between
ordinary reduced prediction and occasional adaptation events separated by $z_s$ ROM steps.
At each adaptation, a correction state is first obtained from one of the mechanisms introduced
in Section~\ref{ssec:correction}. That state is used to update the reduced basis, after which
the transition matrix $\Tmat$ and the induced feature map $\Hmat$ are formed. The
learned operator and its regression memory are then transported into the new coordinates using
either orthogonal or oblique transport. After the transport, the new
regression pair is constructed in the updated basis and assimilated through direct or square-root RLS.
Finally, the current ROM state is re-projected into the updated basis and the
reduced trajectory resumes.

The refitting baselines in Appendix~\ref{app:refit} follow the same
logic, but retain a window of full-order data so that historical samples can be re-projected
and refitted instead of being assimilated recursively.

\begin{algorithm}[t]
\caption{Adaptive operator inference}
\label{alg:adaptive}
\renewcommand{\algorithmicrequire}{\textbf{Input:}}
\renewcommand{\algorithmicensure}{\textbf{Return:}}
\definecolor{algtransport}{HTML}{0072B2}
\definecolor{algrls}{HTML}{D55E00}
\newcommand{\algDC}{\textcolor{algtransport}{orthogonal transport}}
\newcommand{\algOC}{\textcolor{algtransport}{oblique transport}}
\newcommand{\algDir}{\textcolor{algrls}{direct}}
\newcommand{\algSqrt}{\textcolor{algrls}{square-root}}
\begin{algorithmic}[1]
\Require initial state $\qv_0$, input sequence $\{\boldsymbol{u}_k\}$, training window length
  $M$, reduced dimension $r$, adaptation interval $z_s$, prediction horizon $K$, basis forgetting
  factor $\gamma$, RLS forgetting factor $\lambda$, prior scale $\delta$, ridge $\varepsilon$
\Statex \textcolor{black!40}{\textbf{Offline}}
\State Collect training snapshots: run the FOM flow map \eqref{eq:fom} from $\qv_0$ to obtain
  $\{\qv_0,\qv_1,\ldots,\qv_{M-1}\}$
\State Build the POD basis: $\Phimat\leftarrow$ leading $r$ left singular vectors of
  $[\qv_0,\qv_1,\ldots,\qv_{M-1}]$
\State Fit the initial operator: $\Ohat\leftarrow\Ohat_0$ from \eqref{eq:opinf_training} on the
  projected pairs $(\Phimat\Trans\qv_j,\Phimat\Trans\qv_{j+1})$
\State Initialize the RLS prior: $\Pmat\leftarrow\delta\boldsymbol{I}$ (\algDir) or
  $\Lmat\leftarrow\delta^{1/2}\boldsymbol{I}$ (\algSqrt)
  \Comment{prior of \eqref{eq:rls_objective}}
\State Initialize the states: $\av_0\leftarrow\Phimat\Trans\qv_0$, \;
  $\qv_0^{\mathrm{ROM}}\leftarrow\Phimat\av_0$, \;
  $\qv_0^{\mathrm{corr}}\leftarrow\qv_0^{\mathrm{ROM}}$, \;
  $\Ohat_{\mathrm{reg}}\leftarrow\Ohat$
\Statex \textcolor{black!40}{\textbf{Online}}
\For{$k=1,\ldots,K$}
  \State Advance the ROM: $\av_k\leftarrow\Ohat_{\mathrm{reg}}\,\dvec(\av_{k-1},\boldsymbol{u}_{k-1})$
  \State Lift to full order: $\qv_k^{\mathrm{ROM}}\leftarrow\Phimat\av_k$
  \If{$k \bmod z_s=0$}
    \State Obtain the correction: $\qv_k^{\mathrm{corr}}$ from \eqref{eq:coarse},
      \eqref{eq:fine}, or \eqref{eq:reconstruction}
      \Comment{one interaction per $z_s$ steps}
    \State Update the basis: $\Phimat^{\Old}\leftarrow\Phimat$, \;
      $\Phimat\leftarrow\textsc{iSVD}(\Phimat^{\Old},\qv_k^{\mathrm{corr}};\gamma)$
      \Comment{Section~\ref{ssec:basis}}
    \State Form the transition matrix and the feature map:
      $\Tmat\leftarrow\Phimat\Trans\Phimat^{\Old}$ by \eqref{eq:T}, then $\Hmat$ by \eqref{eq:H}
      \Comment{Section~\ref{ssec:operator_adaptation}}
    \If{\algDC}
      \State Transport by \eqref{eq:memory_data}: $\Ohat\leftarrow\Tmat\Ohat\Hmat^{-1}$, \;
        $\Pmat\leftarrow\Hmat^{-\top}\Pmat\Hmat^{-1}$ (\algDir) or $\Lmat\leftarrow\Hmat^{-\top}\Lmat$ (\algSqrt)
    \ElsIf{\algOC}
      \State Transport by \eqref{eq:memory_operator}: $\Ohat\leftarrow\Tmat\Ohat\Hmat\Trans$, \;
        $\Pmat\leftarrow\Hmat\Pmat\Hmat\Trans$ (\algDir) or $\Lmat\leftarrow\Hmat\Lmat$ (\algSqrt)
    \EndIf
    \State Form the regression pair by \eqref{eq:pair}:
      $\fv\leftarrow\dvec(\Phimat\Trans\qv_{k-1}^{\mathrm{ROM}},\boldsymbol{u}_{k-1})$, \;
      $\zv\leftarrow\Phimat\Trans\qv_k^{\mathrm{corr}}$
    \State Assimilate the pair with forgetting $\lambda$: update $(\Ohat,\Pmat)$ by \algDir{} RLS
      \eqref{eq:rls_update} or $(\Ohat,\Lmat)$ by \algSqrt{} RLS \eqref{eq:sqrt_rls}
    \State Regularize the prediction operator: $\Ohat_{\mathrm{reg}}$ from \eqref{eq:ridge} with ridge $\varepsilon$
    \State Re-project and resume: $\av_k\leftarrow\Phimat\Trans\qv_k^{\mathrm{ROM}}$
  \EndIf
\EndFor
\Ensure reduced trajectory $\{\qv_k^{\mathrm{ROM}}\}_{k=0}^{K}$
\end{algorithmic}
\end{algorithm}

\subsection{Cost of each stage}\label{ssec:cost}

The speedups reported later are measured wall-clock times, so we first establish
where the cost of an adaptive run lies. Let $n_{\mathrm{it}}$ be the
number of implicit iterations per FOM step, $w$ a window length where one is used, $p$ the number
of sensors (for the digital twin case), and $n_{\mathrm{cg}}$ the conjugate-gradient iterations in
\eqref{eq:reconstruction}. Because every solver here is implicit and its linear solve couples the
whole domain, one FOM step costs
\begin{equation}
    C_{\mathrm{FOM}}=O\!\left(n_{\mathrm{it}}N^{\alpha}\right),
    \qquad \alpha>1 ,
    \label{eq:fom_cost}
\end{equation}
where we keep $\alpha$ general. A banded one-dimensional solve is the best case at
$\alpha\rightarrow1$, a sparse direct factorization on a two-dimensional stencil sits near
$\alpha\approx3/2$, and three-dimensional or denser couplings push it higher.
The general assumption about the implicit solver is therefore $\alpha>1$.

Against \eqref{eq:fom_cost}, the stages of an adaptation are cheap and, more importantly, they
are at most linear in $N$. A reduced step costs $O(rd)$ and involves no $N$ at all. The
iSVD forms a few products of the $N\times r$ basis with a vector, decomposes an
$(r{+}1)\times(r{+}1)$ matrix, and restores orthonormality with a thin QR, so it costs
$O(Nr^{2})$. The costs of the alternative trackers are given in Appendix~\ref{app:basis}.
Forming $\Tmat$ is another $O(Nr^{2})$, its pseudo-inverse is $O(r^{3})$,
and assembling $\Hmat$, together with $\Hmat^{-1}$ for orthogonal transport, is a copy for a
linear-affine model or $O(r^{4})$ for a quadratic one. All four RLS variants (orthogonal or oblique transport; direct or square-root RLS) cost $O(d^{3})$ per adaptation, dominated by the dense
$d\times d$ products that transport the memory and, in the square-root case, by a QR of a
$(d{+}1)\times(d{+}1)$ array; the ridge \eqref{eq:ridge} is also $O(d^{3})$. Windowed refitting
instead costs $O(Nrw)$, because it must re-project $w$ stored full-order states with the current
basis, and it is the only operator rule whose storage grows with the mesh, at $O(Nw)$. Re-projection of
the reduced state is $O(Nr)$.

Two consequences follow immediately. First, the transport rule and the RLS realization,
which account for much of the difference in accuracy between configurations below, are all $O(d^{3})$ and therefore
asymptotically free, so they should be chosen on accuracy grounds alone. Second, the recursive
formulation projects a single incoming pair at $O(Nr)$, whereas refitting re-projects $w$ stored
pairs at $O(Nrw)$, so it reduces the full-order work of the operator update by a factor of
about $w$ and needs no growing storage.
This is a cost argument pointing in the same direction as the accuracy
comparison reported later.

Table~\ref{tab:complexity} collects these results. To keep the comparison readable only
dominant terms are retained, using $r\ll N$ to drop $O(r^{3})$ against $O(Nr^{2})$ in the
basis update and the transport, $d\geq r+1$ from \eqref{eq:features} to write a reduced step as
$O(rd)$, $N\gg d$ to drop the normal equations against the re-projection in the refit rules, and
$O(Nr)$ against $O(Nr^{2})$ for the re-projection and window bookkeeping.

\begin{table}
\centering
\footnotesize
\caption{Cost of every stage of the adaptive model, per call, with only dominant terms retained.
$N$ is the full-order dimension, $r$ the reduced dimension, $d$ the feature dimension of
\eqref{eq:features}, $w$ a window length, $p$ the number of sensors, $n_{\mathrm{it}}$ the
implicit iterations per full-order step, and $n_{\mathrm{cg}}$ the conjugate-gradient iterations
per reconstruction. The exponent $\alpha>1$ reflects an implicit solver whose linear solve
couples the whole domain. Reading down the third column is the main result, namely that the
correction signal is the only superlinear entry when it is a full-order solve, every part of the
adaptation machinery is at most linear in $N$, and the reduced step and the RLS recursion itself do
not involve $N$ at all.}
\label{tab:complexity}
\begin{tabular*}{\tblwidth}{@{}l l l l@{}}
\toprule
\textbf{Stage} & \textbf{Cost per call} & \textbf{Scaling in $N$} & \textbf{Persistent storage} \\
\midrule
Full-order step (reference) & $O(n_{\mathrm{it}}N^{\alpha})$, $\alpha>1$ & superlinear
& $O(N)$ \\
\midrule
Reduced step ($\times K$) & $O(rd)$ & none & $O(rd)$ \\
\addlinespace
\multicolumn{4}{@{}l}{\emph{Correction signal, one of:}} \\
\quad ROM-initialized full-order step & $O(n_{\mathrm{it}}N^{\alpha})$ & superlinear & $O(N)$ \\
\quad coarse full-order step, size $z_s\Delta t$
& $O(n_{\mathrm{it}}(z_s\Delta t)N^{\alpha})$ & superlinear & $O(N)$ \\
\quad sensor read and reconstruction & $O(p+n_{\mathrm{cg}}N)$ & linear & $O(N)$ \\
\addlinespace
Basis adaptation (iSVD) & $O(Nr^{2})$ & linear & $O(Nr)$ \\
\addlinespace
Transport matrices $\Tmat$, $\Hmat$
& $O(Nr^{2})$, $+\,O(r^{4})$ if quadratic & linear & $O(d^{2})$ \\
\addlinespace
\multicolumn{4}{@{}l}{\emph{Operator adaptation, one of:}} \\
\quad transport only & $O(rd^{2})$ & none & $O(rd)$ \\
\quad windowed refit, transport and refit & $O(Nrw)$ & linear & $O(Nw)$ \\
\quad RLS, all four variants & $O(d^{3})$ & none & $O(d^{2}+rd)$ \\
\addlinespace
Re-projection of the reduced state and incoming pair & $O(Nr)$ & linear & $O(Nr)$ \\
\bottomrule
\end{tabular*}
\end{table}

Collecting terms, a run of $K$ reduced steps costs
\begin{equation}
    C_{\mathrm{adaptive}}
    =
    K\,O(rd)
    +
    \frac{K}{z_s}
    \Big[
    C_{\mathrm{corr}}
    +
    \underbrace{O(Nr^{2})}_{\text{basis and }\Tmat}
    +
    \underbrace{O(d^{3})}_{\text{operator}}
    \Big],
    \label{eq:total_cost}
\end{equation}
and the speedup of \eqref{eq:total_cost} against $K\,C_{\mathrm{FOM}}$ is
\begin{equation}
    \frac{K\,C_{\mathrm{FOM}}}{C_{\mathrm{adaptive}}}
    =
    \frac{z_s\,C_{\mathrm{FOM}}}
    {C_{\mathrm{corr}}+O(Nr^{2})+O(d^{3})+z_s\,O(rd)} .
    \label{eq:speedup}
\end{equation}
Equation~\eqref{eq:speedup} organizes all of the timing results that follow. When the correction
is one FOM step and the remaining terms are negligible beside it, the leading terms cancel and
the speedup approaches $z_s$ from below. The condition for the machinery to be negligible is
$r^{2}+d^{3}/N\ll n_{\mathrm{it}}N^{\alpha-1}$, whose left side is fixed by the reduced model and
does not grow with the mesh while its right side grows like $N^{\alpha-1}$. Whenever the solver
is superlinear, the adaptation machinery therefore becomes relatively cheaper as the
problem grows. At the boundary case $\alpha=1$, as for a banded one-dimensional solve, the ratio
is instead mesh-independent, and the gain from refinement is a property of multi-dimensional
problems.

Three regimes fall outside the ideal, and \eqref{eq:speedup} predicts all of them. If the FOM is
cheap, $n_{\mathrm{it}}N^{\alpha}$ shrinks toward $Nr^{2}$ and the fixed per-adaptation cost
stops being negligible. If the reduced model is large, $d^{3}$ grows quickly, since $d$ scales as
$r^{2}/2$ for a quadratic model. If the correction is a coarse solve taken with a solver that
iterates to a tolerance, then $n_{\mathrm{it}}(z_s\Delta t)>n_{\mathrm{it}}(\Delta t)$ and
$C_{\mathrm{corr}}$ exceeds one FOM step, which lowers the attainable ceiling below $z_s$. The
sensor correction is the one case that escapes the ceiling entirely, since
\eqref{eq:reconstruction} costs $O(n_{\mathrm{cg}}N)$ and is linear in $N$ where a FOM step is
superlinear.

\section{Results}\label{sec:results}

\subsection{Setup and metrics}\label{ssec:protocol}

The results proceed in three stages. Section~\ref{ssec:acceleration} studies solver
acceleration on five nonlinear partial differential equations spanning advection, reaction,
shear-driven vortex dynamics, buoyancy-driven convection, and forced two-dimensional
turbulence, under the two full-order correction sources, and Section~\ref{ssec:budget} repeats
the comparison against static models given the same full-order budget. Section~\ref{ssec:fhn} then takes a
benchmark problem from the operator inference literature, in a setting the static model handles
well given a long enough window, and shortens that window,
which tests whether adaptation can recover accuracy lost to reduced offline data.
Section~\ref{ssec:twin} replaces the full-order
correction by noisy sparse sensor readings in a digital twin setting. Section~\ref{ssec:wallclock} gathers the measured wall-clock times and breaks them down by modeling stage.
Governing equations, discretizations, and training windows for every problem are specified in
Appendix~\ref{app:cases}.

The five solver-acceleration problems of Section~\ref{ssec:acceleration} share one protocol so that the results are directly
comparable. The basis is adapted with iSVD, the reduced dimension is $r=4$, the
initial basis and operator are trained on the first $M=10$ FOM snapshots, the model is
linear-affine and autonomous, so $\ell=1$ and $m=0$ in \eqref{eq:features}, and adaptation
occurs every $z_s=5$ reduced steps.
For every case we consider the four RLS configurations obtained by crossing the two transport
rules (orthogonal or oblique) with the RLS numerical realization (direct or square-root),
and repeat the study under both correction sources. Each configuration
is tuned separately by random search followed by local refinement over the parameters appearing
in Algorithm~\ref{alg:adaptive}, namely the basis forgetting factor $\gamma$, the RLS forgetting factor $\lambda$,
the prior scale $\delta$, and the prediction ridge $\varepsilon$, with $\varepsilon=0$ recovering the unregularized
model, together with whether the memory rescaling of Section~\ref{ssec:operator_adaptation} is active.
One limitation of this procedure should be noted. The search objective uses the
same reference trajectory on which accuracy is subsequently reported, so these are retrospective
comparisons between methods rather than tests of parameter transfer to unseen trajectories.
Partly to compensate, every tuned configuration is re-run under log-normal perturbations of all
its parameters of roughly $\pm50\%$, and we report the $90$th percentile of the
resulting errors, which measures local sensitivity but is not a substitute for out-of-sample
validation. The ablations are provided in Appendix~\ref{app:ablation}.

Accuracy is measured by the relative accumulated trajectory error
\begin{equation}
    E
    :=
    \Big(\sum_{k}\|\qv_k^{\mathrm{ROM}}-\qv_k^{\mathrm{FOM}}\|_2^2\Big)^{1/2}
    \Big/
    \Big(\sum_{k}\|\qv_k^{\mathrm{FOM}}\|_2^2\Big)^{1/2},
    \label{eq:error}
\end{equation}
so that $E$ is comparable between problems. Every
model is initialized at the start of the reference trajectory after fitting on the early
training window, and the reported error includes that window. We also
quote the \emph{projection floor}, obtained by replacing $\qv_k^{\mathrm{ROM}}$ in
\eqref{eq:error} by $\Phimat_0\Phimat_0\Trans\qv_k^{\mathrm{FOM}}$, where $\Phimat_0$ is the
initial basis. It is the error of the best possible reconstruction within that fixed subspace and
is therefore a lower bound on what any operator could achieve without adapting the
subspace. It is not a lower bound when the subspace also changes, and several
results below fall well beneath it. Error histories are plotted as the instantaneous
unnormalized error $\|\qv_k^{\mathrm{ROM}}-\qv_k^{\mathrm{FOM}}\|_2$, which for a given problem
differs from the relative accumulated error in \eqref{eq:error}.
All timings are single-threaded wall-clock times for the complete trajectory on the same machine,
taking the average of several repetitions, and the adaptive timings include obtaining the correction signal,
so every reported speedup is end to end.

The choice of basis tracker and of operator update rule is itself a design question, and we have
studied it across all test cases through a full ablation over the trackers of
Appendix~\ref{app:basis} and the operator rules, amounting to thirteen independently tuned grids,
and it is reported in Appendix~\ref{app:ablation}. Its two conclusions are that the recursive formulation is at least
as accurate as windowed refitting in ten of thirteen grids and considerably more robust when its
variant is not tuned, and that history-aware trackers, and iSVD in particular,
are the safest default.

\subsection{Solver acceleration}\label{ssec:acceleration}

\begin{figure}
\centering
\begin{subfigure}{\textwidth}\centering
\includegraphics[width=0.95\textwidth]{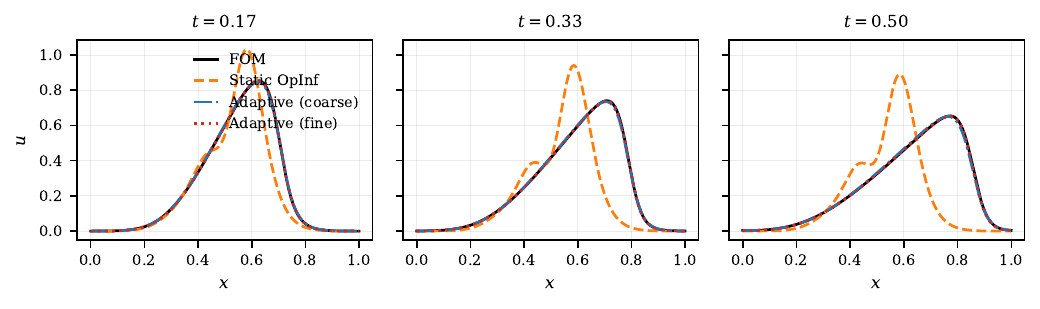}
\caption{Field snapshots.}
\end{subfigure}\\[2mm]
\begin{subfigure}{\textwidth}\centering
\includegraphics[width=0.78\textwidth]{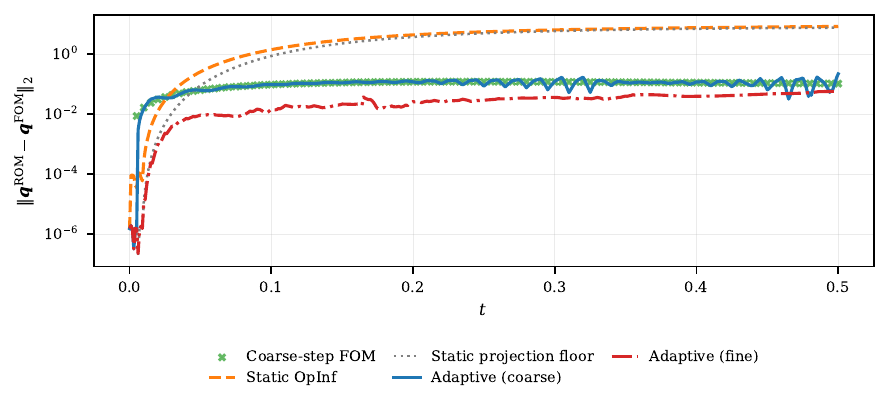}
\caption{Instantaneous error history.}
\end{subfigure}
\caption{Viscous Burgers. (a) Solution $u(x,t)$ at three instants for the FOM, static OpInf, and the adaptive model under the coarse-step (denoted by ``coarse'') and ROM-initialized (denoted by ``fine'') corrections. (b) Static OpInf, its projection floor, the adaptive model under both corrections, and the coarse-step correction's own trajectory, which is the signal driving the coarse-corrected run. The static model never leaves the shape contained in its ten-snapshot training window, whereas both adaptive runs follow the front.}
\label{fig:case_burgers}
\end{figure}

\begin{figure}
\centering
\begin{subfigure}{\textwidth}\centering
\includegraphics[width=0.76\textwidth]{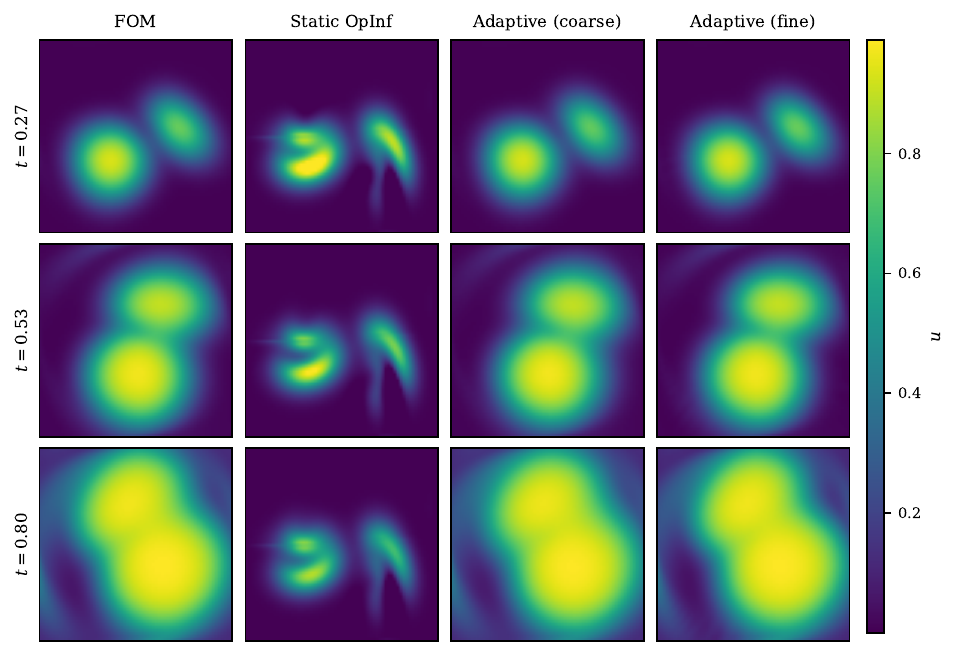}
\caption{Field snapshots.}
\end{subfigure}\\[2mm]
\begin{subfigure}{\textwidth}\centering
\includegraphics[width=0.78\textwidth]{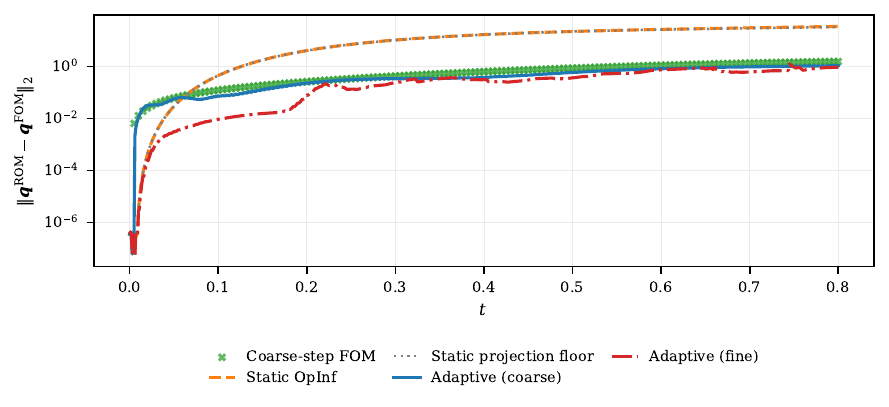}
\caption{Instantaneous error history.}
\end{subfigure}
\caption{Rotating Fisher--KPP front. (a) Scalar field $u$ at three instants for the FOM, static OpInf, and the adaptive model under both corrections (``coarse'' for coarse-FOM, ``fine'' for ROM-initialized FOM). (b) Static OpInf, its projection floor, the adaptive model under both corrections, and the coarse-step correction's own trajectory, which is the signal driving the coarse-corrected run. Both adaptive runs fall below the projection floor of the initial basis, which is possible only because the subspace has moved.}
\label{fig:case_fk}
\end{figure}

\begin{figure}
\centering
\begin{subfigure}{\textwidth}\centering
\includegraphics[width=0.76\textwidth]{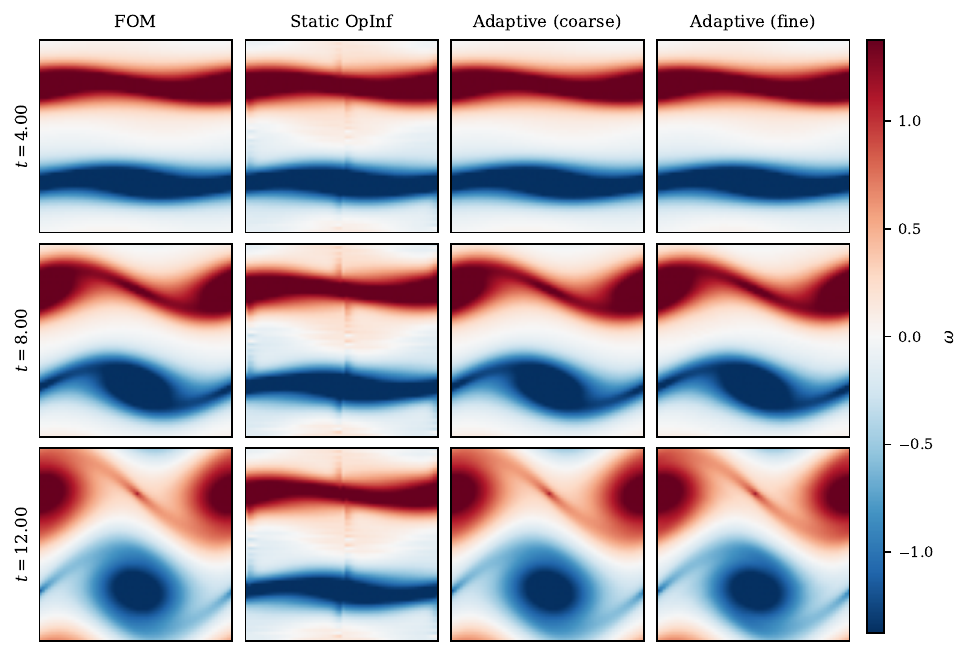}
\caption{Field snapshots.}
\end{subfigure}\\[2mm]
\begin{subfigure}{\textwidth}\centering
\includegraphics[width=0.78\textwidth]{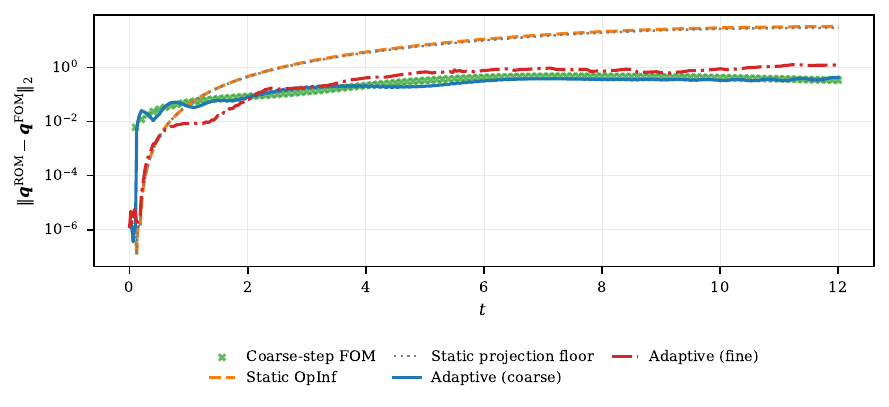}
\caption{Instantaneous error history.}
\end{subfigure}
\caption{Double shear layer. (a) Vorticity $\omega$ at three instants for the FOM, static OpInf, and the adaptive model under both corrections (``coarse'' for coarse-FOM, ``fine'' for ROM-initialized FOM). (b) Static OpInf, its projection floor, the adaptive model under both corrections, and the coarse-step correction's own trajectory, which is the signal driving the coarse-corrected run. The static model retains the parallel bands of its training window and never forms the vortex core.}
\label{fig:case_shear}
\end{figure}

\begin{figure}
\centering
\begin{subfigure}{\textwidth}\centering
\includegraphics[width=0.76\textwidth]{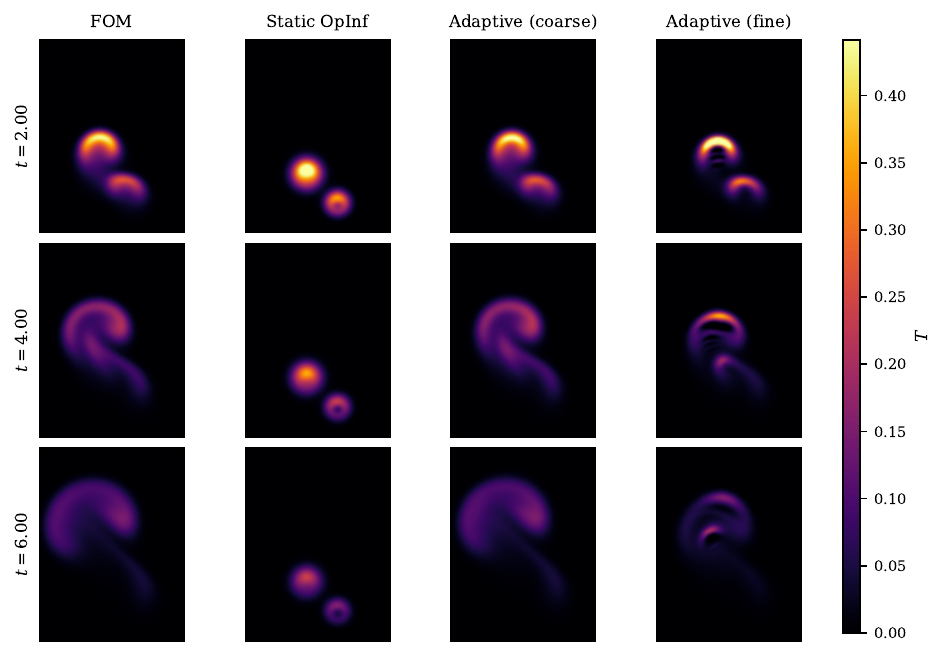}
\caption{Field snapshots.}
\end{subfigure}\\[2mm]
\begin{subfigure}{\textwidth}\centering
\includegraphics[width=0.78\textwidth]{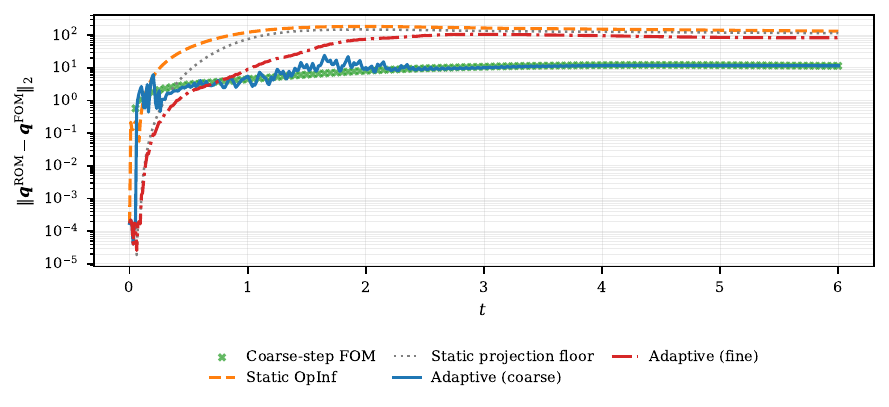}
\caption{Instantaneous error history.}
\end{subfigure}
\caption{Rising thermals. (a) Temperature $\vartheta$ (labeled $T$ in the plots) at three instants for the FOM, static OpInf, and the adaptive model under both corrections (``coarse'' for coarse-FOM, ``fine'' for ROM-initialized FOM). (b) Static OpInf, its projection floor, the adaptive model under both corrections, and the coarse-step correction's own trajectory, which is the signal driving the coarse-corrected run. The ROM-initialized correction follows the drifted ROM state on this problem, and its curve ends up close to the static one.}
\label{fig:case_thermals}
\end{figure}

\begin{figure}
\centering
\begin{subfigure}{\textwidth}\centering
\includegraphics[width=0.76\textwidth]{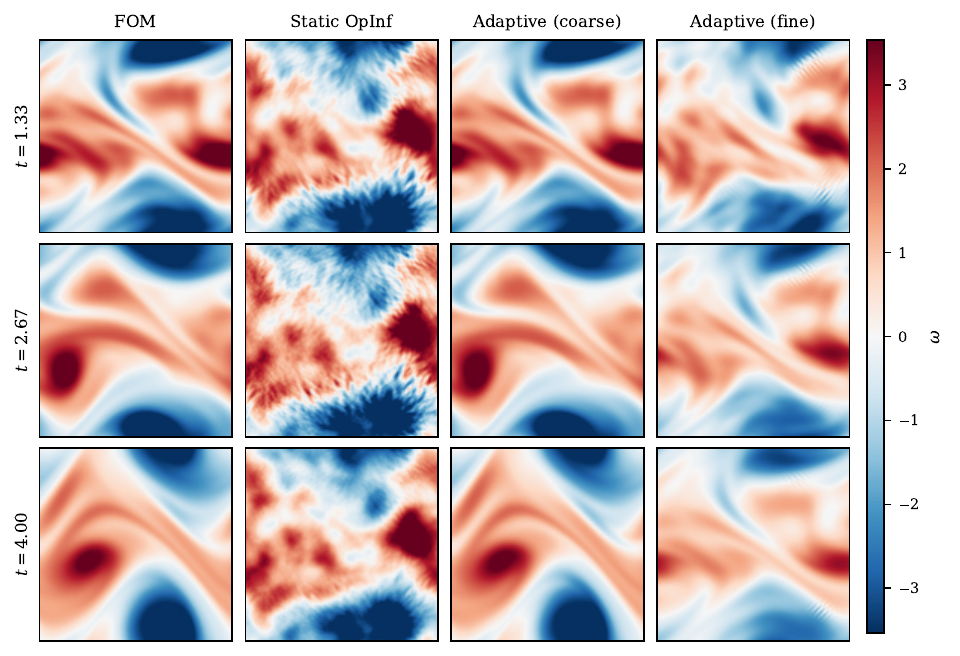}
\caption{Field snapshots.}
\end{subfigure}\\[2mm]
\begin{subfigure}{\textwidth}\centering
\includegraphics[width=0.78\textwidth]{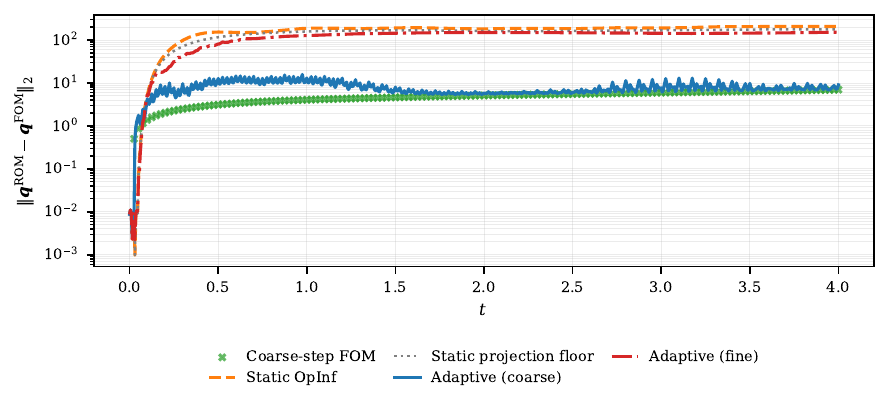}
\caption{Instantaneous error history.}
\end{subfigure}
\caption{Forced two-dimensional turbulence. (a) Vorticity $\omega$ at three instants for the FOM, static OpInf, and the adaptive model under both corrections (``coarse'' for coarse-FOM, ``fine'' for ROM-initialized FOM). (b) Static OpInf, its projection floor, the adaptive model under both corrections, and the coarse-step correction's own trajectory, which is the signal driving the coarse-corrected run. The static model degenerates into small-scale noise, while the coarse-corrected run recovers the large-scale vortices.}
\label{fig:case_turbulence}
\end{figure}

Table~\ref{tab:main} collects the results across five test cases, namely 1-D viscous Burgers, 2-D rotating Fisher--KPP, 2-D double shear layer, 2-D rising thermals, and 2-D forced turbulence.
For clarity, the table reports only the best tuned adaptive configuration for each
case and correction source. These entries are drawn from an extensive ablation and robustness
study across the operator-adaptation choices considered here, with the complete
results reported in Appendix~\ref{app:ablation}.
In every one of them the static model is pinned
near its projection floor and is not competitive, with $E$ between
$0.335$ and $0.983$. The better of the two adaptive models improves $E$ by one to two
orders of magnitude in every case, and both realize
$4.5$ to $5.0\times$ end-to-end speedup against a ceiling of $z_s=5$. The static ROM is of
course far cheaper, between two and four orders of magnitude faster than the FOM, but at these
operating points it is not a usable model, so the relevant comparison is between the FOM and the
adaptive models.
Figures~\ref{fig:case_burgers}--\ref{fig:case_turbulence} depict
field snapshots in panel~(a) and the
instantaneous error histories in panel~(b) for all test cases, and we discuss each below.

\begin{table}
\centering
\footnotesize
\setlength{\tabcolsep}{3.2pt}
\caption{Accuracy and end-to-end speedup (``sp.'') on the five test cases at $r=4$ and $z_s=5$, using the
best tuned configuration of each correction source. ``Signal'' is the relative error of the
coarse-step correction's own trajectory, measured against the fine FOM at the same instants, and
answers how good the correction is by itself. ``Config'' names the winning combination of
transport rule (orthogonal or oblique) and RLS realization (direct or square-root).
Adaptive speedups are
bounded by $z_s=5$. The asterisk marks the one winner without an active ridge. The full eight-configuration sweep behind each entry is in Table~\ref{tab:abl_per_case}.}
\label{tab:main}
\begin{tabular*}{\tblwidth}{@{}l rr rr r rlr rlr@{}}
\toprule
& & &
\multicolumn{2}{c}{\textbf{Static OpInf}} & &
\multicolumn{3}{c}{\textbf{Adaptive, coarse-step}} &
\multicolumn{3}{c}{\textbf{Adaptive, ROM-initialized}} \\
\cmidrule(lr){4-5}\cmidrule(lr){7-9}\cmidrule(lr){10-12}
\textbf{Test case} & $N$ & \textbf{FOM [s]}
& $E$ & \textbf{sp.} & \textbf{signal}
& $E$ & \textbf{config} & \textbf{sp.}
& $E$ & \textbf{config} & \textbf{sp.} \\
\midrule
Viscous Burgers      & 1000  & 1.2   & 0.466 & 491  & 0.0089
 & 0.00890 & orth/dir & 4.59 & \textbf{0.00268} & obl/sqrt & 4.51 \\
Rotating Fisher--KPP & 4096  & 16.4  & 0.782 & 3169 & 0.0329
 & 0.0234  & obl/dir  & 4.85 & \textbf{0.0183}  & obl/sqrt & 4.85 \\
Double shear layer   & 4096  & 18.9  & 0.335 & 4299 & 0.0063
 & \textbf{0.00518} & obl/sqrt & 4.88 & 0.0129 & obl/sqrt & 4.87 \\
Rising thermals      & 24576 & 55.9  & 0.983 & 4203 & 0.0648
 & \textbf{0.0685}  & obl/sqrt & 4.86 & 0.521  & obl/sqrt$^{\ast}$ & 4.88 \\
Forced turbulence    & 16384 & 113.0 & 0.753 & 9630 & 0.0213
 & \textbf{0.0340}  & obl/dir  & 4.95 & 0.556  & obl/sqrt & 4.95 \\
\bottomrule
\end{tabular*}
\end{table}

Burgers is the development case, shown in Figure~\ref{fig:case_burgers}. A Gaussian steepens
into a traveling front, and because the static model is trained on $t\leq0.01$, before any
appreciable steepening, its basis simply does not contain a front. Its error sits at $0.466$
against a floor of $0.421$, so almost all of it is representation error that no operator
correction within that subspace could remove. Panel~(a) shows the consequence directly, with the
static profile stalling near the initial shape while both adaptive models track the moving
front. Panel~(b) separates the two adaptive runs, which sit two orders of magnitude below the
static curve, and shows the ROM-initialized correction to be the better of the two here, at
$0.00268$ against $0.00890$.

Fisher--KPP, in Figure~\ref{fig:case_fk}, is the clearest demonstration that adaptation changes
the representation rather than merely rescaling the dynamics within it. Solid-body rotation
carries the reaction front into regions the training window never visits, so the static model is
almost useless at $E=0.782$ against a floor of $0.761$. Panel~(a) shows it frozen into the
crescent it learned, while both adaptive models follow the rotating front around the box. The
errors fall to $0.0234$ and $0.0183$, factors of $33$ and $42$ below the projection floor of
the initial basis, which is possible only because the subspace itself has moved. Panel~(b) makes
the same point in time, with both adaptive curves crossing below the projection floor early in
the run and staying there.

The double shear layer, in Figure~\ref{fig:case_shear}, is the first case in which the ordering
of the two correction signals reverses. The layer rolls up into a vortex pair that subsequently merges,
and the coarse-step correction attains $0.00518$ against $0.0129$ for the ROM-initialized one.
The static model loses the roll-up entirely, as panel~(a) shows, retaining the parallel bands of
its training window while the FOM develops a vortex core. Panel~(b) shows its error growing
throughout the run, while the two adaptive runs stay close to each other until they separate by
roughly a factor of three late in time.

The rising thermals and the forced turbulence are the two most demanding problems, and they
expose the limitation of the ROM-initialized correction sharply. On the thermals of
Figure~\ref{fig:case_thermals} the static model predicts essentially nothing, at $E=0.983$
against a floor of $0.794$. The coarse correction brings this to $0.0685$ and reproduces the
rising plume in panel~(a), whereas the ROM-initialized correction reaches only $0.521$ and
produces a visibly broken plume with spurious internal structure. Panel~(b) shows the
ROM-initialized error growing past the coarse-corrected one early in the run, then remaining
an order of magnitude above it and close to the static curve.

The forced turbulence of Figure~\ref{fig:case_turbulence} behaves the same way. The static model
reaches $E=0.753$ and, as panel~(a) shows, degenerates into small-scale noise bearing no
resemblance to the vortex field. The coarse correction recovers the large-scale structure at
$E=0.0340$; the ROM-initialized correction reaches $0.556$, which still improves on static but
by less than a factor of two. On both the rising thermals and the forced turbulence, the
ROM-initialized correction fails for the same reason.
Since each correction is evaluated at the ROM's own state, once the ROM
has drifted the tracker and the learned operator follow the drifted trajectory together. The
median relative error of projecting the true state onto the tracked subspace is then $0.62$ on forced turbulence and $0.65$ on
the thermals, against $0.019$ and $0.070$ under the coarse-step correction.

Beyond the case-by-case results, several broader trends emerge from these experiments, which we discuss next.

\paragraph{The two correction sources behave differently.}
The coarse-step correction gives the lower error on three of the five cases, and by a wide
margin on the two most demanding ones.
This ordering is consistent and has a clear cause. The coarse chain is decoupled
from the ROM, so its quality does not degrade as the ROM drifts. The ROM-initialized correction, by
contrast, is launched from the ROM's own state, so the information it returns is contaminated by
whatever error the ROM has already accumulated.

\paragraph{Why the ROM-initialized correction is the setting to study.}
The comparison above is not the whole picture, and the coarse-step results should be read with a
strong caveat. The ``signal'' column of Table~\ref{tab:main}, as well as the green scatter data points across Figures~\ref{fig:case_burgers}--\ref{fig:case_turbulence}, report the accuracy of the coarse
trajectory on its own. Across the five cases the adaptive model's error lies between $0.71$ and
$1.60$ times that of the signal driving it, and on Burgers the two agree to two significant digits. In
other words, under the coarse-step correction the adaptive ROM reproduces the accuracy of the
coarse trajectory and does not consistently improve on it. Since that trajectory is already available, having
been computed in order to supply the correction, one could simply use it as the prediction and
dispense with the ROM. The adaptive model still has something to offer, namely the states in
between two corrections, which the coarse chain never produces, but it cannot be said to be substantially more
accurate than its correcting signal. This differs from what we found
in the intrusive setting, where a history-aware adaptive ROM driven by a coarse-step correction
was measurably more accurate than the correction itself \citep{hedayat2026history}. That
advantage does not carry over to the non-intrusive case.

The ROM-initialized correction carries no such caveat. One step of size $\Delta t$ reproduces the
reference flow map, so there is no trajectory to compare against and any
accuracy the model attains is produced by the model itself. It is also the only source that
closes the ROM--FOM loop, and, as Section~\ref{ssec:fhn} shows, the only one that remains
available when the coarse time step is too large for the solver to be meaningful. For these
reasons we regard it as the configuration of primary interest, and the remainder of the paper
emphasizes it.

\paragraph{Which transport and which realization.}
Each entry of Table~\ref{tab:main} is the best of an eight-configuration sweep for that
correction source, crossing the transport rule, the RLS realization, and whether the ridge
is active, reported in full in Table~\ref{tab:abl_per_case}. Since transport is the methodological core of this paper, we
summarize what that sweep shows.

Oblique transport wins nine of the ten case and correction combinations, namely all
five under the ROM-initialized correction and four of five under the coarse-step correction. The
single exception is Burgers under the coarse correction, where the two rules are
practically tied, at $0.00890$ against $0.00891$. This is consistent with
Figure~\ref{fig:transport}. When successive subspaces are close, $\Tmat$ is well conditioned and
either transport is viable, whereas a large subspace change makes $\Tmat$ a strong contraction and
favors the transport that avoids inverting it. The gap is widest under a sensor-based correction,
which turns the subspace the most, as Section~\ref{ssec:twin} shows.

The square-root realization is what makes the method dependable rather than merely accurate at
its optimum. Table~\ref{tab:abl_per_case} contains forty direct-RLS entries and forty square-root entries,
counting both correction sources and all five problems. Thirty-four of the direct entries have a
$90$th percentile under $\pm50\%$ parameter perturbation above $E=1$, that is, worse than
predicting nothing, with a median $90$th percentile of $64$. Only nine of the square-root
entries do, with a median of $0.13$. Since the two realizations describe the same
estimator and differ only in how the memory is stored and transported, we attribute this
difference to finite-precision effects, in line with Figure~\ref{fig:sqrt}. Propagating $\Pmat$ through a two-sided product can destroy positive
definiteness in finite precision, whereas propagating a factor $\Lmat$ cannot.

The prediction ridge helps most where the regression is weakly excited,
which is under the ROM-initialized correction, where it lowers the tuned error of the square-root
variants in nine of ten entries. On the forced turbulence case, for example, it takes the
square-root variant of orthogonal transport from $E=0.861$ with a $90$th percentile of $430$ to
$E=0.562$ with a $90$th percentile of $0.58$.

Taken together, the three choices point to one default. Oblique transport with the
square-root realization and an active ridge matches the best tuned error of its own grid to
within $1.5\%$ in nine of the ten combinations, is never worse than $1.30\times$ it, and has a
median of $1.00\times$. Its $90$th percentile under perturbation stays below $E=1$ in all ten,
with a maximum of $0.99$ and a median of $0.067$, which no other combination achieves. We
therefore recommend it as the default, and it is the configuration used for the digital twin
study of Section~\ref{ssec:twin}.

\subsection{Comparison at an equal full-order budget}\label{ssec:budget}

Every comparison so far puts the adaptive models against a static OpInf built on the same short
offline window. The adaptive model, however, keeps drawing full-order snapshots online, so a
natural objection is that its advantage comes from simply seeing more data. To test this we give
the static model the same full-order budget. Let $m_{\rm tot}$ denote the total number of FOM
snapshots used anywhere in the modeling task, namely the $m_{\rm off}=10$ offline training
snapshots together with the online ones the correction delivers, one per $z_s$ reduced steps.
Across the five cases $m_{\rm tot}$ runs from $109$ on Burgers to $169$ on Fisher--KPP and
forced turbulence. We retrain static OpInf on the first $m_{\rm tot}$ snapshots at the same
$r=4$ and the same linear-affine structure, scan its regularization parameter over
$10^{-8},\dots,10^{2}$, and report the best result. The comparison is therefore deliberately
generous to the static model.

\begin{figure}
\centering
\includegraphics[width=\textwidth]{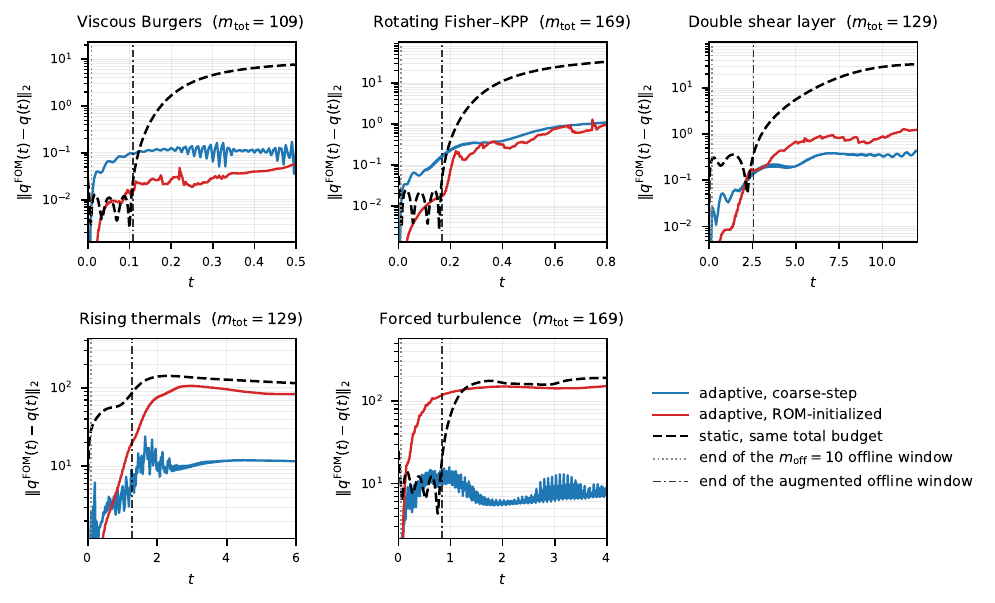}
\caption{Budget-matched comparison on the five solver-acceleration problems. Each panel shows
the instantaneous error of the two adaptive models and of a static OpInf retrained on the first
$m_{\rm tot}$ snapshots, where $m_{\rm tot}$ is the total number of full-order snapshots the
adaptive model uses offline and online. The dash-dotted line marks the end of the augmented
offline window. The augmented static model follows the trajectory inside that window and leaves
it immediately afterwards, while the best adaptive model with the same FOM budget stays accurate throughout.}
\label{fig:budget}
\end{figure}

Table~\ref{tab:budget} and Figure~\ref{fig:budget} summarize the outcome. The augmented static
model tracks the solution while it is inside its own training window and departs as soon as it
leaves it, finishing at $E$ between $0.32$ and $0.78$. Eleven to seventeen times as many
training snapshots improve it by at most $1.27\times$ over the short-window model of
Table~\ref{tab:main}, and the better of the two adaptive models remains ahead by factors of $11$
to $137$.

The reason is visible in the projection floor of the augmented basis, which is still between
$0.24$ and $0.71$, above every adaptive error but one, the ROM-initialized run on forced
turbulence. Snapshots taken from the start of a
trajectory do not span what the solution does later, no matter how many of them are taken. What
matters is where in time the snapshots sit, and a static training window can only sit at the
beginning, whereas an adaptive basis is rebuilt from states the solution actually visits. The augmented static model
comes close only to the ROM-initialized runs on rising thermals and forced turbulence, the cases
already identified as basis-limited, where it lands within a factor of $1.5$. On the same two
problems the coarse-step correction is still $11$ and $18$ times more accurate than the augmented
static model. The benefit of adaptation is therefore not a benefit in the amount of data, and it does
not go away once the static model is given the same budget. Section~\ref{ssec:fhn} makes the same
comparison against a static model with a longer and more informative training window.

\begin{table}
\centering
\footnotesize
\caption{Static OpInf at an equal full-order budget, at $r=4$ and $z_s=5$. The static model is
trained on the first $m_{\rm tot}$ snapshots, where $m_{\rm tot}$ counts every FOM snapshot
the adaptive model uses offline and online, with its regularization tuned on that window. The
floor is the projection floor of the augmented basis. The short-window static and adaptive
errors are those of Table~\ref{tab:main}.}
\label{tab:budget}
\begin{tabular*}{\tblwidth}{@{\extracolsep{\fill}}l r rrr rr@{}}
\toprule
& & \multicolumn{3}{c}{\textbf{Static OpInf}} & \multicolumn{2}{c}{\textbf{Adaptive OpInf}} \\
\cmidrule(lr){3-5}\cmidrule(lr){6-7}
\textbf{Test case} & $m_{\rm tot}$ & $E$, $M=10$ & $E$, $M=m_{\rm tot}$ & \textbf{floor}
& \textbf{coarse-step} & \textbf{ROM-init.} \\
\midrule
Viscous Burgers      & 109 & 0.466 & 0.368 & 0.321 & 0.00890 & 0.00268 \\
Rotating Fisher--KPP & 169 & 0.782 & 0.673 & 0.649 & 0.0234  & 0.0183  \\
Double shear layer   & 129 & 0.335 & 0.321 & 0.235 & 0.00518 & 0.0129  \\
Rising thermals      & 129 & 0.983 & 0.777 & 0.707 & 0.0685  & 0.521   \\
Forced turbulence    & 169 & 0.753 & 0.607 & 0.518 & 0.0340  & 0.556   \\
\bottomrule
\end{tabular*}
\end{table}

\subsection{Adapting a partially trained model}\label{ssec:fhn}

Previous tests all start from a negligible offline window, where a static model is expected
to fail. Here, we test whether adaptive OpInf can recover predictive accuracy when a static OpInf model,
trained on a more informative offline window, begins to deviate from the
true trajectory.
For this purpose, we take the FitzHugh--Nagumo system of Chaturantabut and Sorensen
\citep{chaturantabut2010nonlinear}, the
worked example of \citep{qian2020lift}, with a Neumann pulse at
the left boundary that peaks early and is numerically dead by $t\approx1.5$, after which the
system settles into a self-excited limit cycle. Over $t\in[0,4]$ the solution therefore fires
once under forcing and a second time with no input at all.
Our train and test split differs from the one used in \citep{qian2020lift}. That work learns from multiple
full-length trajectories of this system and tests generalization across boundary condition parameters,
so every prediction it reports spans the same time interval the training data covers. Instead, we take a
single trajectory and split it in time, so the offline window is an initial segment
and everything past it is extrapolation.

\begin{figure}
\centering
\includegraphics[width=\textwidth]{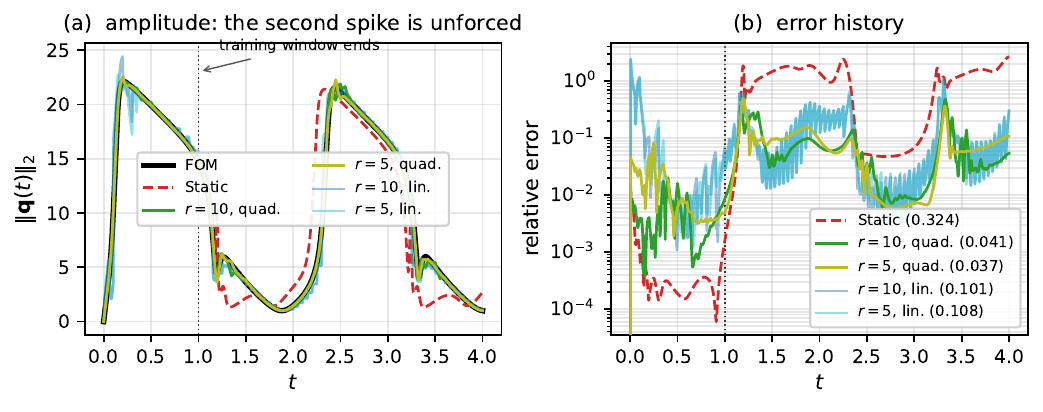}
\caption{FitzHugh--Nagumo at $z_s=10$ with the shortened training window. (a) Trajectory
amplitude, where the static model mistimes the second, unforced spike while all four adaptive
configurations track the FOM. (b) Error histories, with $E$ in parentheses. The staircase
visible in the linear traces is the correction cycle.}
\label{fig:fhn}
\end{figure}

Three ingredients enter the quadratic model on this problem.
The reaction is cubic, so no quadratic model can represent it directly and the lifting
$w=s_1^2$ is used to make the lifted state $[s_1;s_2;s_1^2]$ exactly quadratic. The
forcing is a known time-varying signal, which enters through the input block of \eqref{eq:features}
with $m=1$. Finally the quadratic block requires the blockwise Tikhonov weighting of
\eqref{eq:tikhonov}, since a single scalar weight raises the one-cycle static error below to $0.172$.
The static baseline is tuned over its rank, its regularization, and the use of the input block at
every window. With an
offline window covering one full cycle, $t\in[0,2.2]$, static OpInf extrapolates through the
second spike successfully with $E=0.034$.
We then shrink the offline window to $t\in[0,1.0]$, which covers the forced spike and none of the
limit cycle. Static OpInf degrades by an order of magnitude to $E=0.324$ and mistimes the second
spike, as Figure~\ref{fig:fhn} shows. Table~\ref{tab:fhn} reports what adaptation recovers over four model configurations and five
adaptation intervals. For this test case, quadratic adaptive models use ROM-initialized corrections, while linear models use coarse-FOM signals, for reasons discussed below. At $z_s=5$ the best adaptive model reaches $E=0.016$, which is twice as
accurate as the static model trained on the one-cycle window while using $46\%$ of the offline
snapshots. Importantly, the failure that adaptation repairs here is primarily an operator failure
rather than a basis failure. The projection floor of the shortened window is $0.011$ at $r=10$
and $0.023$ at $r=5$, more than an order of magnitude below the static error of $0.324$.
The reduced subspace is therefore sufficiently expressive to represent the trajectory; what fails
is the dynamics learned from the shortened window.

As in Section~\ref{ssec:budget}, we also put the two models on a common full-order budget, since the adaptive model pays
for its online corrections with FOM solves. At $\Delta t=5\times10^{-3}$ the one-cycle window
$t\in[0,2.2]$ holds $441$ snapshots, while the shortened window holds $201$ and the adaptive model
then draws one further snapshot every $z_s$ steps over the whole run, which is $160$ of them at
$z_s=5$ and $80$ at $z_s=10$. The totals are $361$ and $281$, both below the $441$ the
one-cycle static model needs. At $z_s=5$ the adaptive model is twice as accurate as that model on $82\%$ of
its budget, and at $z_s=10$ it nearly matches it, $E=0.037$ against $0.034$, on $64\%$ of its FOM cost. Larger $z_s$
reduces the budget further, to $233$ snapshots at $z_s=25$, but no longer holds the accuracy.

Looking at Figure~\ref{fig:fhn}, the adaptive models, unlike static OpInf, remain close to the FOM
and recover the timing and amplitude of the second, entirely unforced spike. The quadratic models
track the trajectory smoothly under the ROM-initialized correction, whereas the linear models
show a pronounced staircase in their error histories. Their predictions drift between adaptation
events and are repeatedly pulled back toward the reference by the decoupled coarse-step FOM
correction. This distinction already indicates that the linear model has not learned a sufficiently
expressive one-step dynamics on its own and relies more strongly on the correcting signal.

\begin{table}
\centering
\footnotesize
\caption{FitzHugh--Nagumo with the shortened training window $t\in[0,1.0]$. Relative accumulated
error and end-to-end speedup (``sp.'') for four model configurations and five adaptation
intervals, each tuned independently. Quadratic rows use the ROM-initialized correction and linear
rows the coarse-step correction. The best $E$ in each column is in bold.}
\label{tab:fhn}
\begin{tabular*}{\tblwidth}{@{}l rr rr rr rr rr@{}}
\toprule
& \multicolumn{2}{c}{$z_s=5$} & \multicolumn{2}{c}{$z_s=10$}
& \multicolumn{2}{c}{$z_s=15$} & \multicolumn{2}{c}{$z_s=20$}
& \multicolumn{2}{c}{$z_s=25$} \\
\cmidrule(lr){2-3}\cmidrule(lr){4-5}\cmidrule(lr){6-7}\cmidrule(lr){8-9}\cmidrule(lr){10-11}
\textbf{Adaptive model} & $E$ & \textbf{sp.} & $E$ & \textbf{sp.} & $E$ & \textbf{sp.}
& $E$ & \textbf{sp.} & $E$ & \textbf{sp.} \\
\midrule
$r=10$, quadratic & \textbf{0.016} & 2.8 & 0.041 & 5.0 & 0.090 & 8.1 & \textbf{0.115} & 9.9 & 0.245 & 12.5 \\
$r=5$,  quadratic & 0.027 & 3.6 & \textbf{0.037} & 6.7 & \textbf{0.072} & 9.2 & 0.184 & 11.7 & \textbf{0.225} & 13.2 \\
$r=10$, linear    & 0.040 & 3.1 & 0.101 & 4.9 & 0.147 & 6.1 & 0.365 & 5.7 & 0.342 & 6.5 \\
$r=5$,  linear    & 0.041 & 3.4 & 0.108 & 5.3 & 0.138 & 6.3 & 0.600 & 6.3 & 0.436 & 6.7 \\
\midrule
Static OpInf & \multicolumn{10}{l}{$E=0.324$ at this window, $0.034$ with the one-cycle
window $t\in[0,2.2]$, speedup $225\times$} \\
\bottomrule
\end{tabular*}
\end{table}

\begin{figure}
\centering
\includegraphics[width=\textwidth]{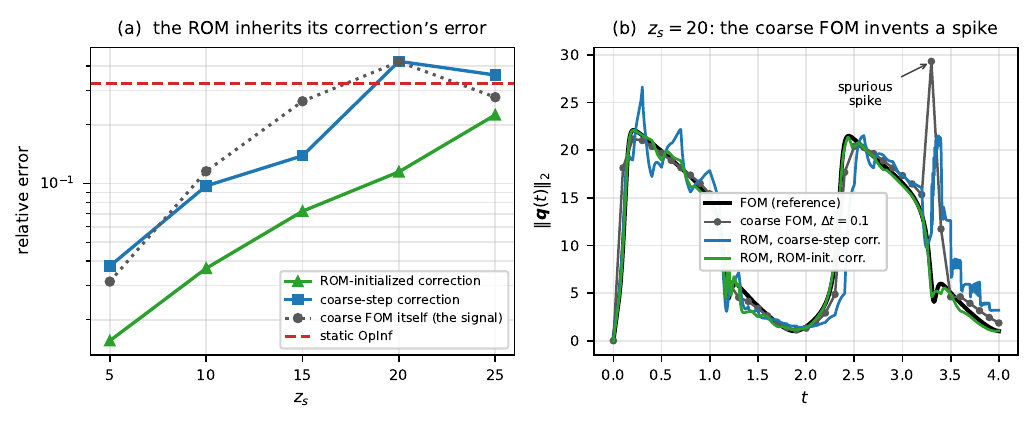}
\caption{Why the coarse-step correction fails on FitzHugh--Nagumo, for the quadratic model.
(a) Relative error of the adaptive ROM under each correction source, together with the error of
the coarse trajectory itself. The adaptive error closely tracks the quality of its correction,
and by $z_s=20$ the coarse signal is less accurate than the static ROM. The
ROM-initialized correction carries no such term, since one fine step reproduces the reference flow map. (b) The same failure in the time domain at $z_s=20$.}
\label{fig:fhn_oracle}
\end{figure}

\begin{figure}
\centering
\includegraphics[width=\textwidth]{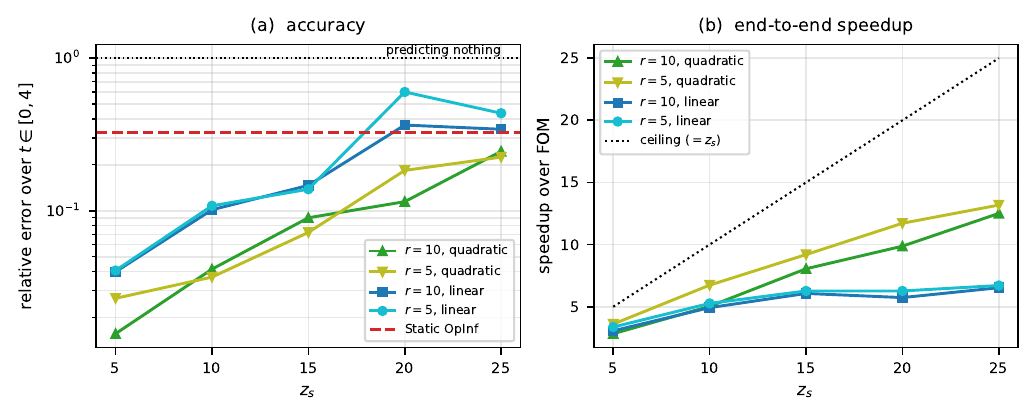}
\caption{Accuracy and speedup against the adaptation interval on FitzHugh--Nagumo. Left, relative
error against the static baseline (dashed) and against the level at which a model predicts
nothing (dotted). Right, end-to-end speedup against the $z_s$ ceiling.}
\label{fig:fhn_zs}
\end{figure}

This case also settles which correction source to prefer, and it does so in the opposite
direction from solver acceleration results in Table~\ref{tab:main}. The quadratic configurations prefer the ROM-initialized
correction and the linear ones prefer the coarse-step correction, which is a statement about
model expressiveness rather than about the corrections. A ROM-initialized step is a true
one-$\Delta t$ sample of the flow map, and only a model able to represent that map can exploit
it; the lifted quadratic model can, and the linear model cannot, so for the latter the longer
effective memory of the coarse correction is more forgiving of the misspecification.
More importantly, the coarse-step correction fails outright on this problem as $z_s$ grows, and
Figure~\ref{fig:fhn_oracle} shows why. Its step is $z_s\Delta t$, and backward Euler on this
stiff system loses accuracy well before $z_s=20$, at which point the coarse trajectory has
relative error $0.42$ and is less accurate than the static ROM it is supposed to correct. The
adaptive error tracks the quality of its correction, and the model update
cannot repair a signal this poor. The coarse solve also becomes expensive, since Newton needs more
iterations at a larger step, reaching roughly three fine steps by $z_s=25$; by
\eqref{eq:speedup} this lowers the ceiling, and the linear configurations relying on the coarse-FOM signal
saturate near
$6.5\times$ while the quadratic ones scale to $13\times$. Figure~\ref{fig:fhn_zs} shows both
effects together. The practical conclusion is that a coarse-step correction presupposes that a
$z_s$-times larger time step remains meaningful for the problem at hand, which is a real
restriction, whereas the ROM-initialized correction costs one FOM step at any $z_s$ and is
available in every setting we have examined.

\subsection{A digital twin setting}\label{ssec:twin}

All studies so far consider a simulation setting, where adaptation is driven by occasional
information from a numerical solver. We next ask whether the same framework can operate in a
digital twin setting, where the adaptive model is updated from sensor measurements of a physical
asset. To emulate this setting, we return to the forced turbulence case and treat its FOM trajectory
as the physical asset. The twin observes this trajectory at $p$ randomly selected grid points with
relative noise $\sigma$, and the resulting measurements are converted into correction states through
\eqref{eq:reconstruction}. No full-order solve is performed during online adaptation. Everything
else is unchanged, including the basis tracker, the reduced dimension, the operator update, and the
10-snapshot training window.

\begin{figure}
\centering
\includegraphics[width=0.80\textwidth]{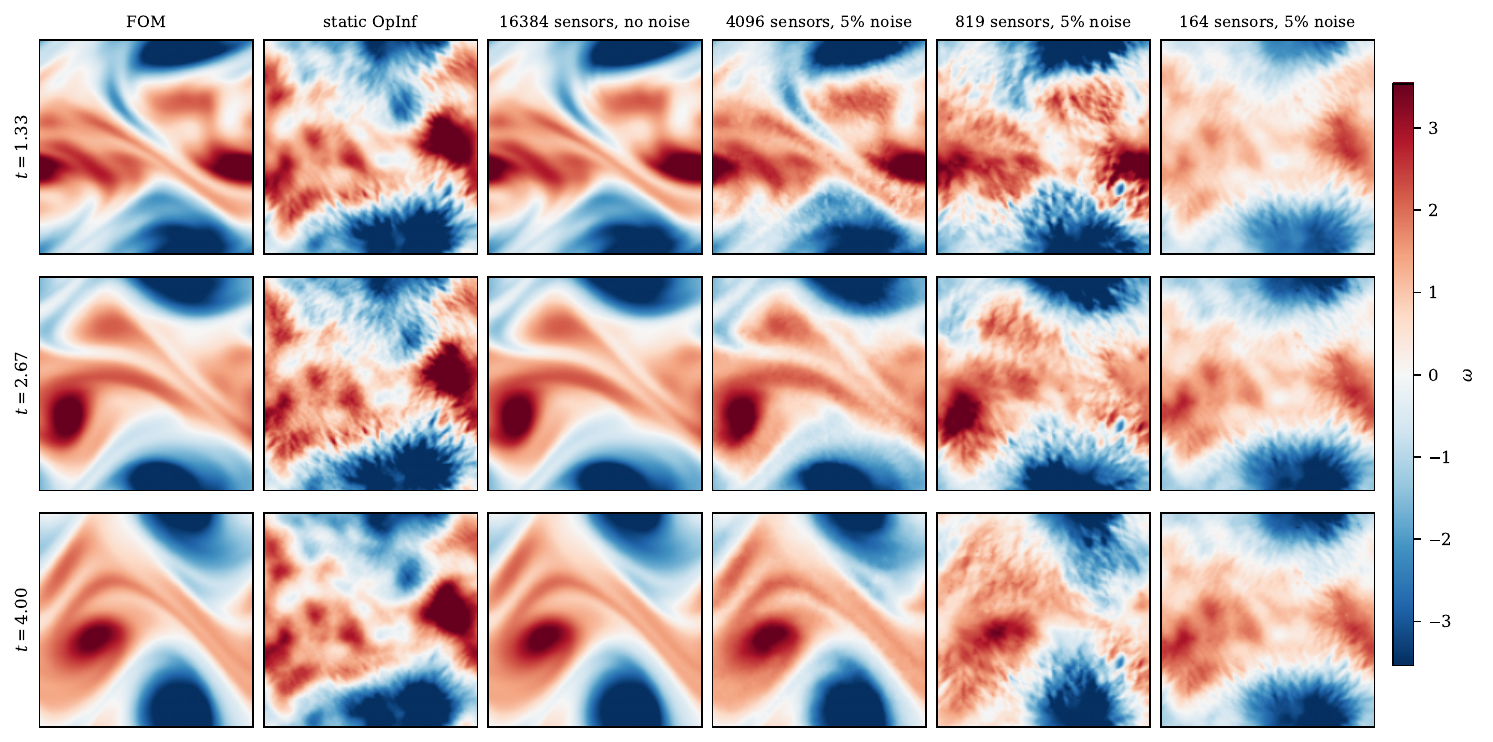}
\caption{Vorticity at three instants (rows) for the FOM, static OpInf, and the twin with a fixed
sensor array at four coverage levels (columns), at $\sigma=0.05$ except for the full-coverage
column, which is noise-free. The static model
degenerates into small-scale noise. The twin recovers the large-scale vortices down to $5\%$
coverage and loses most of the coherent structure at $1\%$, which is the
progression Table~\ref{tab:twin} reports numerically.}
\label{fig:twin_fields}
\end{figure}

\begin{figure}
\centering
\includegraphics[width=\textwidth]{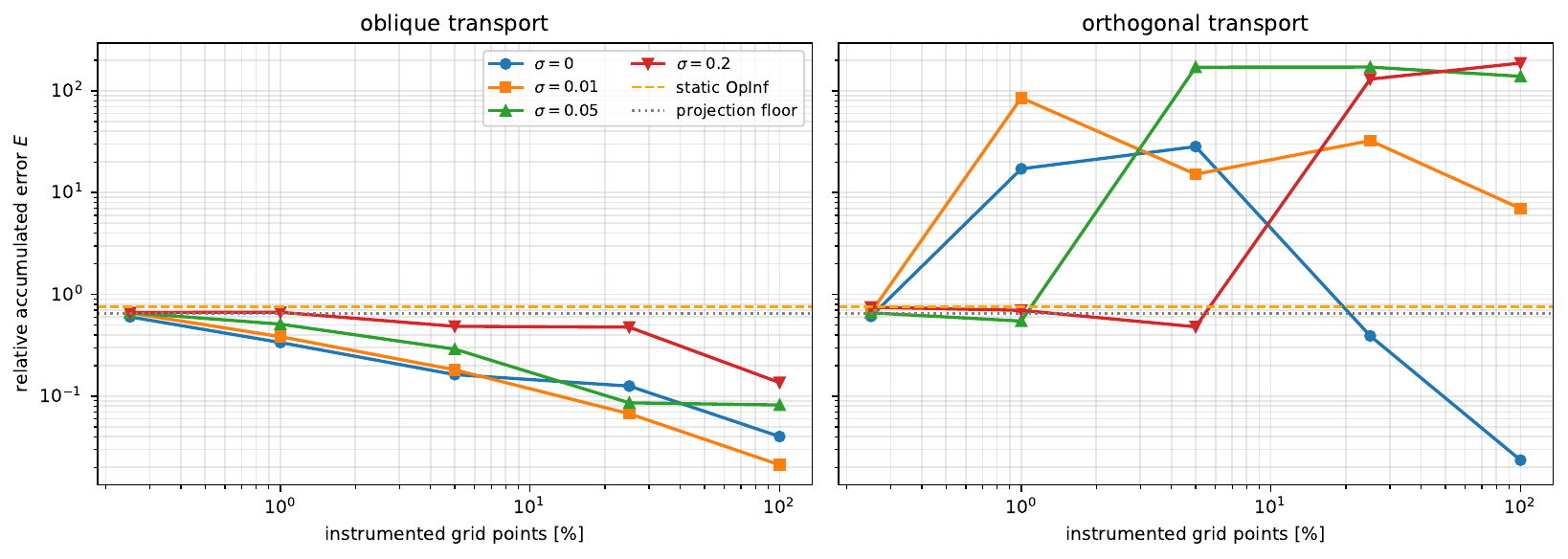}
\caption{Relative error against instrumented fraction for the two transport rules under
the sensor correction, at four noise levels, with static OpInf and the projection floor marked.
Oblique transport (left) improves as coverage grows. Orthogonal
transport (right) diverges in most scenarios, because the subspace turns strongly at every
adaptation, so $\Tmat$ is a severe contraction and the
$\Tmat^{\dagger}$ inside $\Hmat^{-1}$ in \eqref{eq:memory_data} amplifies the transported operator
and memory.}
\label{fig:twin_cov}
\end{figure}

Table~\ref{tab:twin} reports scenarios from full to very sparse instrumentation.
With adequate sensor coverage, the adaptive twin remains accurate despite measurement noise. For example, at $5\%$ noise it achieves
$E=0.0820$ with full coverage and $E=0.0861$ with $25\%$ of the grid observed, while
still delivering end-to-end speedups of $52.6\times$ and $30.7\times$, respectively.
The speedup is no longer bounded by $z_s$, since no full-order solve is performed online.
As coverage is reduced further, the error increases progressively, showing that spatial
coverage is the dominant limitation in this setting.
The method degenerates to a static ROM once coverage falls to a few tens of sensors, which
Figure~\ref{fig:twin_fields} illustrates in the fields themselves. The choice of transport matters most in this
setting. Orthogonal transport diverges in most scenarios, with errors two to three orders of magnitude
above those of oblique transport, as Figure~\ref{fig:twin_cov} shows. It is competitive only with noise-free
readings of the full field, or at low coverage where both rules stay near the projection floor. The reason is that the
sensor-driven correction turns the subspace much more than the numerical ones, with a median
principal angle of about $80^\circ$ per adaptation against $4^\circ$ to $32^\circ$ on the two-dimensional FOM-driven
cases, so $\Tmat$ is a strong contraction at every adaptation.

\begin{table}
\centering
\footnotesize
\caption{Digital twin scenarios on forced two-dimensional turbulence with a fixed sensor array,
oblique transport, square-root RLS and a ridge. Static OpInf gives $E=0.753$ and the
projection floor is $0.653$. The FOM takes $138.0$~s, re-timed in the same session so the ratios
are internally consistent, and no run performs a full-order solve. Timings are quoted at
$\sigma=0.05$.}
\label{tab:twin}
\begin{tabular*}{\tblwidth}{@{}rr rr rrrr@{}}
\toprule
& & \multicolumn{2}{c}{\textbf{Cost} ($\sigma=0.05$)} &
\multicolumn{4}{c}{\textbf{Relative error} $E$} \\
\cmidrule(lr){3-4}\cmidrule(lr){5-8}
\textbf{Sensors} & \textbf{Coverage [\%]} & \textbf{twin [s]} & \textbf{speedup}
& $\sigma=0$ & $\sigma=0.01$ & $\sigma=0.05$ & $\sigma=0.2$ \\
\midrule
16384 & 100.00 & 2.6 & 52.6 & 0.0402 & 0.0212 & 0.0820 & 0.136 \\
4096  & 25.00  & 4.5 & 30.7 & 0.126  & 0.0674 & 0.0861 & 0.477 \\
819   & 5.00   & 7.3 & 18.9 & 0.163  & 0.182  & 0.290  & 0.486 \\
164   & 1.00   & 9.4 & 14.6 & 0.337  & 0.385  & 0.511  & 0.668 \\
\bottomrule
\end{tabular*}
\end{table}

\paragraph{Resampling the sensor locations.}
A fixed array has a structural weakness at low coverage. It never observes the uninstrumented
part of the domain, so the state directions supported there remain permanently invisible to the
tracker no matter how often the array is read. The natural remedy is to redraw the locations at
random on every reading, keeping their number fixed.
Although random redrawing is an idealized sampling strategy, the underlying setting is practical
for systems with mobile or re-taskable sensors, such as drifting ocean floats and autonomous
gliders, which naturally collect measurements at changing spatial locations over time.
Because the sensor locations are redrawn randomly at each reading, performance depends on the
particular placements. We therefore evaluate each configuration on eight
placement realizations and report the median error across them. To further improve the prediction,
we can also read at every time step ($z_s=1$), since the speedup is no longer bounded by $z_s$ in this setting. We examine the effect of both choices below.

\begin{figure}
\centering
\includegraphics[width=0.70\textwidth]{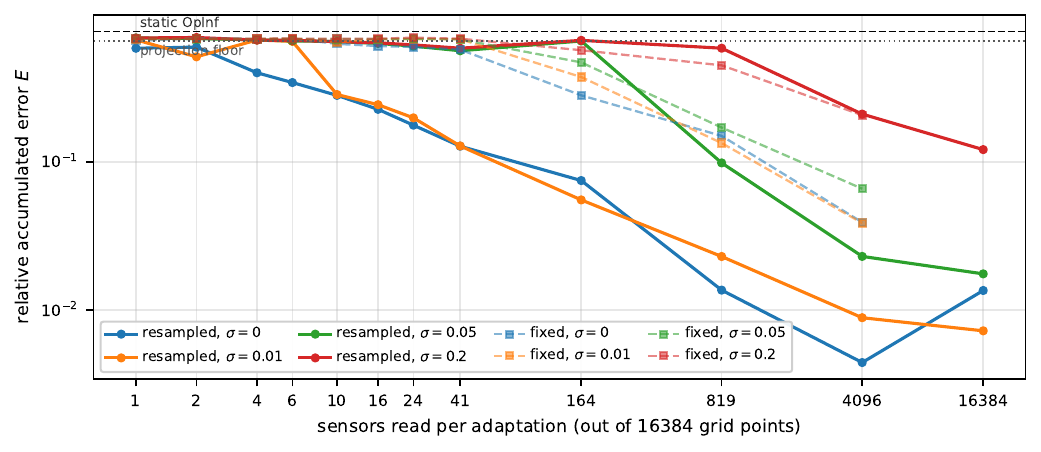}
\caption{Relative error against sensor count for arrays redrawn at every reading (solid) and for
a fixed array (dashed), at four noise levels. Both strategies read at every step, so the
comparison isolates the placement rather than the frequency. Static OpInf and the projection
floor are marked. At $\sigma\leq0.01$ the resampled curves fall two to seven times below the fixed
ones between $10$ and $164$ sensors, and the fixed array stays close to the projection floor below
$164$ sensors.}
\label{fig:twin_rot}
\end{figure}

\begin{figure}
\centering
\includegraphics[width=0.85\textwidth]{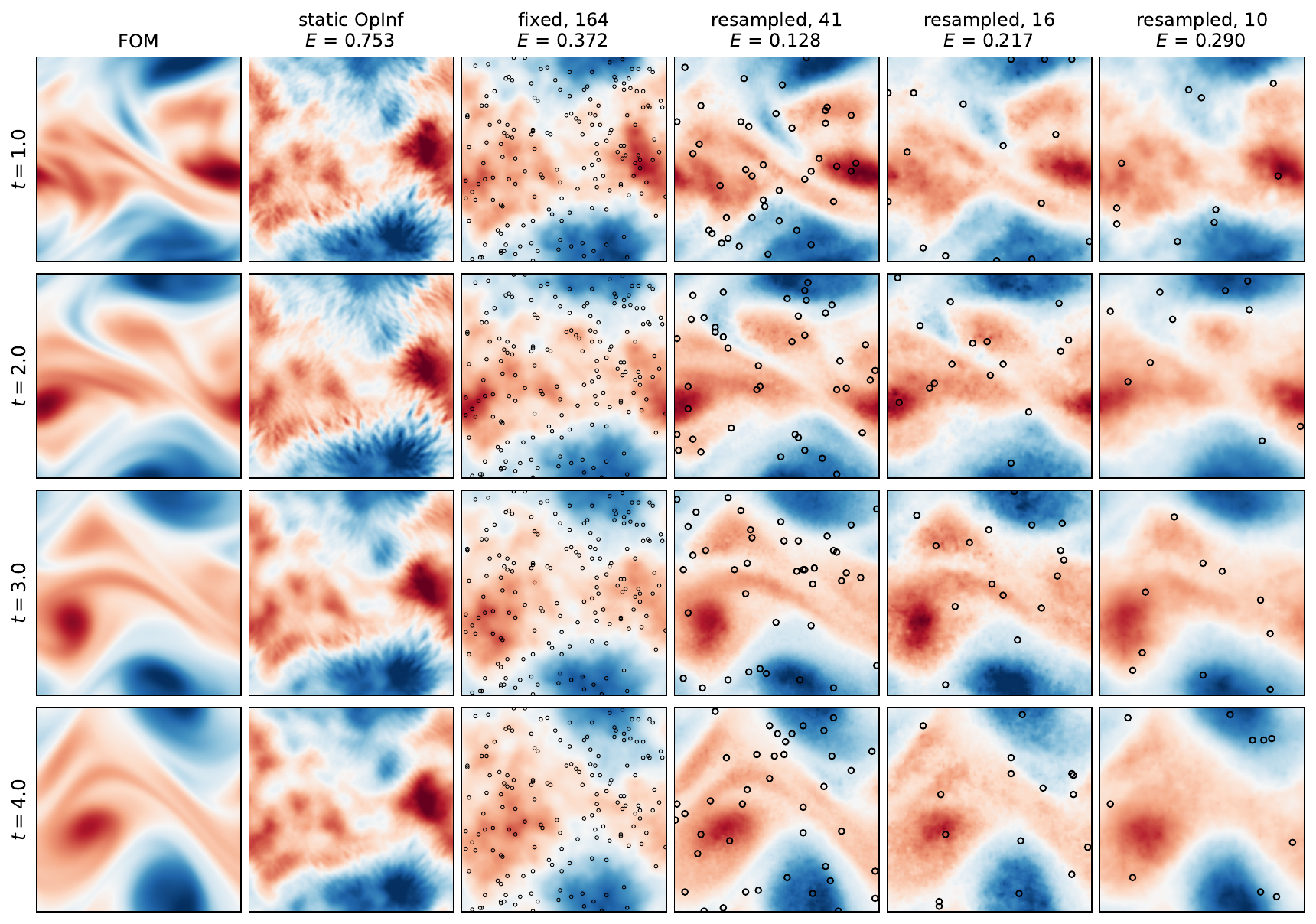}
\caption{Vorticity at four instants for the FOM, static OpInf, the twin with a fixed array of
$164$ sensors, and the twin with $41$, $16$, and $10$ resampled sensors, all at $\sigma=0.01$.
Black dots mark the locations read at the instant shown. Ten resampled sensors still recover the
large-scale structure that the static model and the fixed array both lose. The errors in the
column headings are those of the single placement realization displayed, whereas
Table~\ref{tab:twin_rot} reports medians over eight unseen placement draws, so the two differ
by the placement spread.}
\label{fig:twin_snap}
\end{figure}

Figure~\ref{fig:twin_rot} and Table~\ref{tab:twin_rot} show that changing the sensor locations
over time can substantially improve the twin when only a small number of measurements are
available. At $1\%$ noise, for example, ten resampled sensors, corresponding to only $0.061\%$
of the domain at each reading, achieve $E=0.284$, whereas a fixed array of the same size read
at the same frequency remains near the projection floor. Table~\ref{tab:twin_rot} further
shows that simply reading a fixed array more frequently provides little improvement, while
changing the sensor locations produces a much larger reduction in error. The benefit therefore
comes primarily from observing different regions of the domain over time rather than from the
increased measurement frequency.
This effect is most pronounced when the measurements are accurate. With noise-free readings,
the resampling strategy remains well below the projection floor with as few as four sensors, at $E=0.398$, while the
advantage gradually disappears as the measurements themselves become less reliable.
Figure~\ref{fig:twin_snap} shows how resampling the sensor locations helps with the prediction
in the reconstructed fields.

\begin{table}
\centering
\footnotesize
\caption{Resampled against fixed sensor arrays at $\sigma=0.01$, for four read strategies.
A resampled array redraws its locations at every reading. Reading at every step costs more
reconstructions than reading every $z_s=5$ steps, which is why the speedups differ by a
factor of about three to seven within each placement.}
\label{tab:twin_rot}
\begin{tabular*}{\tblwidth}{@{}r rr rr rr rr@{}}
\toprule
& \multicolumn{2}{c}{\textbf{resampled, every step}}
& \multicolumn{2}{c}{\textbf{resampled, every $z_s=5$}}
& \multicolumn{2}{c}{\textbf{fixed, every step}}
& \multicolumn{2}{c}{\textbf{fixed, every $z_s=5$}} \\
\cmidrule(lr){2-3}\cmidrule(lr){4-5}\cmidrule(lr){6-7}\cmidrule(lr){8-9}
\textbf{Sensors} & $E$ & \textbf{sp.} & $E$ & \textbf{sp.} & $E$ & \textbf{sp.}
& $E$ & \textbf{sp.} \\
\midrule
164 & \textbf{0.0554} & $19.3\times$ & 0.179 & $122.4\times$ & 0.372 & $19.4\times$ & 0.384 & $86.9\times$ \\
41  & \textbf{0.128}  & $16.0\times$ & 0.307 & $103.2\times$ & 0.669 & $61.4\times$ & 0.658 & $220.6\times$ \\
16  & \textbf{0.242}  & $15.0\times$ & 0.405 & $98.6\times$  & 0.669 & $62.8\times$ & 0.663 & $214.9\times$ \\
10  & \textbf{0.284}  & $14.8\times$ & 0.443 & $96.0\times$  & 0.635 & $14.8\times$ & 0.627 & $67.9\times$ \\
\bottomrule
\end{tabular*}
\end{table}

\subsection{Wall-clock time breakdown}\label{ssec:wallclock}

\begin{figure}
\centering
\includegraphics[width=0.9\textwidth]{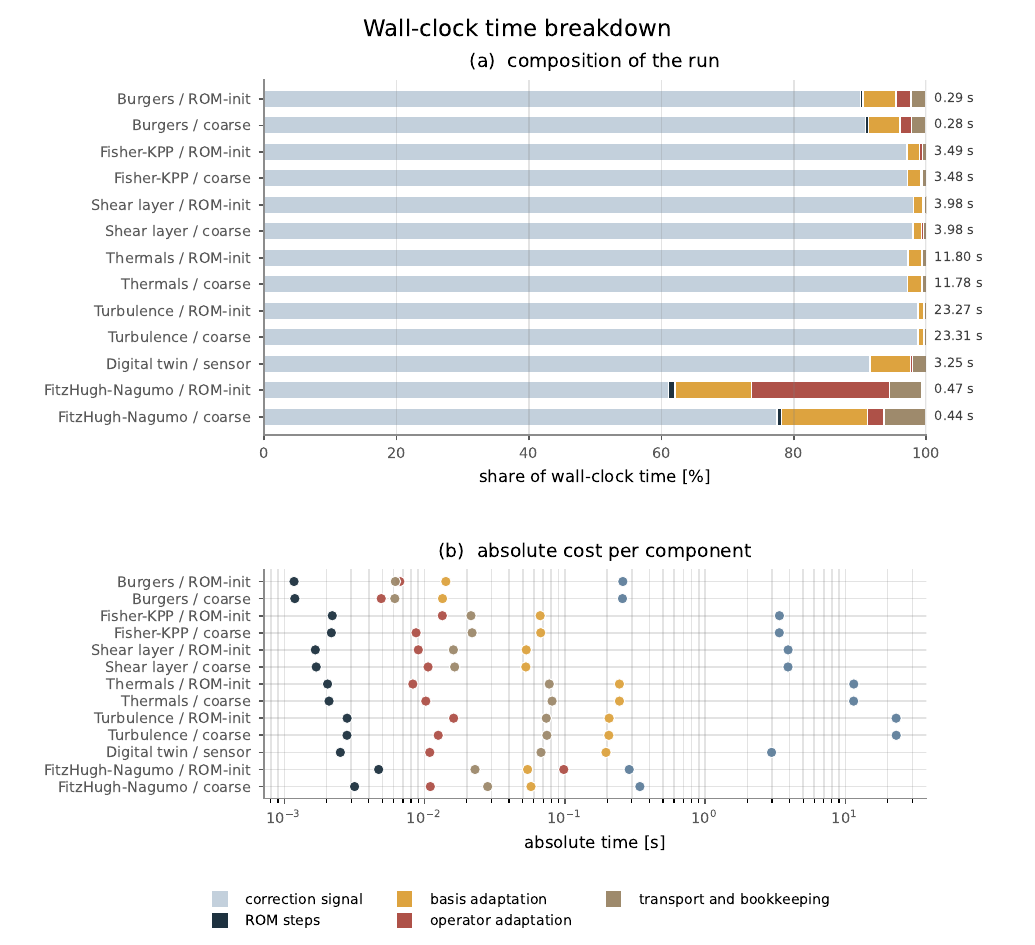}
\caption{Wall-clock decomposition of the reported configurations of every case and correction
source, all with iSVD. The buckets are the reduced steps, the correction signal,
the basis tracker, the operator update including its transport, and a residual covering the
transition matrix and the lifting and re-projection of the reduced state. (a) Composition as a share of the run, with the absolute total on the
right. (b) The same costs in seconds.}
\label{fig:wallclock}
\end{figure}

We now measure where an adaptive run actually spends its time. Every operation in
Algorithm~\ref{alg:adaptive} falls into one of five groups, and we time each of them separately.
The \emph{reduced steps} are the $K$ evaluations of $\Ohat\dvec(\av,\boldsymbol{u})$ that the
model performs between corrections. The \emph{correction signal} is whatever is needed to produce
$\qv_k^{\mathrm{corr}}$, which is one full-order solve for the two numerical sources and a sensor
read plus the reconstruction of \eqref{eq:reconstruction} for the twin. \emph{Basis adaptation}
consists of the iSVD updates. \emph{Operator adaptation} is the transport of $\Ohat$ and the
regression memory together with the RLS update that follows it. The remaining \emph{transport and
bookkeeping} group covers forming $\Tmat$, lifting the reduced state to full order, and
re-projecting it after each correction. Figure~\ref{fig:wallclock} reports these five groups for the
configurations of Table~\ref{tab:main}, for the $r=10$ FitzHugh--Nagumo models of
Table~\ref{tab:fhn} at $z_s=5$, and for the digital twin with the fixed array on $25\%$ of the
grid at $\sigma=0.05$, as a share of the run in panel~(a) and in seconds in panel~(b).

The result is consistent with what the speedup ratio in \eqref{eq:speedup} predicts. On the four two-dimensional
FOM-driven cases the correction signal alone accounts for $97.0$ to $98.7\%$ of the run, leaving
$1.3$ to $3.0\%$ for everything else. The adaptation machinery is cheap throughout, with medians of
$0.44$~ms for the tracker, $0.08$~ms for the operator update and $0.14$~ms for bookkeeping per
adaptation, since those costs depend only on $N$, $r$, and $d$. The correction signal instead
ranges over two orders of magnitude, from $1.8$ to $144$~ms, because it is one solve of the
governing equations and inherits their cost.

One configuration departs from this pattern.
FitzHugh--Nagumo spends $21\%$ of its run on the operator update under the ROM-initialized
correction because it is the only quadratic
case, at $r=10$ and therefore $d=67$ instead of $5$, so that $d^{3}\approx3\times10^{5}$ is
comparable to $Nr^{2}=1.5\times10^{5}$ for that mesh, while its one-dimensional implicit solve is
an order of magnitude cheaper than the two-dimensional ones. Both ends of the speedup ratio in \eqref{eq:speedup} move against it, which
is why it reaches $2.8\times$ rather than $5\times$ at $z_s=5$. The general
statement is that the machinery is a fixed cost of $0.2$ to $2.8$~ms per adaptation, largest for
the rising thermals at $N=24576$, negligible whenever a full-order solve is expensive, and visible
only when the solve is very cheap or the reduced model is unusually large.

\section{Concluding remarks}\label{sec:conclusions}

This work addresses a basic limitation of the classical operator inference (OpInf) method. Once an OpInf model is
trained, both its reduced subspace and its learned dynamics are kept frozen. This makes
the model inexpensive to deploy, but also ties its predictive capability to the regime represented
by the offline training data. The objective of this work is to make OpInf genuinely adaptive, so that both the
reduced subspace and the learned dynamics can continue to evolve as new information becomes
available online.

The central difficulty is that these two forms of adaptation cannot be treated independently.
Changing the basis also changes the coordinates in which the learned operator and its accumulated
regression information are expressed. We therefore formulated adaptive OpInf as a coupled
subspace-and-operator learning problem. The basis is updated from occasional correction states,
the previously learned operator and its recursive regression memory are transported into the new
representation, and the incoming information is then assimilated through recursive least squares (RLS).
Two transport rules, projecting the regression history onto the new subspace either orthogonally or obliquely, were derived for this purpose, and the numerical experiments show that oblique transport,
combined with a square-root RLS realization and regularized prediction, provides a particularly
robust default.

The numerical studies show that this framework can substantially extend the useful predictive
range of OpInf beyond its original training regime. Across five nonlinear partial differential equations, adaptation reduces
the trajectory error of static OpInf by one to two orders of magnitude while retaining
end-to-end speedups close to the prescribed correction interval. The budget-matched study
further demonstrates that this improvement cannot be attributed to the amount of available
data alone. A static model trained with the same total snapshot budget remains substantially
less accurate, highlighting the importance of acquiring information as the dynamics evolve.
The FitzHugh--Nagumo study shows that the same mechanism is useful even when static OpInf
is already capable of accurate prediction given sufficient training data. In that setting,
online adaptation recovers the dynamics missed by a shortened training window and restores
accurate prediction of the unforced second spike, nearly matching a static model trained
on a full cycle. Finally, replacing numerical corrections with noisy sensor measurements
places the framework in a digital twin setting. The resulting adaptive model remains
effective under sparse observations, and changing the sensor locations over time can
recover useful accuracy even when only a very small fraction of the domain is observed
at each reading.

When the corrections come from a full-order solver, the resulting framework is best viewed as a solver accelerator rather
than as a conventional reduced-order model. The adaptive model replaces most full-order steps with
inexpensive reduced predictions, while occasional high-fidelity corrections keep the evolving
subspace and learned dynamics aligned with the system. Its purpose is therefore not to match the
speed of a frozen surrogate, but to reduce the cost of the full-order simulation while retaining useful
predictive accuracy. The sensor-driven setting is different, since the correction information comes
from measurements rather than from additional full-order solves.

The experiments also make clear that adaptivity introduces its own design questions. The present
framework uses a fixed reduced dimension and fixed adaptation and learning parameters, and these
could instead be adjusted online according to quantities such as subspace motion, prediction error,
or transport conditioning. More systematic out-of-sample validation is also needed, together with
rank-adaptive representations, improved criteria for deciding when a correction is necessary, and
larger three-dimensional demonstrations. In sensor-driven settings, adaptive or optimized sensor
placement is another natural extension.

\section*{Acknowledgements}
A.H. and K.D. were supported by the Office of the Under Secretary of Defense
for Research and Engineering (OUSD(R\&E)) grant N00014-21-1-295. L.B.
acknowledges NSF award CCF-2331590 and ARO award W911NF-26-1-A219.

\section*{Declaration of competing interest}
The authors declare that they have no known competing financial interests or personal
relationships that could have appeared to influence the work reported in this paper.

\section*{Data availability}
The code implementing the methods of this paper, the full-order solvers of all test cases, and
the notebooks that regenerate the main results are openly available at
\url{https://github.com/APHedayat/adaptive-opinf}. All data used in this study are generated by
these solvers, so no external datasets are required.

\section*{Declaration of generative AI and AI-assisted technologies in the manuscript preparation process}
During the preparation of this work the authors used Claude (Anthropic) to improve the structure
and language of the manuscript and to assist in preparing the figures. After using this tool, the
authors reviewed and edited the content as needed and take full responsibility for the content of
the publication.

\appendix
\numberwithin{equation}{section}
\numberwithin{figure}{section}
\numberwithin{table}{section}

\section{Basis adaptation strategies}\label{app:basis}

The main text adapts the basis with iSVD (Section~\ref{ssec:basis}). This
appendix gives its update formulas together with six alternative fixed-rank subspace trackers
that we have also tested, namely Oja's rule \citep{oja1982simplified}, a one-step residual update
\citep{huang2023predictive}, GROUSE \citep{balzano2010online}, PAST/PETRELS
\citep{yang1995projection,chi2013petrels}, a windowed SVD, and the Direct method
\citep{mohaghegh2026feature}. Their results are reported in the ablation of
Appendix~\ref{app:ablation}. Let $\boldsymbol{y}:=\qv_k^{\mathrm{corr}}$ denote the correction
snapshot. The trackers differ primarily in how information from previous
corrections is retained. The iSVD and PAST/PETRELS methods retain compressed summaries of
the observed history, while the windowed SVD and Direct methods explicitly retain a recent
window of correction states. Oja's rule, the one-step update, and GROUSE respond primarily to
the newest snapshot. Their costs are compared at the end of this appendix.
Throughout this section, $\operatorname{orth}(\cdot)$ denotes orthonormalization by a thin QR factorization.

\begin{description}

\item[iSVD.]
iSVD updates both the basis and a compressed spectral summary of the snapshots
seen so far. Let $\boldsymbol{p}:=(\Phimat^{\Old})\Trans\boldsymbol{y}$ be the component of the
new snapshot in the current basis, let
$\boldsymbol{\rho}:=\boldsymbol{y}-\Phimat^{\Old}\boldsymbol{p}$ be its orthogonal residual,
and let $\rho:=\|\boldsymbol{\rho}\|_2$. The previous singular values are discounted by a
forgetting factor $\gamma\in(0,1]$ and combined with the new snapshot through the small matrix
$\boldsymbol{K}=
\left[\begin{smallmatrix}
\gamma\boldsymbol{\Sigma}^{\Old}&\boldsymbol{p}\\
0&\rho
\end{smallmatrix}\right]$.
After computing
$\boldsymbol{K}=\boldsymbol{U}_K\boldsymbol{\Sigma}^{\New}\boldsymbol{V}_K\Trans$, the
updated rank-$r$ basis is
\[
    \Phimat^{\New}
    =
    [\Phimat^{\Old},\boldsymbol{\rho}/\rho]\,
    \boldsymbol{U}_K(:,1{:}r).
\]
A thin QR factorization is then applied to keep the basis orthonormal in finite precision.
The retained singular values encode the weighted history of previously observed
snapshots, which makes the method history-aware without storing them explicitly
\citep{hedayat2026history}. The factor $\gamma$ controls basis-memory decay and
is distinct from the RLS forgetting factor used for operator adaptation.

\item[Oja's rule.]
Oja's rule is a classical streaming principal-subspace update. It takes a gradient-like step
toward the newest correction snapshot and then restores orthonormality,
\[
    \Phimat^{\New}
    =
    \operatorname{orth}\!\left(
    \Phimat^{\Old}
    +\eta\,\boldsymbol{y}
    (\boldsymbol{y}\Trans\Phimat^{\Old})
    \right),
\]
where $\eta>0$ is the learning rate \citep{oja1982simplified}. Larger values of $\eta$ make the
basis respond more strongly to the newest observation, while smaller values produce slower
changes. The method is inexpensive and requires no explicit snapshot history, but consequently
does not retain the spectral information carried by iSVD.

\item[One-step.]
The one-step method \citep{huang2023predictive} directly corrects the current basis so that it can represent the newest
correction state. Let $\av$ denote the current ROM coordinates associated with the correction
and define the residual
$\boldsymbol{\rho}:=\boldsymbol{y}-\Phimat^{\Old}\av$. The rank-one update is
\[
    \Phimat^{\New}
    =
    \operatorname{orth}\!\left(
    \Phimat^{\Old}
    +
    \frac{\boldsymbol{\rho}\av\Trans}{\av\Trans\av}
    \right).
\]
Before orthonormalization, the corrected basis maps the same coordinates $\av$ exactly to
$\boldsymbol{y}$, so the newest correction lies in the updated span. The method is therefore
highly responsive to the current snapshot, but it carries no explicit information about earlier
corrections beyond what remains in the current basis.

\begin{table}[!t]
\centering
\footnotesize
\caption{Cost of each subspace tracker per adaptation, with only dominant terms retained. $N$ is
the full-order dimension, $r$ the reduced dimension, and $w$ the window length.}
\label{tab:tracker_cost}
\begin{tabular*}{\tblwidth}{@{\extracolsep{\fill}}l l l l@{}}
\toprule
\textbf{Tracker} & \textbf{Cost per call} & \textbf{Scaling in $N$} & \textbf{Persistent storage} \\
\midrule
iSVD, Oja, One-step, GROUSE, PAST/PETRELS & $O(Nr^{2})$ & linear & $O(Nr)$ \\
Windowed SVD & $O(Nw^{2})$ & linear & $O(Nw)$ \\
Direct & $O(Nrw)$ & linear & $O(Nw)$ \\
\bottomrule
\end{tabular*}
\end{table}

\item[GROUSE.]
GROUSE updates the subspace geometrically on the Grassmann manifold
\citep{balzano2010online}. Let
$\boldsymbol{w}:=(\Phimat^{\Old})^{\dagger}\boldsymbol{y}$ be the least-squares coordinates of
the new snapshot, with projected component
$\boldsymbol{p}:=\Phimat^{\Old}\boldsymbol{w}$ and residual
$\boldsymbol{\rho}:=\boldsymbol{y}-\boldsymbol{p}$. Defining the geodesic step
$\theta:=\eta\|\boldsymbol{p}\|_2\|\boldsymbol{\rho}\|_2$, the rank-one update is
\[
    \Phimat^{\New}
    =
    \Phimat^{\Old}
    +
    \left[
    (\cos\theta-1)
    \frac{\boldsymbol{p}}{\|\boldsymbol{p}\|_2}
    +
    \sin\theta
    \frac{\boldsymbol{\rho}}{\|\boldsymbol{\rho}\|_2}
    \right]
    \frac{\boldsymbol{w}\Trans}{\|\boldsymbol{w}\|_2}.
\]
The step rotates the current subspace toward the component of the new observation that lies
outside it while preserving orthonormality in exact arithmetic. Like Oja's rule and the one-step
update, GROUSE is driven primarily by the current observation rather than by an explicitly
maintained history.

\item[PAST and PETRELS.]
PAST and PETRELS introduce memory through a recursively updated coefficient-correlation
matrix. Given coefficient vector $\boldsymbol{w}$ and inverse correlation matrix
$\boldsymbol{R}$, define
$\beta:=1+\lambda_b^{-1}\boldsymbol{w}\Trans\boldsymbol{R}\boldsymbol{w}$ and
$\boldsymbol{v}:=\lambda_b^{-1}\boldsymbol{R}\boldsymbol{w}$, where $\lambda_b$ is the
basis-memory forgetting factor. The retained memory and basis are updated through
\[
    \boldsymbol{R}^{\New}
    =
    \lambda_b^{-1}\boldsymbol{R}
    -
    \frac{\boldsymbol{v}\boldsymbol{v}\Trans}{\beta},
    \qquad
    \Phimat^{\New}
    =
    \operatorname{orth}\!\left[
    \Phimat^{\Old}
    +
    (\boldsymbol{y}-\Phimat^{\Old}\boldsymbol{w})
    (\boldsymbol{R}^{\New}\boldsymbol{w})\Trans
    \right].
\]
The distinction lies in how the coefficients are obtained. PAST uses
$\boldsymbol{w}=(\Phimat^{\Old})\Trans\boldsymbol{y}$ \citep{yang1995projection}, whereas
PETRELS uses a least-squares coefficient estimate \citep{chi2013petrels}. Both therefore retain
more temporal information than an instantaneous rank-one update without storing the full
snapshot history.
Since all correction signals in the
present study are supplied to the tracker as full states (even in the sensor measurement setting, where the full-order reconstruction is used), the least-squares coefficient estimate of PETRELS reduces to the same projection used by PAST,
so the two methods coincide in this work.

\item[Windowed SVD.]
The windowed SVD retains the most recent $w$ correction states explicitly, starting from the
training snapshots. If
$\boldsymbol{W}$ denotes the resulting snapshot matrix and
$\boldsymbol{W}=\boldsymbol{U}_W\boldsymbol{\Sigma}_W\boldsymbol{V}_W\Trans$, the basis is
recomputed as
\[
    \Phimat^{\New}=\boldsymbol{U}_W(:,1{:}r).
\]
This gives the optimal rank-$r$ POD subspace for the current window and therefore responds to
recent dynamics without carrying information from observations that have left the window. Its
main cost relative to the streaming trackers is the repeated decomposition of the full snapshot
window and the associated $O(Nw)$ storage.

\item[Direct.]
The Direct method \citep{mohaghegh2026feature} uses the same window $\boldsymbol{W}$ but updates the basis without computing
a new full SVD. The window is first represented in the current reduced coordinates through
$\boldsymbol{A}_W:=(\Phimat^{\Old})\Trans\boldsymbol{W}$. The updated basis is then
\[
    \Phimat^{\New}
    =
    \operatorname{orth}
    \left(
    \boldsymbol{W}\boldsymbol{A}_W^{\dagger}
    \right).
\]
The product $\boldsymbol{W}\boldsymbol{A}_W^{\dagger}$ constructs a full-order basis that maps
the old reduced coordinates back toward the recently observed states. The method therefore uses
explicit recent history like the windowed SVD, but obtains the new subspace through a direct
least-squares reconstruction rather than a fresh POD. Its cost is $O(Nrw)$ per adaptation and
its storage scales as $O(Nw)$.

\end{description}

\paragraph{Cost.}
Table~\ref{tab:tracker_cost} lists the cost of each tracker per adaptation, with only dominant
terms retained as in Table~\ref{tab:complexity}. Every streaming tracker forms a few products of
the $N\times r$ basis with a vector and restores orthonormality with a thin QR, so
iSVD, Oja's rule, the one-step update, GROUSE, and PAST/PETRELS all cost
$O(Nr^{2})$. The two window-based trackers can be more expensive depending on the window length
$w$, at $O(Nw^{2})$ for the windowed SVD and $O(Nrw)$ for the Direct method, and they are the
only trackers whose storage grows with the window. Every tracker is linear in $N$, so the
conclusions drawn from Table~\ref{tab:complexity} and \eqref{eq:speedup} hold whichever of them
is used.

\section{Alternative operator adaptation strategies}\label{app:refit}

The recursive RLS formulation of Section~\ref{ssec:operator_adaptation} is the primary
operator-adaptation strategy considered in this work. For comparison, we also consider three
simpler alternatives that differ in how much previously learned information they retain and how
they use the incoming correction data. These are transport only, windowed refitting, and
transport followed by refitting. Together with the four RLS variants, they form the seven
operator-update strategies compared in Appendix~\ref{app:ablation}.

\begin{description}
\item[Transport only.]
The simplest alternative updates the reduced basis and transports the learned operator into the
new representation with the orthogonal rule, but performs no subsequent regression update using the incoming correction
pair. The operator therefore follows the changing coordinates, but its learned dynamics are not
refined from new transition data. This baseline isolates the effect of transport itself from the
effect of online operator learning.

\item[Windowed refitting.]
A more direct alternative is to relearn the operator from a finite window of recent transition
data after every basis update. Let
$
\mathcal{H}_k=\{(\qv_j^{-},\qv_j^{+})\}
$
denote a window of transition pairs retained in the full-order space, and define
$
    \av_j^{\pm}:=(\Phimat^{\New})\Trans\qv_j^{\pm}.
$
The operator is then obtained from
\begin{equation}
    \Ohat^{\New}
    :=
    \arg\min_{\boldsymbol{O}}
    \sum_{j\in\mathcal{H}_k}
    \left\|\av_j^{+}-\boldsymbol{O}\dvec(\av_j^{-},\boldsymbol{u}_j)\right\|_2^2
    +
    \|\boldsymbol{\Gamma}\boldsymbol{O}\Trans\|_F^2 ,
    \label{eq:refit}
\end{equation}
where $\boldsymbol{\Gamma}$ is the regularization matrix introduced in
\eqref{eq:opinf_training}. Because the historical pairs must be expressed in the current basis,
they are retained in the full-order space and re-projected after every basis change. This avoids
transporting a regression memory, but requires $O(Nw)$ storage and $O(Nrw)$ work per
adaptation for a window of length $w$.

\item[Transport and refit.]
The third alternative combines the two ideas. The previously learned operator is first transported
into the updated basis with the orthogonal rule, producing a transported operator $\Ohat^{\mathrm{tr}}$. The windowed
regression is then centered on this transported model rather than on zero,
\begin{equation}
    \Ohat^{\New}
    :=
    \arg\min_{\boldsymbol{O}}
    \sum_{j\in\mathcal{H}_k}
    \left\|\av_j^{+}-\boldsymbol{O}\dvec(\av_j^{-},\boldsymbol{u}_j)\right\|_2^2
    +
    \left\|
    \boldsymbol{\Gamma}
    \left(\boldsymbol{O}-\Ohat^{\mathrm{tr}}\right)\Trans
    \right\|_F^2 .
    \label{eq:transport_refit}
\end{equation}
The transported operator therefore acts as a warm start or prior for the new fit, preserving
information from the previous model while allowing the recent transition window to modify it.
Like ordinary refitting, this strategy requires the full-order transition window and therefore has
the same $O(Nw)$ storage and $O(Nrw)$ per-adaptation cost.
\end{description}

These alternatives provide useful reference points for the recursive formulation. Transport only
retains the old learned dynamics without assimilating new transition information. Windowed
refitting discards the previous regression history and reconstructs the operator from recent data.
Transport and refit combines both sources of information. The ablation in Appendix~\ref{app:ablation} compares all
three against the recursive RLS strategies.

\section{Construction of the induced feature map}\label{app:H}

This appendix gives the explicit construction of the induced feature map $\Hmat$ in \eqref{eq:H},
block by block, as it is implemented in the accompanying code. The map depends only on $\Tmat$,
the polynomial degree $\ell$, and the number of inputs $m$, and is formed once per adaptation.

\paragraph{Block structure.}
A linear change of variables maps a homogeneous polynomial of degree $p$ to another homogeneous
polynomial of degree $p$. Each block of $\dvec(\Tmat\av,\boldsymbol{u})$ therefore depends only on
the block of $\dvec(\av,\boldsymbol{u})$ of the same degree. The constant is unaffected and the
input does not depend on the basis, so
\begin{equation}
    \Hmat=\mathrm{blkdiag}\big(1,\Hmat_1,\Hmat_2,\ldots,\Hmat_\ell,\boldsymbol{I}_m\big),
    \qquad
    (\Tmat\av)^{(p)}=\Hmat_p\,\av^{(p)},
    \qquad
    \Hmat_p\in\Rbb^{d_p\times d_p}.
    \label{eq:H_blocks}
\end{equation}
Constructing $\Hmat$ thus reduces to constructing each $\Hmat_p$ separately and placing it where
its block sits in \eqref{eq:features}.

\paragraph{Ordering of the monomials.}
$\Hmat_p$ is defined only once the entries of $\av^{(p)}$ are put in a fixed order, and the same
order must be used in $\dvec$ and in $\Hmat$. We label each distinct monomial of degree $p$ by a
nonincreasing multi-index $\boldsymbol{\alpha}=(\alpha_1,\ldots,\alpha_p)$ with
$r\geq\alpha_1\geq\cdots\geq\alpha_p\geq1$, write
$\av^{\boldsymbol{\alpha}}:=a_{\alpha_1}a_{\alpha_2}\cdots a_{\alpha_p}$, and list the multi-indices
in lexicographic order. For $p=2$ this gives
$\av^{(2)}=[a_1^2;\,a_2a_1;\,a_2^2;\,a_3a_1;\,a_3a_2;\,a_3^2;\,\ldots]$ with $d_2=r(r+1)/2$
entries. Any other order is equally valid as long as it is used consistently. Below, $T_{ik}$
denotes the entries of $\Tmat$.

\paragraph{Linear block.}
Since $(\Tmat\av)_i=\sum_{k}T_{ik}a_k$, the linear block is simply $\Hmat_1=\Tmat$. For a
linear-affine model this completes the construction, with
$\Hmat=\mathrm{blkdiag}(1,\Tmat,\boldsymbol{I}_m)$.

\paragraph{Quadratic block.}
The product of two entries of $\Tmat\av$ is
$(\Tmat\av)_i(\Tmat\av)_j=\sum_{k=1}^{r}\sum_{l=1}^{r}T_{ik}T_{jl}\,a_ka_l$. The double sum runs
over ordered pairs $(k,l)$, whereas $\av^{(2)}$ contains each product $a_ka_l$ only once.
Collecting the terms $(k,l)$ and $(l,k)$, which multiply the same monomial, gives the entry of
$\Hmat_2$ in the row of $(i,j)$ and the column of $(k,l)$, with $i\geq j$ and $k\geq l$,
\begin{equation}
    \big[\Hmat_2\big]_{(i,j),(k,l)}
    =
    \begin{cases}
        T_{ik}T_{jl}+T_{il}T_{jk}, & k>l,\\[2pt]
        T_{ik}T_{jk}, & k=l.
    \end{cases}
    \label{eq:H2}
\end{equation}
For $r=2$, with $\av^{(2)}=[a_1^2;\,a_2a_1;\,a_2^2]$, this gives
\[
    \Hmat_2
    =
    \begin{bmatrix}
        T_{11}^2 & 2T_{11}T_{12} & T_{12}^2\\
        T_{21}T_{11} & T_{22}T_{11}+T_{21}T_{12} & T_{22}T_{12}\\
        T_{21}^2 & 2T_{21}T_{22} & T_{22}^2
    \end{bmatrix},
\]
where, for example, the middle row expresses $(\Tmat\av)_2(\Tmat\av)_1$ in terms of the monomials
$a_1^2$, $a_2a_1$ and $a_2^2$. Each of the $d_2^2$ entries takes a fixed number of operations, so
forming $\Hmat_2$ costs $O(r^4)$, as stated in Section~\ref{ssec:cost}. Columns with $k>l$
carry two terms because compression merges the columns $(k,l)$ and $(l,k)$ of
$\Tmat\otimes\Tmat$ into one, which is why $\Hmat_2$ is not simply a submatrix of
$\Tmat\otimes\Tmat$.

\paragraph{Higher degrees.}
The same argument applies to any degree. A product of $p$ entries of $\Tmat\av$ expands as
$\prod_{q=1}^{p}(\Tmat\av)_{\alpha_q}
=\sum_{k_1,\ldots,k_p}\big(\prod_{q=1}^{p}T_{\alpha_qk_q}\big)\,a_{k_1}\cdots a_{k_p}$, and
collecting all terms that multiply the monomial $\av^{\boldsymbol{\beta}}$ gives
\begin{equation}
    \big[\Hmat_p\big]_{\boldsymbol{\alpha},\boldsymbol{\beta}}
    =
    \sum_{\boldsymbol{\kappa}\in\Pi(\boldsymbol{\beta})}\;
    \prod_{q=1}^{p}T_{\alpha_q\kappa_q},
    \label{eq:Hp}
\end{equation}
where $\Pi(\boldsymbol{\beta})$ is the set of distinct rearrangements of the multi-index
$\boldsymbol{\beta}$. For $p=2$ this set has two elements when $k>l$ and one when $k=l$, which
recovers \eqref{eq:H2}. For a cubic model it has six elements when the three indices of
$\boldsymbol{\beta}$ are distinct, three when exactly two of them coincide, and one when all three
are equal. An equivalent matrix form follows from writing
$\av^{\otimes p}=\boldsymbol{E}_p\av^{(p)}$ and $\av^{(p)}=\boldsymbol{S}_p\av^{\otimes p}$, where
the binary matrix $\boldsymbol{E}_p\in\Rbb^{r^p\times d_p}$ expands the compressed monomials into
the full Kronecker power and $\boldsymbol{S}_p\in\Rbb^{d_p\times r^p}$ selects the rows of
nonincreasing multi-indices. Then
$(\Tmat\av)^{(p)}=\boldsymbol{S}_p(\Tmat\av)^{\otimes p}
=\boldsymbol{S}_p\Tmat^{\otimes p}\boldsymbol{E}_p\,\av^{(p)}$, so
\begin{equation}
    \Hmat_p=\boldsymbol{S}_p\,\Tmat^{\otimes p}\,\boldsymbol{E}_p .
    \label{eq:Hp_kron}
\end{equation}
Both $\boldsymbol{S}_p$ and $\boldsymbol{E}_p$ depend only on $r$ and $p$ and can be built once
offline. The form \eqref{eq:Hp_kron} is the simpler one to implement, while \eqref{eq:Hp} avoids
forming the $r^p\times r^p$ matrix $\Tmat^{\otimes p}$ and is preferable when $r$ or $p$ is large.

\paragraph{Assembly and the inverse map.}
In summary, $\Hmat$ is formed at every adaptation as follows.
\begin{enumerate}
    \item Fix the order of the monomials of each degree, identical to the one used in $\dvec$.
    \item Set $\Hmat_1=\Tmat$.
    \item For $p=2,\ldots,\ell$, fill $\Hmat_p$ entrywise from \eqref{eq:Hp}, which reduces to
          \eqref{eq:H2} for $p=2$, or form it from \eqref{eq:Hp_kron}.
    \item Assemble $\Hmat$ by \eqref{eq:H_blocks}, with a leading $1$ for the constant and a
          trailing $\boldsymbol{I}_m$ for the inputs, in the block order of \eqref{eq:features}.
\end{enumerate}
Orthogonal transport also requires $\Hmat^{-1}$. Since applying $\Tmat_2$ and then $\Tmat_1$
to the reduced state induces the product of the two corresponding feature maps, the map induced
by $\Tmat^{-1}$ is the inverse of the map induced by $\Tmat$. We therefore form $\Hmat^{-1}$ by
running the same steps with $\Tmat^{\dagger}$ in place of $\Tmat$, which coincides with
$\Tmat^{-1}$ under the nonsingularity assumption of Section~\ref{ssec:operator_adaptation} and
avoids inverting a $d\times d$ matrix. A simple check of any implementation is to draw a random
$\av$ and confirm that $\dvec(\Tmat\av,\boldsymbol{u})=\Hmat\,\dvec(\av,\boldsymbol{u})$ holds to
machine precision.

\section{Exact linear analysis of operator transport}\label{app:exact_linear_transport}

We examine the two transport rules of Section~\ref{ssec:operator_adaptation} through a linear FOM,
keeping all orthogonal-complement contributions explicitly. This allows us to identify which terms
each transport retains and which are omitted in practice. Proposition~\ref{prop:transport}
gives both rules as minimizers of the transported regression problem, and this appendix asks how
well each transported operator reproduces the projected full-order dynamics. All derivations below are exact, and no
assumption is made that the state lies entirely in either reduced subspace.

Consider the linear specialization of \eqref{eq:fom}, $\qv_{k+1}=\boldsymbol{A}_{\mathrm{FOM}}\qv_k$
with $\boldsymbol{A}_{\mathrm{FOM}}\in\Rbb^{N\times N}$. Let $\Phimat^{\Old}$ and $\Phimat^{\New}$ be
the old and new orthonormal bases of rank $r$, with orthogonal complements
$\Phimat_{\perp}^{\Old}$ and $\Phimat_{\perp}^{\New}$. The same full-order state can be represented
exactly as
\begin{equation}
    \qv_k
    =\Phimat^{\Old}\av_k^{\Old}+\Phimat_{\perp}^{\Old}\av_{k,\perp}^{\Old}
    =\Phimat^{\New}\av_k^{\New}+\Phimat_{\perp}^{\New}\av_{k,\perp}^{\New} ,
    \label{eq:app_state}
\end{equation}
where neither orthogonal-complement coordinate is assumed to vanish.

\paragraph{Exact dynamics in the old basis.}
Substituting the old-basis decomposition of \eqref{eq:app_state} into the FOM and projecting onto the
old basis and its complement gives
\begin{equation}
\begin{aligned}
    \av_{k+1}^{\Old}
    &=\boldsymbol{A}^{\Old}\av_k^{\Old}+\boldsymbol{A}_{0\perp}\av_{k,\perp}^{\Old},\\
    \av_{k+1,\perp}^{\Old}
    &=\boldsymbol{A}_{\perp 0}\av_k^{\Old}+\boldsymbol{A}_{\perp\perp}\av_{k,\perp}^{\Old} ,
\end{aligned}
\label{eq:app_old_dynamics}
\end{equation}
where the four blocks are
$\boldsymbol{A}^{\Old}:=(\Phimat^{\Old})\Trans\boldsymbol{A}_{\mathrm{FOM}}\Phimat^{\Old}$,
$\boldsymbol{A}_{0\perp}:=(\Phimat^{\Old})\Trans\boldsymbol{A}_{\mathrm{FOM}}\Phimat_{\perp}^{\Old}$,
$\boldsymbol{A}_{\perp 0}:=(\Phimat_{\perp}^{\Old})\Trans\boldsymbol{A}_{\mathrm{FOM}}\Phimat^{\Old}$, and
$\boldsymbol{A}_{\perp\perp}:=(\Phimat_{\perp}^{\Old})\Trans\boldsymbol{A}_{\mathrm{FOM}}\Phimat_{\perp}^{\Old}$.
The matrix $\boldsymbol{A}^{\Old}$ is the old Galerkin operator, and the other blocks describe the
full-order dynamics involving directions outside the old subspace.

\paragraph{Exact coordinate transformation.}
To account for the orthogonal complements, we supplement the transition matrix $\Tmat$ of \eqref{eq:T}
with the blocks
$\Tmat_{0\perp}:=(\Phimat^{\New})\Trans\Phimat_{\perp}^{\Old}$,
$\Tmat_{\perp 0}:=(\Phimat_{\perp}^{\New})\Trans\Phimat^{\Old}$, and
$\Tmat_{\perp\perp}:=(\Phimat_{\perp}^{\New})\Trans\Phimat_{\perp}^{\Old}$.
The first subscript indicates the new representation and the second the old one, with $0$ denoting a
retained coordinate and $\perp$ an orthogonal-complement coordinate. Projecting the full-order state
onto the new basis gives
\begin{equation}
    \av_k^{\New}=\Tmat\av_k^{\Old}+\Tmat_{0\perp}\av_{k,\perp}^{\Old} ,
    \label{eq:app_forward}
\end{equation}
and expressing the same state in the old basis gives
\begin{equation}
    \av_k^{\Old}=\Tmat\Trans\av_k^{\New}+\Tmat_{\perp 0}\Trans\av_{k,\perp}^{\New},
    \qquad
    \av_{k,\perp}^{\Old}=\Tmat_{0\perp}\Trans\av_k^{\New}+\Tmat_{\perp\perp}\Trans\av_{k,\perp}^{\New} .
    \label{eq:app_reverse}
\end{equation}
These identities hold for any full-order state. Applying \eqref{eq:app_forward} at time $k+1$ and
substituting \eqref{eq:app_old_dynamics} gives
\begin{equation}
    \av_{k+1}^{\New}
    =\Tmat\boldsymbol{A}^{\Old}\av_k^{\Old}
    +\Tmat\boldsymbol{A}_{0\perp}\av_{k,\perp}^{\Old}
    +\Tmat_{0\perp}\boldsymbol{A}_{\perp 0}\av_k^{\Old}
    +\Tmat_{0\perp}\boldsymbol{A}_{\perp\perp}\av_{k,\perp}^{\Old} .
    \label{eq:app_common}
\end{equation}
This is the exact evolution in the new coordinates, expressed through the old operator blocks. We now
reorganize it according to each transport rule.

\paragraph{Orthogonal transport.}
Assuming $\Tmat$ is nonsingular, \eqref{eq:app_forward} gives
$\av_k^{\Old}=\Tmat^{-1}\av_k^{\New}-\Tmat^{-1}\Tmat_{0\perp}\av_{k,\perp}^{\Old}$, so applying
$\Tmat^{-1}$ alone does not generally recover the old coordinates of an arbitrary full-order state.
Substituting this into the first term of \eqref{eq:app_common} and collecting terms yields
\begin{equation}
\begin{aligned}
    \av_{k+1}^{\New}
    ={}&\underbrace{\Tmat\boldsymbol{A}^{\Old}\Tmat^{-1}\av_k^{\New}}_{\text{orthogonal-transport term}}
    +\left(\Tmat\boldsymbol{A}_{0\perp}
    -\Tmat\boldsymbol{A}^{\Old}\Tmat^{-1}\Tmat_{0\perp}\right)\av_{k,\perp}^{\Old}\\
    &+\Tmat_{0\perp}\boldsymbol{A}_{\perp 0}\av_k^{\Old}
    +\Tmat_{0\perp}\boldsymbol{A}_{\perp\perp}\av_{k,\perp}^{\Old} .
\end{aligned}
\label{eq:app_data_exact}
\end{equation}
The practical orthogonal rule retains the first term of this exact expression and replaces the
old Galerkin operator by the learned one,
\begin{equation}
    \widehat{\boldsymbol{A}}_{\mathrm{orth}}^{\New}
    =\Tmat\widehat{\boldsymbol{A}}^{\Old}\Tmat^{-1} .
    \label{eq:app_data_practical}
\end{equation}
The remaining terms in \eqref{eq:app_data_exact} are not represented by this transported operator.
They arise from the old orthogonal-complement coordinates and from full-order dynamics not captured by
the old reduced operator. Orthogonal transport closely reproduces the projected FOM evolution when these
contributions, together with the learning error of the old operator, are small. Reversing the
coordinate projection exactly does not by itself make these contributions vanish.

\paragraph{Oblique transport.}
Starting again from \eqref{eq:app_common}, we substitute the exact reverse relations
\eqref{eq:app_reverse}. Expanding and collecting the terms that multiply the new reduced coordinates
and their orthogonal complement gives
\begin{equation}
    \av_{k+1}^{\New}
    =\underbrace{\Tmat\boldsymbol{A}^{\Old}\Tmat\Trans\av_k^{\New}}_{\text{oblique-transport term}}
    +\boldsymbol{E}_{\perp}\av_k^{\New}+\boldsymbol{B}_{\perp}\av_{k,\perp}^{\New} ,
    \label{eq:app_operator_exact}
\end{equation}
with the two remaining operators
\begin{equation}
\begin{aligned}
    \boldsymbol{E}_{\perp}
    &:=\Tmat\boldsymbol{A}_{0\perp}\Tmat_{0\perp}\Trans
    +\Tmat_{0\perp}\boldsymbol{A}_{\perp 0}\Tmat\Trans
    +\Tmat_{0\perp}\boldsymbol{A}_{\perp\perp}\Tmat_{0\perp}\Trans,\\
    \boldsymbol{B}_{\perp}
    &:=\left(\Tmat\boldsymbol{A}^{\Old}+\Tmat_{0\perp}\boldsymbol{A}_{\perp 0}\right)\Tmat_{\perp 0}\Trans
    +\left(\Tmat\boldsymbol{A}_{0\perp}+\Tmat_{0\perp}\boldsymbol{A}_{\perp\perp}\right)\Tmat_{\perp\perp}\Trans .
\end{aligned}
\label{eq:app_remainders}
\end{equation}
The practical oblique rule retains the first term of \eqref{eq:app_operator_exact} and
uses the learned old operator,
\begin{equation}
    \widehat{\boldsymbol{A}}_{\mathrm{obl}}^{\New}
    =\Tmat\widehat{\boldsymbol{A}}^{\Old}\Tmat\Trans .
    \label{eq:app_operator_practical}
\end{equation}
The term $\boldsymbol{E}_{\perp}$ collects the missing contributions to the new reduced operator
involving the old orthogonal complement, while $\boldsymbol{B}_{\perp}\av_{k,\perp}^{\New}$ accounts for
the influence of the part of the full-order state outside the new subspace. Oblique transport
therefore closely reproduces the projected FOM evolution when these contributions and the learning
error of the old operator are small. In particular, small couplings between the retained and discarded
directions favor this transport, although the complement contributions need not vanish in general.

\paragraph{Relationship between the two transport rules.}
Finally, we identify how the two operators differ. Since the new basis and its orthogonal complement
form a complete orthonormal basis,
$\Phimat^{\New}(\Phimat^{\New})\Trans+\Phimat_{\perp}^{\New}(\Phimat_{\perp}^{\New})\Trans=\boldsymbol{I}$.
Multiplying on the left by $(\Phimat^{\Old})\Trans$ and on the right by $\Phimat^{\Old}$ gives
$\boldsymbol{I}=\Tmat\Trans\Tmat+\Tmat_{\perp 0}\Trans\Tmat_{\perp 0}$, and right-multiplying by
$\Tmat^{-1}$ yields
\begin{equation}
    \Tmat^{-1}=\Tmat\Trans+\Tmat_{\perp 0}\Trans\Tmat_{\perp 0}\Tmat^{-1} .
    \label{eq:app_inverse_transpose}
\end{equation}
This identity depends only on the geometry of the two subspaces. The inverse mapping is the transpose
mapping plus a term associated with the component of the old subspace lying outside the new one.
Substituting \eqref{eq:app_inverse_transpose} into \eqref{eq:app_data_practical} and using
\eqref{eq:app_operator_practical} gives
\begin{equation}
    \widehat{\boldsymbol{A}}_{\mathrm{orth}}^{\New}-\widehat{\boldsymbol{A}}_{\mathrm{obl}}^{\New}
    =\Tmat\widehat{\boldsymbol{A}}^{\Old}\Tmat_{\perp 0}\Trans\Tmat_{\perp 0}\Tmat^{-1} .
    \label{eq:app_transport_difference}
\end{equation}
The two rules therefore coincide when the old and new subspaces are identical, for which
$\Tmat_{\perp 0}=\boldsymbol{0}$ and $\Tmat^{-1}=\Tmat\Trans$. More generally, they remain close when
\eqref{eq:app_transport_difference} is small, as bounded by
\begin{equation}
    \big\|\widehat{\boldsymbol{A}}_{\mathrm{orth}}^{\New}
    -\widehat{\boldsymbol{A}}_{\mathrm{obl}}^{\New}\big\|_2
    \leq
    \|\Tmat\|_2\,\|\widehat{\boldsymbol{A}}^{\Old}\|_2\,
    \|\Tmat_{\perp 0}\|_2^2\,\|\Tmat^{-1}\|_2 .
    \label{eq:app_difference_bound}
\end{equation}
By \eqref{eq:app_difference_bound}, well-aligned subspaces favor agreement between the rules, while
substantial subspace changes can make their predictions differ considerably. Orthogonal transport carries
the learned relationship over to orthogonally projected coordinates through the inverse mapping,
whereas oblique transport avoids inverse-induced amplification. The additional term in \eqref{eq:app_transport_difference} is determined
by the old learned operator and the subspace geometry, and it is not generally equal to the missing
full-order contribution $\boldsymbol{E}_{\perp}$ in \eqref{eq:app_remainders}.

\section{Test case specifications}\label{app:cases}

All five solver-acceleration problems use $r=4$, $M=10$ training snapshots, a linear-affine
model, and $z_s=5$.
The FitzHugh--Nagumo benchmark instead begins from a more informative offline model and tests
whether adaptation can recover lost predictive accuracy across different reduced dimensions,
model structures, and adaptation intervals.
Table~\ref{tab:cases} collects the main numerical settings, while the
paragraphs that follow state the governing equations and summarize the setup of each problem.

\begin{table}
\centering
\footnotesize
\setlength{\tabcolsep}{4pt}
\caption{Numerical settings for all six test problems. The five solver-acceleration cases use
$r=4$, $M=10$ training snapshots and $z_s=5$. The FitzHugh--Nagumo benchmark uses a quadratic
model with one input and sweeps $r$ and $z_s$. The entries shown are for the shortened training
window, with the static model tuned over its rank and the floor evaluated at $r=10$. ``Static $E$'' and ``floor'' are the relative accumulated error of
static OpInf and the projection floor of the initial basis, both defined in
Section~\ref{ssec:protocol}.}
\label{tab:cases}
\begin{tabular*}{\tblwidth}{@{}l l l r l r r r r@{}}
\toprule
\textbf{Case} & \textbf{Domain} & \textbf{Grid} & $N$ & \textbf{Physical parameters}
& $\Delta t$ & \textbf{steps} & \textbf{static} $E$ & \textbf{floor} \\
\midrule
Viscous Burgers & $[0,1)$ & $1000$ & $1000$ & $\nu=10^{-2}$
 & $10^{-3}$ & $500$ & $0.466$ & $0.421$ \\
Rotating Fisher--KPP & $[0,1)^2$ & $64\times64$ & $4096$ & $\nu=10^{-3}$, $\rho=6$, $\omega=3$
 & $10^{-3}$ & $800$ & $0.782$ & $0.761$ \\
Double shear layer & $[0,2\pi)^2$ & $64\times64$ & $4096$ & $\mathrm{Re}=10^{3}$
 & $2\times10^{-2}$ & $600$ & $0.335$ & $0.305$ \\
Rising thermals & $[0,1.5)\times[0,2)$ & $96\times128$ & $24576$ & $\nu=1.5\times10^{-3}$, $\mathrm{Pr}=1$, $B=1$
 & $10^{-2}$ & $600$ & $0.983$ & $0.794$ \\
Forced turbulence & $[0,1)^2$ & $128\times128$ & $16384$ & $\nu=3\times10^{-4}$, forcing amplitude $0.1$
 & $5\times10^{-3}$ & $800$ & $0.753$ & $0.653$ \\
\midrule
FitzHugh--Nagumo & $[0,1]$ & $512\times3$ & $1536$
 & $\varepsilon=0.015$, $b=0.5$, $\gamma=2$, $c=0.05$
 & $5\times10^{-3}$ & $800$ & $0.324$ & $0.011$ \\
\bottomrule
\end{tabular*}
\end{table}

\begin{description}

\item[Viscous Burgers.]
The one-dimensional viscous Burgers equation is
\[
    \frac{\partial u}{\partial t}
    +u\frac{\partial u}{\partial x}
    =
    \nu\frac{\partial^2 u}{\partial x^2},
    \qquad x\in[0,1),
\]
with $\nu=10^{-2}$ and periodic boundary conditions. The initial condition is a Gaussian
profile of width $0.1$ that steepens into a traveling front. The FOM uses $N=1000$ points
with first-order upwinding, $\Delta t=10^{-3}$ solved by backward Euler and Newton iteration, and $500$ steps.
The static ROM is trained on $t\leq0.01$, before any appreciable steepening, giving
$E=0.466$ against a projection floor of $0.421$.

\item[Rotating Fisher--KPP.]
The governing reaction--diffusion--advection equation is
\[
    \frac{\partial u}{\partial t}
    +\boldsymbol{c}\cdot\nabla u
    =
    \nu\nabla^2u+\rho u(1-u),
    \qquad
    \boldsymbol{c}
    =
    \omega
    \left(
        -\left(y-\tfrac12\right),
        x-\tfrac12
    \right),
\]
on the periodic unit box $(x,y)\in[0,1)^2$, with $\nu=10^{-3}$, $\rho=6$, and $\omega=3$. The prescribed
velocity field produces solid-body rotation, carrying the reaction front into regions of the
domain not represented in the initial training data. The FOM uses a $64\times64$ grid,
$\Delta t=10^{-3}$ with backward Euler and Newton iterations, and $800$ steps. Static OpInf gives $E=0.782$ against a projection
floor of $0.761$.

\item[Double shear layer.]
The problem solves the incompressible Navier--Stokes equations in
vorticity--streamfunction form,
\[
    \frac{\partial\omega}{\partial t}
    +\boldsymbol{u}\cdot\nabla\omega
    =
    \nu\nabla^2\omega,
    \qquad
    \nabla^2\psi=-\omega,
    \qquad
    \boldsymbol{u}=(\psi_y,-\psi_x),
\]
on the doubly periodic box $(x,y)\in[0,2\pi)^2$ with $\nu=1/\mathrm{Re}$ and $\mathrm{Re}=10^3$. The classical double-shear-layer
initial condition rolls up into a vortex pair that subsequently merges. The FOM uses a
$64\times64$ grid, a spectral Poisson solve, and backward Euler linearized by a fixed number
of three Picard iterations with $\Delta t=2\times10^{-2}$ over $600$ steps. Static OpInf gives
$E=0.335$ against a projection floor of $0.305$.

\item[Rising thermals.]
The rising-thermal problem is governed by the two-dimensional Boussinesq equations in
vorticity--temperature form,
\[
    \frac{\partial\omega}{\partial t}
    +\boldsymbol{u}\cdot\nabla\omega
    =
    \nu\nabla^2\omega
    +
    B\frac{\partial\vartheta}{\partial x},
\]
\[
    \frac{\partial\vartheta}{\partial t}
    +\boldsymbol{u}\cdot\nabla\vartheta
    =
    \kappa\nabla^2\vartheta,
    \qquad
    \nabla^2\psi=-\omega,
    \qquad
    \mathrm{Pr}=\frac{\nu}{\kappa}=1,
\]
on the doubly periodic box $(x,y)\in[0,1.5)\times[0,2)$, with gravity acting in the
$-y$ direction.
Two initially stationary hot blobs rise, generate counter-rotating vortices, and interact.
The ROM state contains both fields,
$\qv=[\boldsymbol{\omega};\boldsymbol{\vartheta}]$, giving $N=24576$ on a
$96\times128$ grid. Temperature is scaled so that the two fields have comparable norms,
preventing vorticity from dominating the POD basis purely through its units. We use
$\nu=1.5\times10^{-3}$, $B=1$, $\Delta t=10^{-2}$, and $600$ steps. The FOM uses a spectral
Poisson solve, Crank--Nicolson for advection and buoyancy, and backward Euler for diffusion,
linearized by a fixed number of two Picard iterations per step, with both fields sharing one
sparse factorization since $\mathrm{Pr}=1$. Static OpInf gives
$E=0.983$ against a projection floor of $0.794$.

\item[Forced two-dimensional turbulence.]
This problem is adapted from the forced Navier--Stokes benchmark of the Fourier neural operator
literature \citep{li2021fourier} and is written in vorticity form as
\[
    \frac{\partial\omega}{\partial t}
    +\boldsymbol{u}\cdot\nabla\omega
    =
    \nu\nabla^2\omega+f(x,y),
\]
with
\[
    f(x,y)
    =
    0.1\left[
        \sin\bigl(2\pi(x+y)\bigr)
        +
        \cos\bigl(2\pi(x+y)\bigr)
    \right],
\]
on the unit torus $(x,y)\in[0,1)^2$ with $\nu=3\times10^{-4}$. The initial vorticity is drawn from the Gaussian random field of that
benchmark, rescaled to a root-mean-square value of $2$, and progressively
organizes into a small number of large counter-rotating vortices. The FOM uses a
$128\times128$ grid, a spectral Poisson solve, Crank--Nicolson for advection and backward Euler
for diffusion, linearized by a fixed number of two Picard iterations per step, with
$\Delta t=5\times10^{-3}$ over $800$ steps. The ten-snapshot training
window contains very little of the subsequent coherent dynamics, and static OpInf therefore
reaches $E=0.753$ against a projection floor of $0.653$.

\item[FitzHugh--Nagumo.]
The FitzHugh--Nagumo benchmark of Chaturantabut and Sorensen
\citep{chaturantabut2010nonlinear} is governed by
\[
    \varepsilon\frac{\partial s_1}{\partial t}
    =
    \varepsilon^2\frac{\partial^2s_1}{\partial x^2}
    +
    f(s_1)-s_2+c,
\]
\[
    \frac{\partial s_2}{\partial t}
    =
    b s_1-\gamma s_2+c,
    \qquad
    f(s_1)=s_1(s_1-0.1)(1-s_1),
\]
on $x\in[0,1]$, with $\varepsilon=0.015$, $b=0.5$, $\gamma=2$, and $c=0.05$.
The initial condition is zero and the system is driven by the Neumann boundary input
\[
    \partial_xs_1(0,t)=-g(t),
    \qquad
    g(t)=5\times10^4 t^3e^{-15t},
    \qquad
    \partial_xs_1(1,t)=0.
\]
The FOM uses $512$ cells per field, backward Euler with a Newton solve on the coupled stiff
system, and $\Delta t=5\times10^{-3}$ over $800$ steps. The lifted state
$[s_1;s_2;s_1^2]$ gives $N=1536$. Before the POD, $s_2$ is scaled by a factor of $5$ and the lifted
state is normalized so that its entries are of order one, while all errors are evaluated on the physical fields
$s_1$ and $s_2$. This case departs from the shared protocol of
Section~\ref{ssec:protocol} by using a quadratic model, an input operator, and a range of
ranks and adaptation intervals.

\end{description}

The shear layer, forced turbulence, and rising thermals use a fixed number of Picard iterations,
so one coarse solve of size $z_s\Delta t$ costs approximately the same as one fine step.
Burgers, Fisher--KPP, and FitzHugh--Nagumo use Newton iterations to a residual tolerance, so
the coarse solve can require more work than a fine step and the attainable speedup can fall
below $z_s$, as discussed in Section~\ref{ssec:fhn}.

\section{Ablation over basis and operator update choices}\label{app:ablation}

\begin{figure}
\centering
\includegraphics[width=\textwidth]{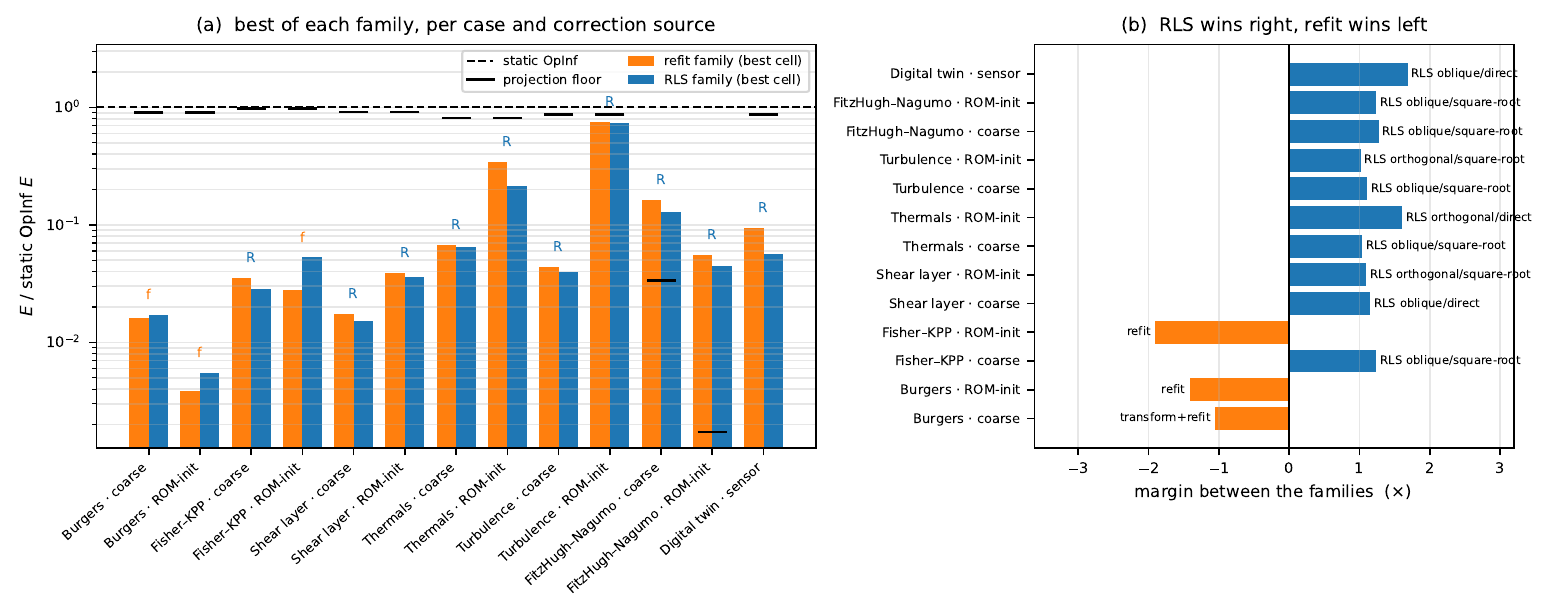}
\caption{Refit family against RLS family across all thirteen grids. (a) Best cell of each family,
normalized by the static-OpInf error of its problem; the short horizontal marks are the
projection floor and the letters above each pair record which family won. (b) Margin between the
two families, RLS to the right and refit to the left, annotated with the rule that won.}
\label{fig:abl_summary}
\end{figure}

The framework has two design axes, namely the subspace tracker and the operator update rule, and
this appendix reports a full ablation over both. Seven trackers are crossed with seven operator
rules, namely transport only, windowed refitting, transport and refit, and the four RLS variants
obtained from the two transport rules (orthogonal or oblique) and the two realizations (direct or square-root RLS). Each of the $49$ combinations is
tuned independently, and the study covers all six problems under both FOM-driven corrections plus
the digital twin under the sensor correction, giving thirteen grids and $637$ tuned combinations in
total. Figure~\ref{fig:abl_grid} shows the grids and
Figure~\ref{fig:abl_summary} compares the refit and RLS families across all of them.

Two recommendations follow, and both are robustness statements rather than claims about best
cases. The RLS family attains the grid optimum in ten of thirteen grids, and more usefully a
typical RLS cell lands at $1.31\times$ the grid optimum against $2.44\times$ for a typical refit
cell, so choosing an RLS variant without knowing which one is right costs about $31\%$ over the
optimum, against $144\%$ for the corresponding refit choice. Restricting attention to the
square-root variant of oblique transport alone, that single rule beats the entire refit family in
ten of thirteen grids at a median of $1.03\times$ the optimum and never worse than
$1.91\times$. Refitting remains preferable on Burgers under both corrections and on Fisher--KPP
under the ROM-initialized correction. A plausible reason is that refitting from re-projected
snapshots carries no memory across the basis change, so nothing is lost in transport. One caveat belongs with the recommendation,
since the worst RLS variant can be worse than the worst refit variant, at $25\times$ the grid
optimum against $13\times$ in the median over grids, which argues for fixing on oblique transport with square-root RLS
rather than treating the four RLS variants as interchangeable.

For the basis, the trackers that retain state beyond a rank-one correction, namely iSVD, the
windowed SVD, and the Direct method, never exceed $2.8\times$ the grid optimum in any of
their thirty-nine tracker and grid combinations, whereas the three rank-one trackers reach
$189\times$ over their own thirty-nine and exceed $10\times$ in ten of them. PAST/PETRELS lies in
between, with a worst case of $6.7\times$. iSVD has both the best median and the
best worst case. Oja's rule and GROUSE do take the best cell in four grids, and on the rising
thermals GROUSE beats iSVD by a factor of $2.6$ under the ROM-initialized correction, so the
rank-one trackers are not uniformly inferior. They are, however, the only ones that fail
catastrophically.
For a method intended to run unattended on a problem whose rotation behavior is not known in
advance, the history-aware trackers are the safer default.

\begin{figure}
\centering
\begin{subfigure}{\textwidth}\centering
\includegraphics[width=0.76\textwidth]{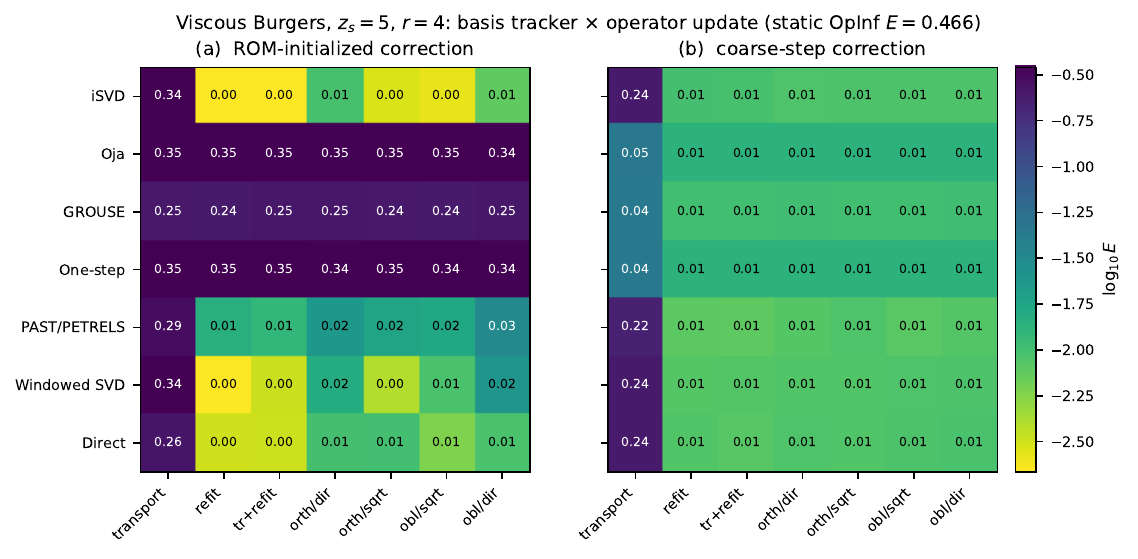}
\caption{Viscous Burgers}\end{subfigure}\\[1.5mm]
\begin{subfigure}{\textwidth}\centering
\includegraphics[width=0.76\textwidth]{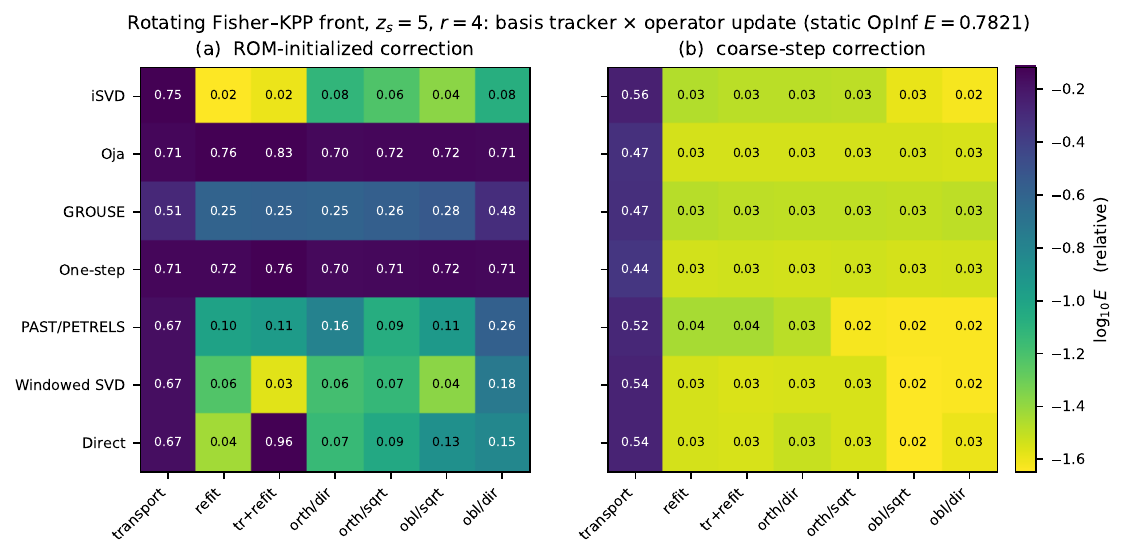}
\caption{Rotating Fisher--KPP}\end{subfigure}\\[1.5mm]
\begin{subfigure}{\textwidth}\centering
\includegraphics[width=0.76\textwidth]{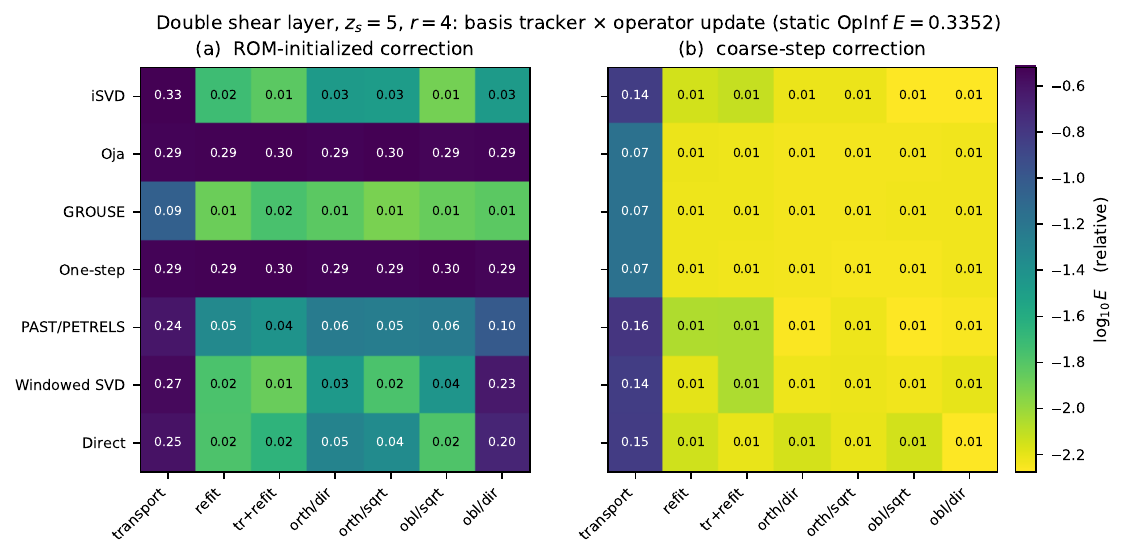}
\caption{Double shear layer}\end{subfigure}
\caption{Tuned relative error for every basis tracker and operator rule, under both correction
sources. The digital twin grid in~(f) uses the sensor correction and the FitzHugh--Nagumo
grid in~(g) a quadratic model, so neither shares the protocol of the other five. Continued on the following
two pages.}
\label{fig:abl_grid}
\end{figure}

\begin{figure}
\ContinuedFloat
\centering
\begin{subfigure}{\textwidth}\centering
\includegraphics[width=0.80\textwidth]{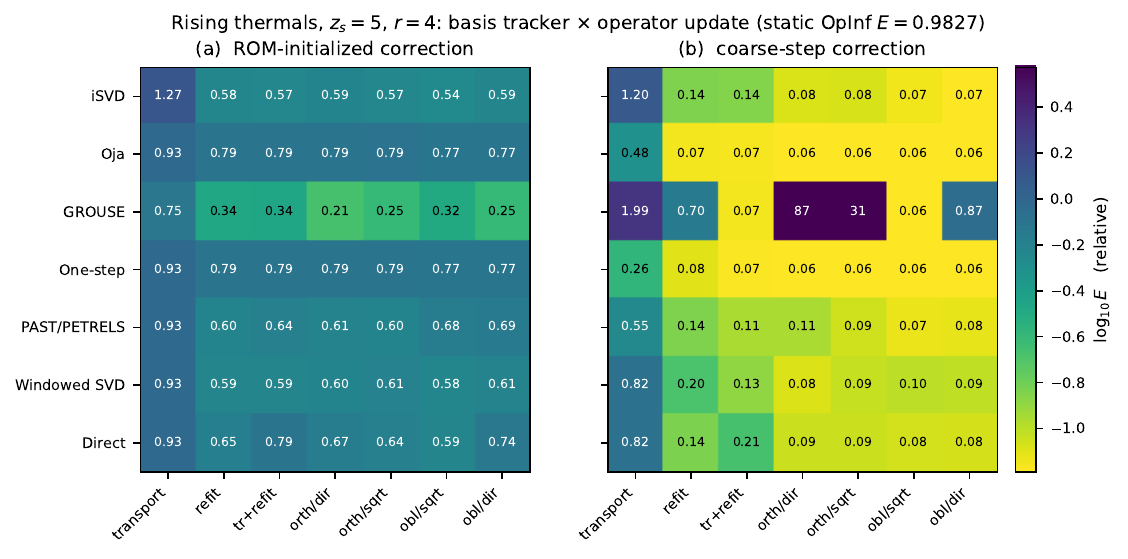}
\caption{Rising thermals}\end{subfigure}\\[2mm]
\begin{subfigure}{\textwidth}\centering
\includegraphics[width=0.80\textwidth]{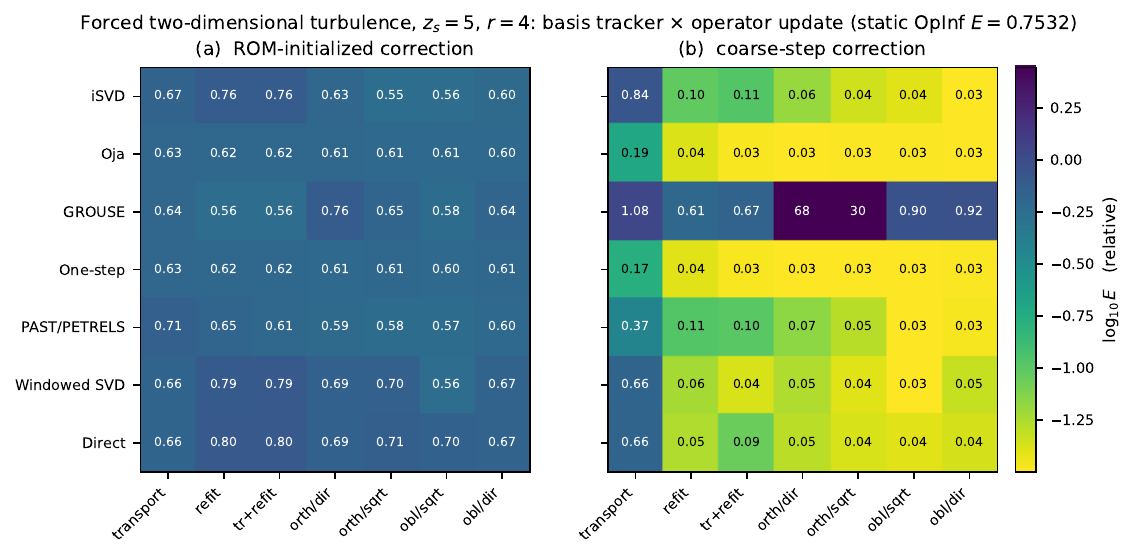}
\caption{Forced two-dimensional turbulence}\end{subfigure}
\caption[]{Tuned relative error for every basis tracker and operator rule (continued).}
\end{figure}

\begin{figure}
\ContinuedFloat
\centering
\begin{subfigure}{\textwidth}\centering
\includegraphics[width=0.80\textwidth]{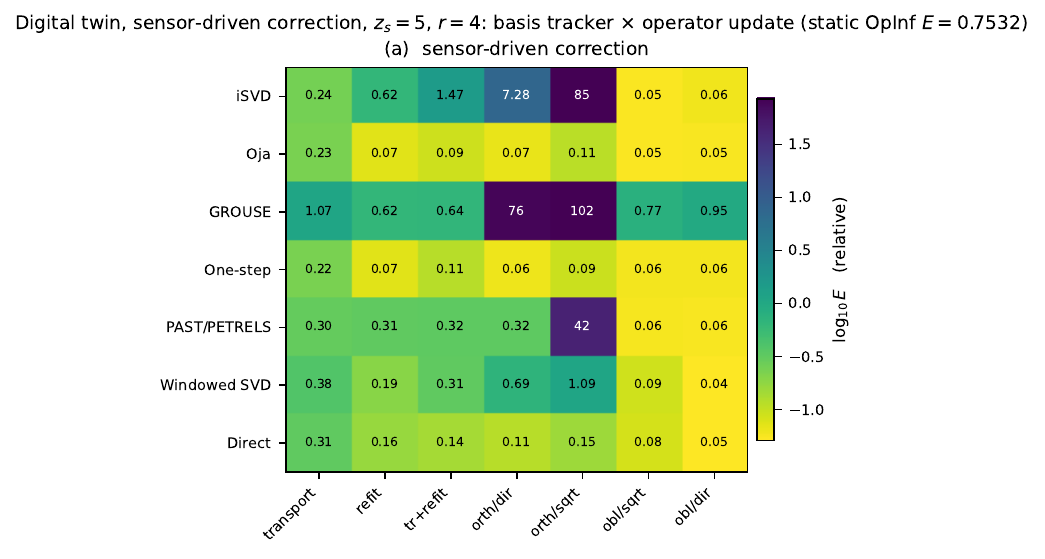}
\caption{Digital twin, sensor-driven correction}\end{subfigure}\\[2mm]
\begin{subfigure}{\textwidth}\centering
\includegraphics[width=0.80\textwidth]{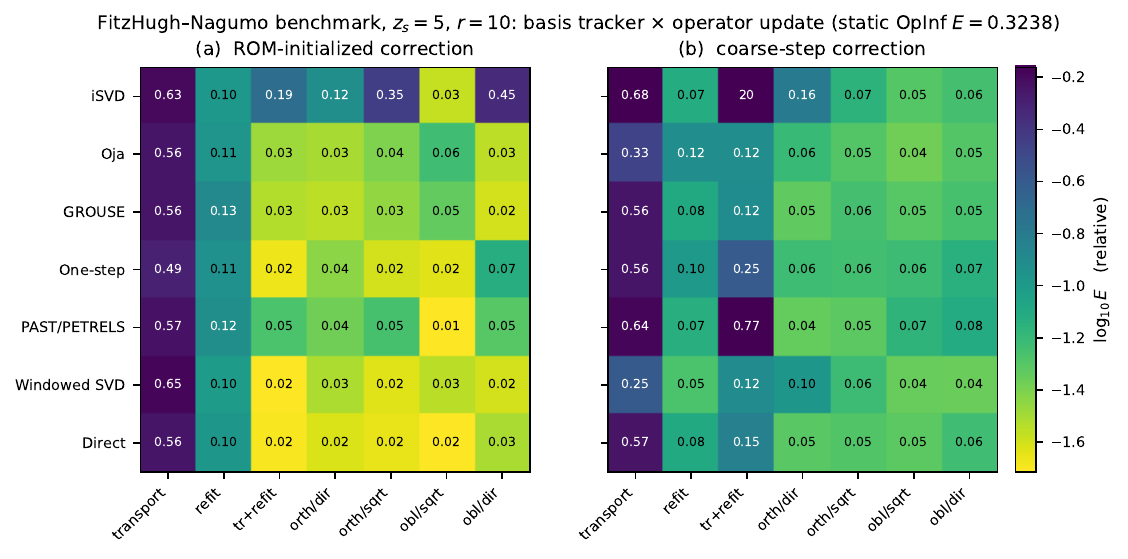}
\caption{FitzHugh--Nagumo benchmark}\end{subfigure}
\caption[]{Tuned relative error for every basis tracker and operator rule (continued).}
\end{figure}

\subsection{Sensitivity of the RLS design choices}\label{app:percase}

Table~\ref{tab:abl_per_case} reports all eight RLS configurations, obtained by crossing the
transport rule, the RLS realization and the ridge, on each of the five
solver-acceleration problems and under both correction sources, and is the sweep behind every
entry of Table~\ref{tab:main}. Alongside the tuned error it gives the $90$th percentile of the error when
all parameters are perturbed log-normally by roughly $\pm50\%$, which is the quantity that
separates configurations reaching a good optimum from configurations that can be relied upon. The
summary statistics quoted in Section~\ref{ssec:acceleration} can be read off it directly. Of the
forty direct-RLS entries, thirty-four have a $90$th percentile above $E=1$; of the forty
square-root entries, nine do. The recommended configuration, oblique transport with square-root RLS
and a ridge, is the last row of each block, and it is the only configuration whose $90$th percentile
stays below $E=1$ in all ten columns.

\begin{table}
\centering
\footnotesize
\caption{All eight RLS configurations, crossing transport rule, RLS realization and
ridge, on the five solver-acceleration problems under both correction sources. Each cell gives the tuned relative error with, in parentheses, the $90$th percentile of
the error under log-normal perturbation of all parameters by roughly $\pm50\%$; a percentile
above $E=1$ means that a tenth of the perturbed runs are worse than predicting nothing. The best
tuned entry of each column is in bold. The recommended default, oblique transport
with the square-root realization and an active ridge, is the last row of each block.}
\label{tab:abl_per_case}
\scriptsize
\setlength{\tabcolsep}{3pt}
\begin{tabular*}{\tblwidth}{@{}lll rrrrr@{}}
\toprule
\textbf{Transport} & \textbf{RLS form} & \textbf{Ridge}
& \textbf{Burgers} & \textbf{Fisher--KPP} & \textbf{Shear layer}
& \textbf{Thermals} & \textbf{Turbulence} \\
\midrule
\multicolumn{8}{@{}l}{\emph{coarse-step correction}} \\
orth & dir & no & 0.00892 (26.9) & 0.0316 (6.29) & 0.00608 (0.00862) & 0.0838 (118) & 0.0614 (114) \\
orth & dir & yes & \textbf{0.0089 (4.88)} & 0.032 (0.0407) & 0.00603 (0.00757) & 0.0915 (118) & 0.0468 (89.1) \\
orth & sqrt & no & 0.00894 (0.0236) & 0.032 (0.0382) & 0.00604 (0.00802) & 0.0813 (0.315) & 0.0353 (0.102) \\
orth & sqrt & yes & 0.00901 (0.0149) & 0.0318 (0.0385) & 0.00604 (0.00718) & 0.0835 (18) & 0.0361 (0.0803) \\
obl & dir & no & 0.00902 (0.202) & 0.0235 (18.8) & 0.00546 (0.0289) & 0.0753 (84.9) & 0.0677 (60.9) \\
obl & dir & yes & 0.00898 (2.39) & \textbf{0.0234 (14)} & 0.00565 (0.0223) & 0.0693 (35.6) & \textbf{0.034 (163)} \\
obl & sqrt & no & 0.00891 (0.0479) & 0.0234 (0.036) & 0.00526 (0.023) & 0.0685 (0.361) & 0.041 (0.603) \\
obl & sqrt & yes & 0.009 (0.0388) & 0.0235 (0.0374) & \textbf{0.00518 (0.0222)} & \textbf{0.0685 (0.324)} & 0.0441 (0.217) \\
\midrule
\multicolumn{8}{@{}l}{\emph{ROM-initialized correction}} \\
orth & dir & no & 0.0108 (172) & 0.0495 (151) & 0.0216 (315) & 0.714 (216) & 0.713 (505) \\
orth & dir & yes & 0.00928 (48.6) & 0.0512 (56.6) & 0.0244 (127) & 0.623 (329) & 0.654 (6.78) \\
orth & sqrt & no & 0.00979 (129) & 0.0558 (130) & 0.0199 (225) & 0.614 (200) & 0.861 (430) \\
orth & sqrt & yes & 0.00347 (178) & 0.0413 (0.0537) & 0.0182 (105) & 0.532 (0.587) & 0.562 (0.582) \\
obl & dir & no & 0.00597 (1.5) & 0.0853 (74.4) & 0.0456 (37.5) & 0.59 (383) & 0.633 (2.13) \\
obl & dir & yes & 0.00663 (70.6) & 0.0779 (82.8) & 0.0609 (66.6) & 0.605 (383) & 0.608 (297) \\
obl & sqrt & no & 0.00496 (0.0154) & 0.035 (0.159) & 0.0178 (0.0825) & \textbf{0.521 (0.787)} & 0.59 (20.8) \\
obl & sqrt & yes & \textbf{0.00268 (0.0331)} & \textbf{0.0183 (0.0944)} & \textbf{0.0129 (0.0315)} & 0.528 (0.991) & \textbf{0.556 (0.575)} \\
\bottomrule
\end{tabular*}
\end{table}

\subsection{What limits the basis}\label{app:basislimit}

Figure~\ref{fig:abl_basis1} explains the rows of the grids. Panel~(a) of
each case plots the final trajectory error of every tuned cell against the median relative error of
projecting the true state onto the tracked subspace. On the two-dimensional problems, the two are strongly related under the
ROM-initialized and sensor-driven corrections, with rank correlations between $0.77$ and $0.98$, which identifies
basis quality as the dominant predictor of the outcome there. Under the coarse-step correction most
trackers reach an accurate basis, so the operator rule decides more of the outcome.
Panel~(b) plots that projection error against the median principal angle the subspace turns
through per adaptation, which sorts the trackers by how far they are able to move. Panel~(c)
reports the best projection error each tracker reaches under each correction source.

The mechanism behind the flat rows is visible in panel~(c). Oja's rule, GROUSE and the one-step
update build a rank-one correction from the correction vector. Under the ROM-initialized
correction that vector is the ROM's own state advanced one step, so it lies almost entirely in
the current span, and a rank-one update built from that rotates the basis within the
span while leaving the span itself mostly unchanged. On most problems those trackers therefore turn their
subspace by about one degree or less per adaptation under that correction, and the rows of Oja's rule and the one-step update
collapse to nearly a single value. Switching to the
coarse-step correction, whose decoupled trajectory carries a several times larger out-of-span component for these trackers,
rescues them in most cases.

\subsection{Which axis is responsible}\label{app:attrib}

Because the ROM state lies in $\mathrm{span}(\Phimat)$ by construction, the error admits an exact
orthogonal split with no modeling assumption,
\begin{equation}
    \|\qv^{\mathrm{ROM}}-\qv^{\mathrm{true}}\|^{2}
    =
    \underbrace{\|\Phimat\Trans(\qv^{\mathrm{ROM}}-\qv^{\mathrm{true}})\|^{2}}_{\text{operator's share}}
    +
    \underbrace{\|(\boldsymbol{I}-\Phimat\Phimat\Trans)\qv^{\mathrm{true}}\|^{2}}_{\text{basis's share}} ,
    \label{eq:split}
\end{equation}
in which the first term is what the operator could in principle have gotten right with the basis it
was given and the second is what no operator could have recovered.
Figure~\ref{fig:abl_attrib1} applies \eqref{eq:split} to every tuned
cell. On Burgers under the ROM-initialized correction, for example, the rank-one trackers are basis-limited, with roughly $97\%$ of the squared error in the
second term, so no operator rule can help them and their rows are flat.
The history-aware trackers are operator-limited there, with only $10$ to $30\%$ of the squared error in
the basis term, which is why the spread across operator rules within those rows is an
operator effect. On the rising thermals and forced turbulence, in contrast, every tracker is basis-limited under the ROM-initialized
correction, consistent with the drift discussed in Section~\ref{ssec:acceleration}. The practical lesson is that \eqref{eq:split} is worth evaluating before either axis is
tuned, since a good operator metric says nothing about a cell whose basis is binding.

\begin{figure}
\centering
\begin{subfigure}{\textwidth}\centering
\includegraphics[width=0.855\textwidth]{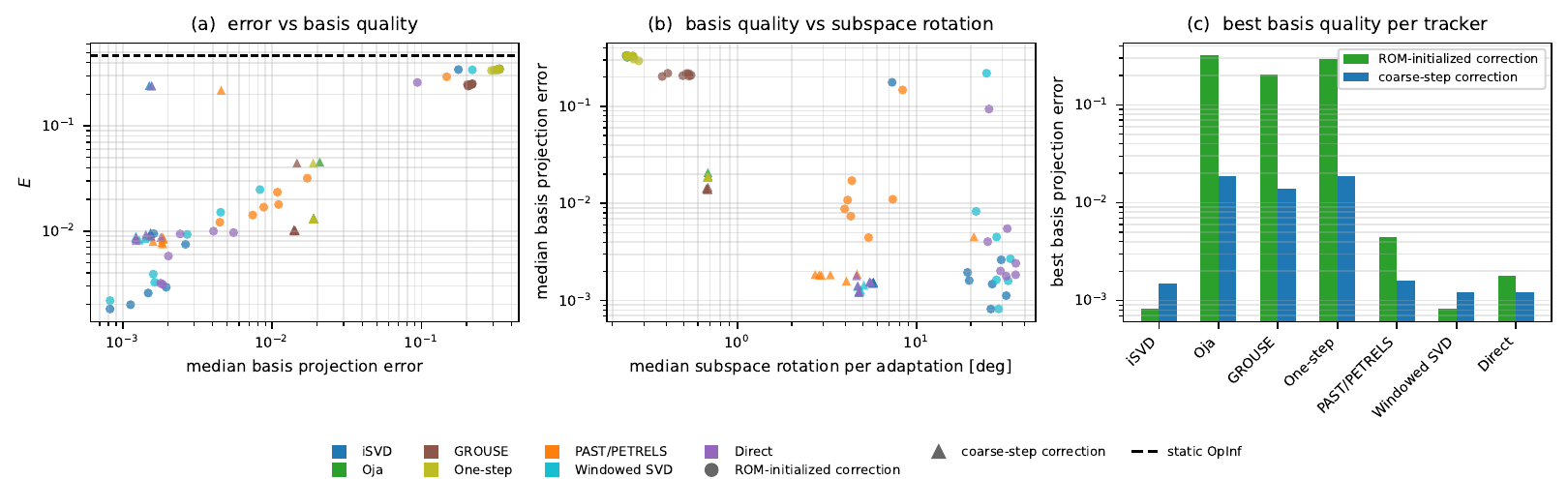}
\caption{Viscous Burgers}\end{subfigure}\\[1mm]
\begin{subfigure}{\textwidth}\centering
\includegraphics[width=0.855\textwidth]{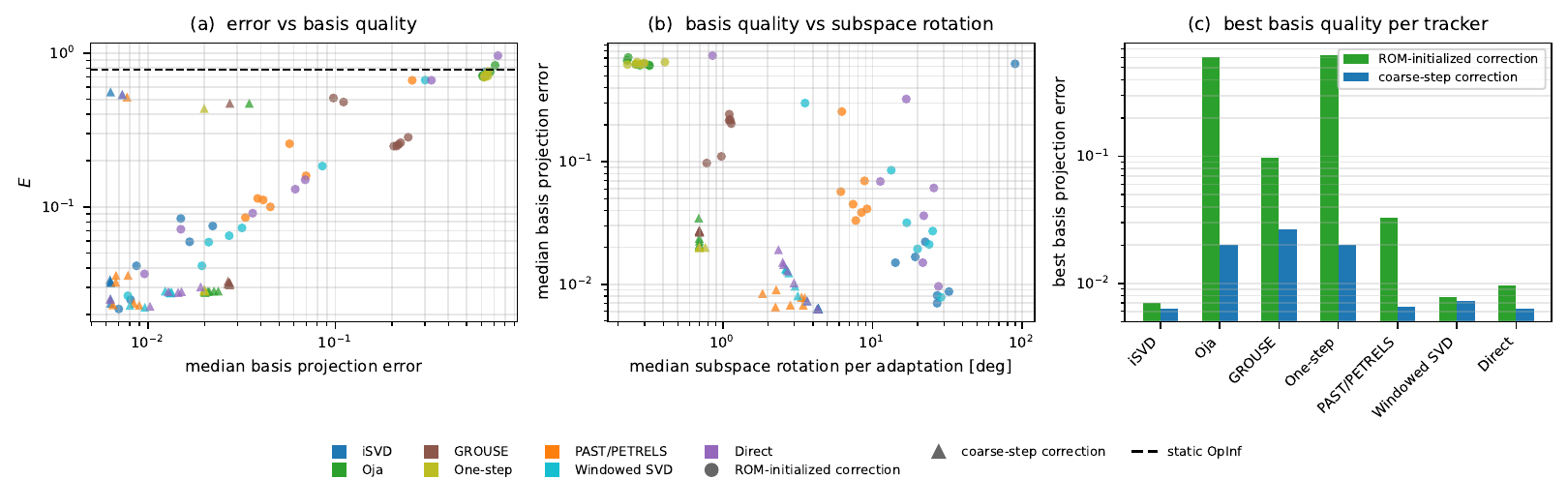}
\caption{Rotating Fisher--KPP}\end{subfigure}\\[1mm]
\begin{subfigure}{\textwidth}\centering
\includegraphics[width=0.855\textwidth]{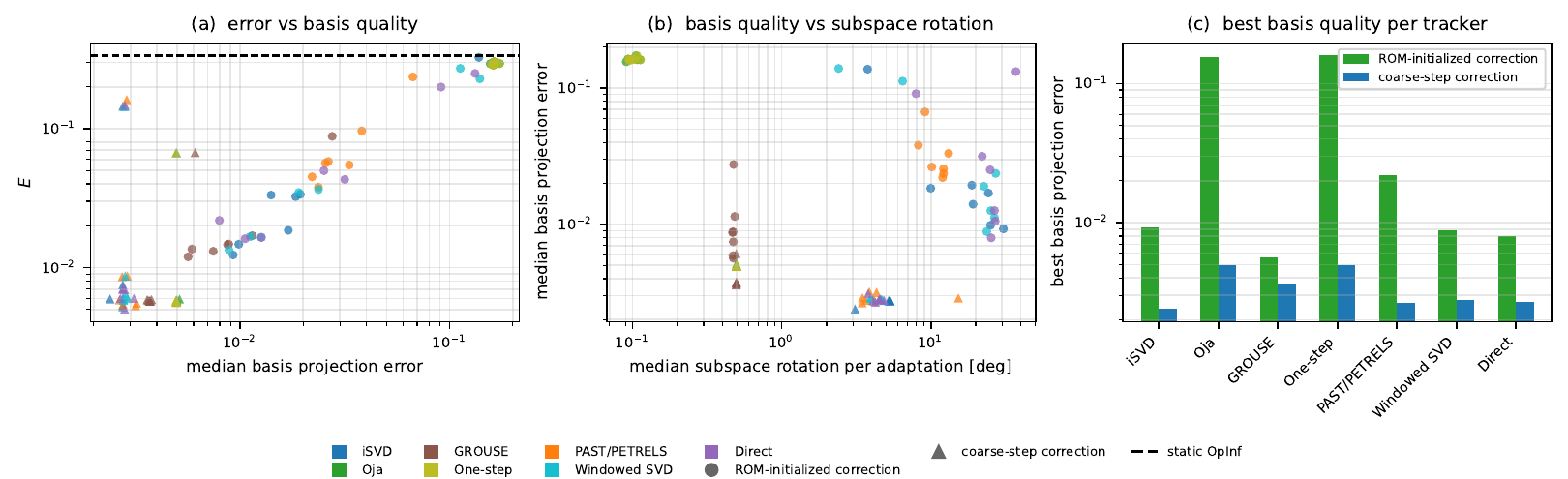}
\caption{Double shear layer}\end{subfigure}\\[1mm]
\begin{subfigure}{\textwidth}\centering
\includegraphics[width=0.855\textwidth]{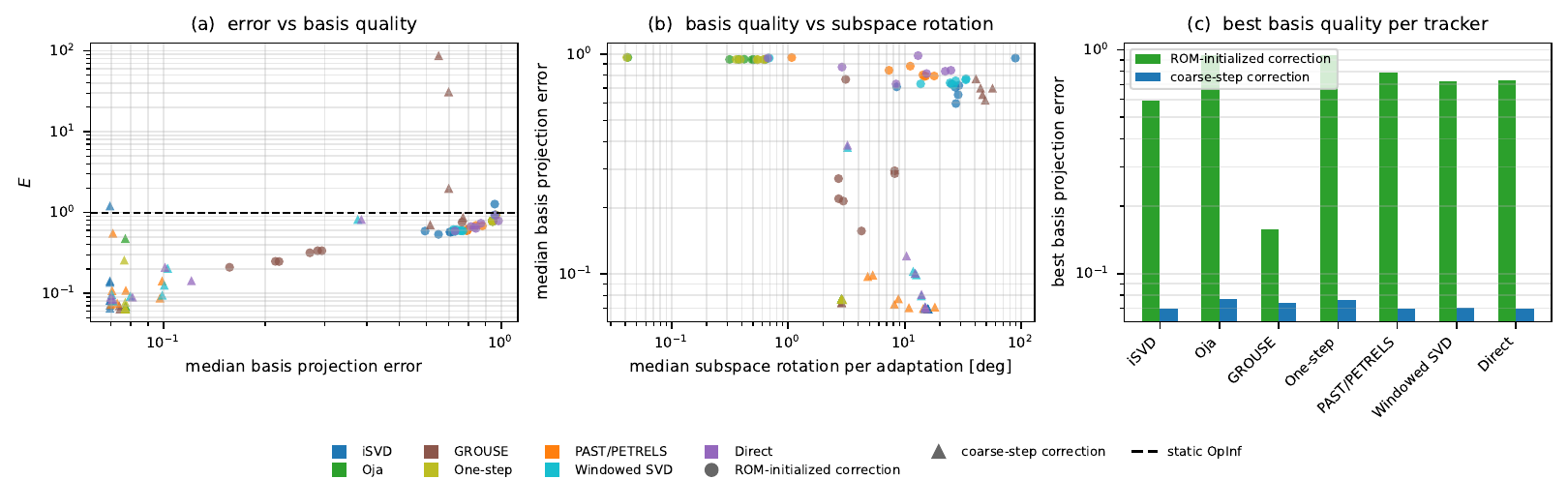}
\caption{Rising thermals}\end{subfigure}
\caption{Basis diagnostics for every tuned cell. (a) Final trajectory error against the median relative error of projecting the true state onto the tracked subspace. (b) That projection error against the median principal angle the subspace turns through per adaptation. (c) The best projection error each tracker reaches under each correction source. Color denotes the tracker, marker the correction source, and the dashed line static OpInf. Continued on the next page.}
\label{fig:abl_basis1}
\end{figure}

\begin{figure}
\ContinuedFloat
\centering
\begin{subfigure}{\textwidth}\centering
\includegraphics[width=0.855\textwidth]{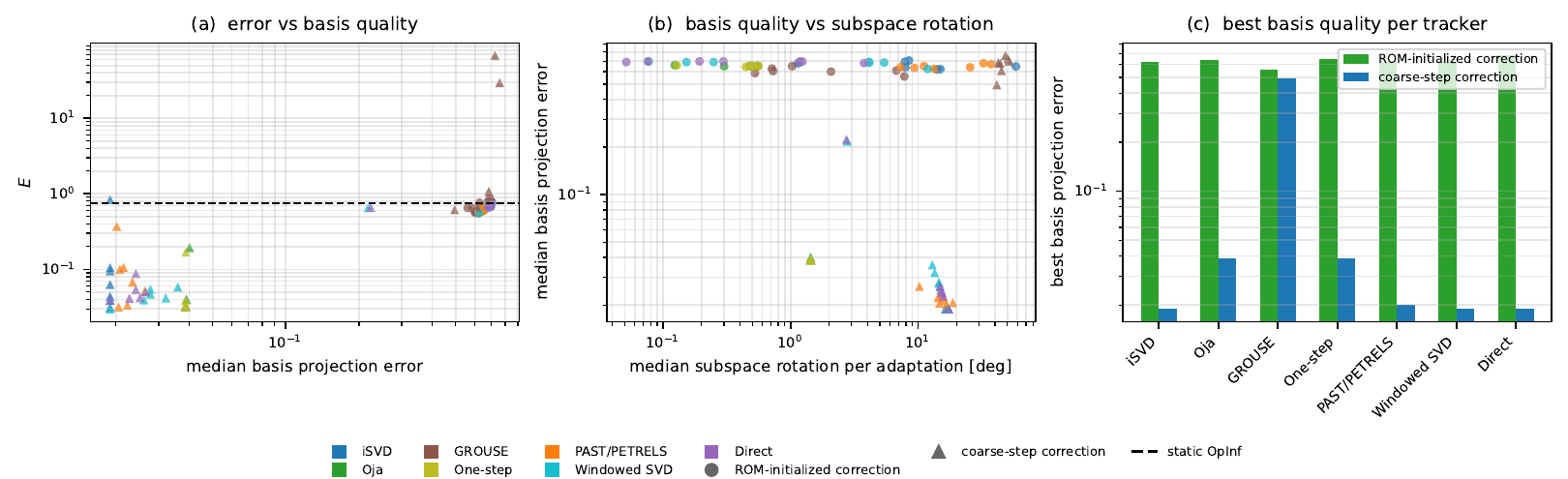}
\caption{Forced two-dimensional turbulence}\end{subfigure}\\[1mm]
\begin{subfigure}{\textwidth}\centering
\includegraphics[width=0.855\textwidth]{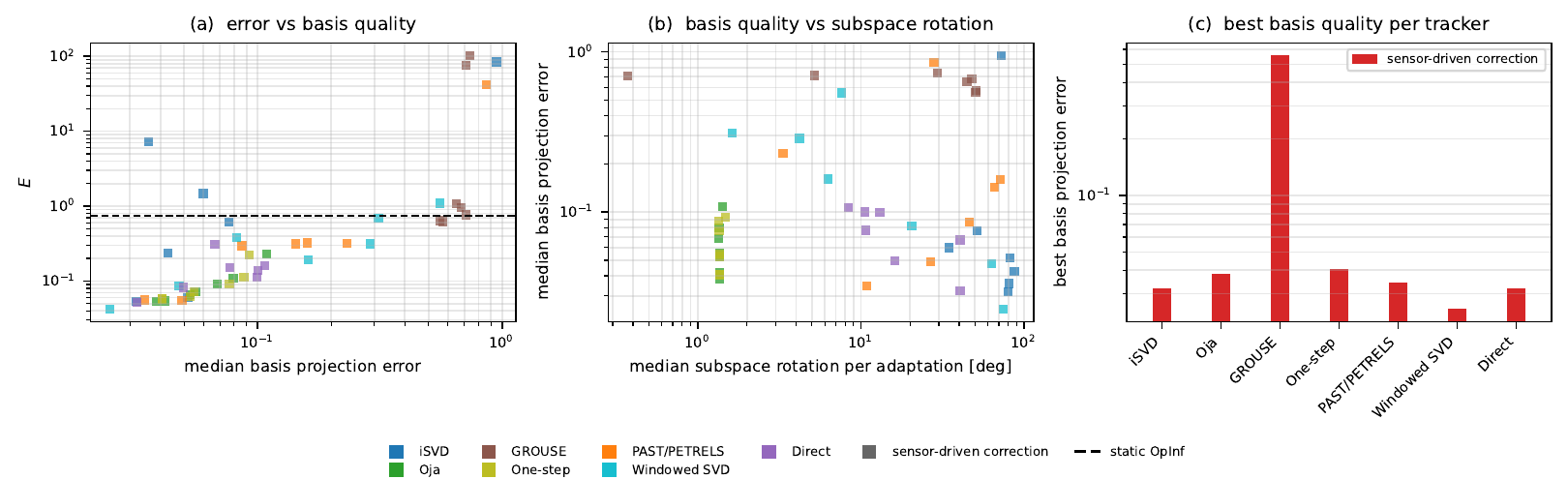}
\caption{Digital twin, sensor-driven correction}\end{subfigure}\\[1mm]
\begin{subfigure}{\textwidth}\centering
\includegraphics[width=0.855\textwidth]{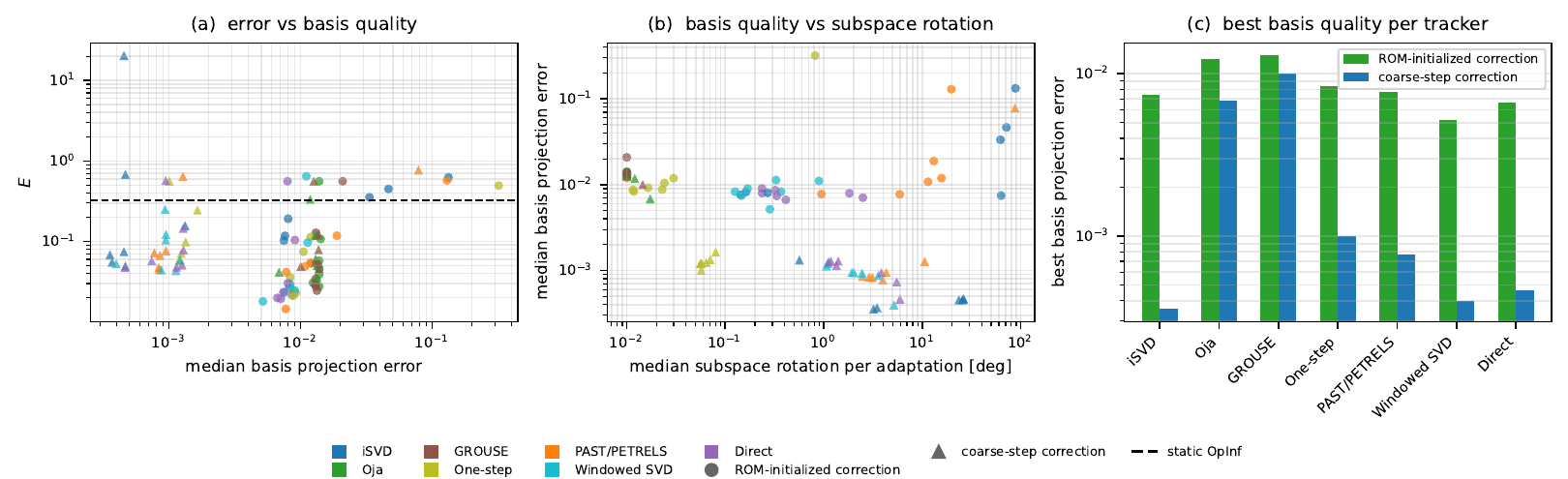}
\caption{FitzHugh--Nagumo benchmark}\end{subfigure}
\caption[]{Basis diagnostics for every tuned cell (continued).}
\end{figure}

\begin{figure}
\centering
\begin{subfigure}{\textwidth}\centering
\includegraphics[width=0.855\textwidth]{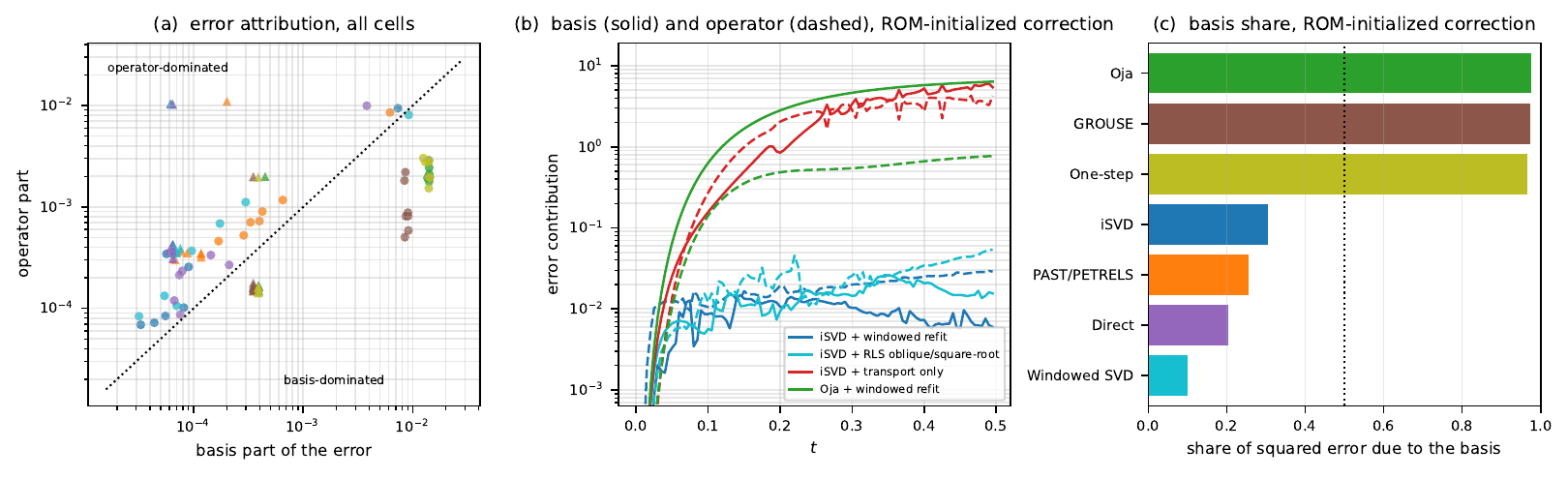}
\caption{Viscous Burgers}\end{subfigure}\\[1mm]
\begin{subfigure}{\textwidth}\centering
\includegraphics[width=0.855\textwidth]{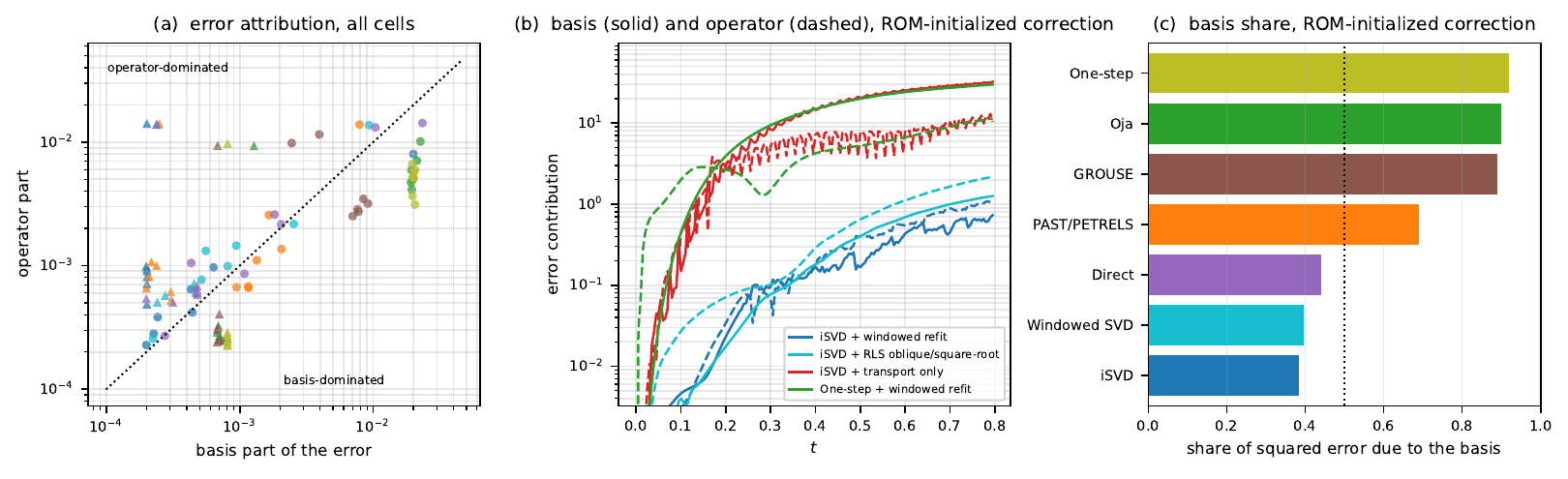}
\caption{Rotating Fisher--KPP}\end{subfigure}\\[1mm]
\begin{subfigure}{\textwidth}\centering
\includegraphics[width=0.855\textwidth]{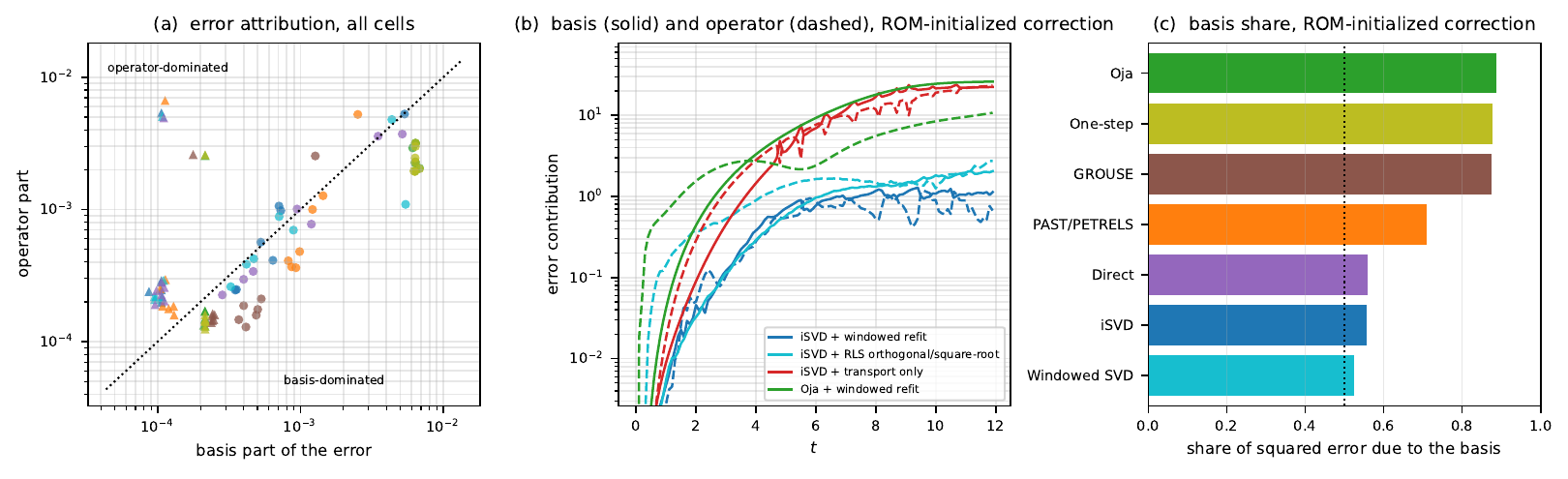}
\caption{Double shear layer}\end{subfigure}\\[1mm]
\begin{subfigure}{\textwidth}\centering
\includegraphics[width=0.855\textwidth]{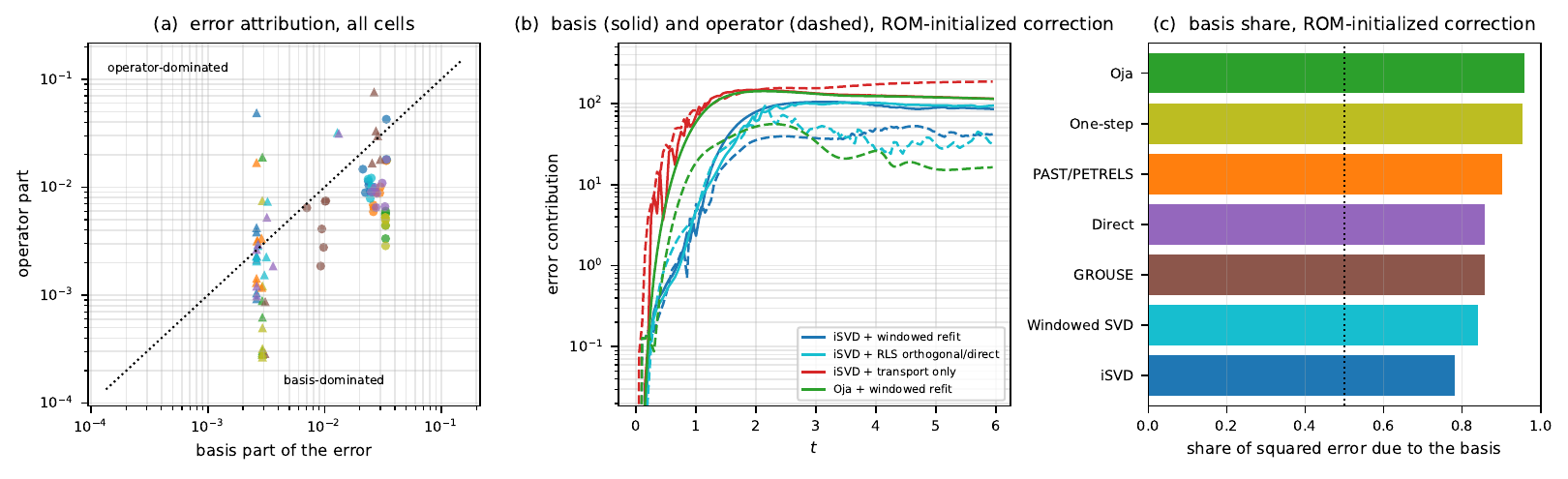}
\caption{Rising thermals}\end{subfigure}
\caption{Error attribution for every tuned cell under the exact split of \eqref{eq:split}. Cells above the diagonal in panel~(a) are limited by the operator rather than by the basis. On the first three problems the rank-one trackers sit mostly on the basis-limited side under the ROM-initialized correction, while the history-aware trackers carry a smaller basis share. (b) Basis and operator contributions over time for selected configurations. (c) Share of the squared error due to the basis for each tracker. Continued on the next page.}
\label{fig:abl_attrib1}
\end{figure}

\begin{figure}
\ContinuedFloat
\centering
\begin{subfigure}{\textwidth}\centering
\includegraphics[width=0.855\textwidth]{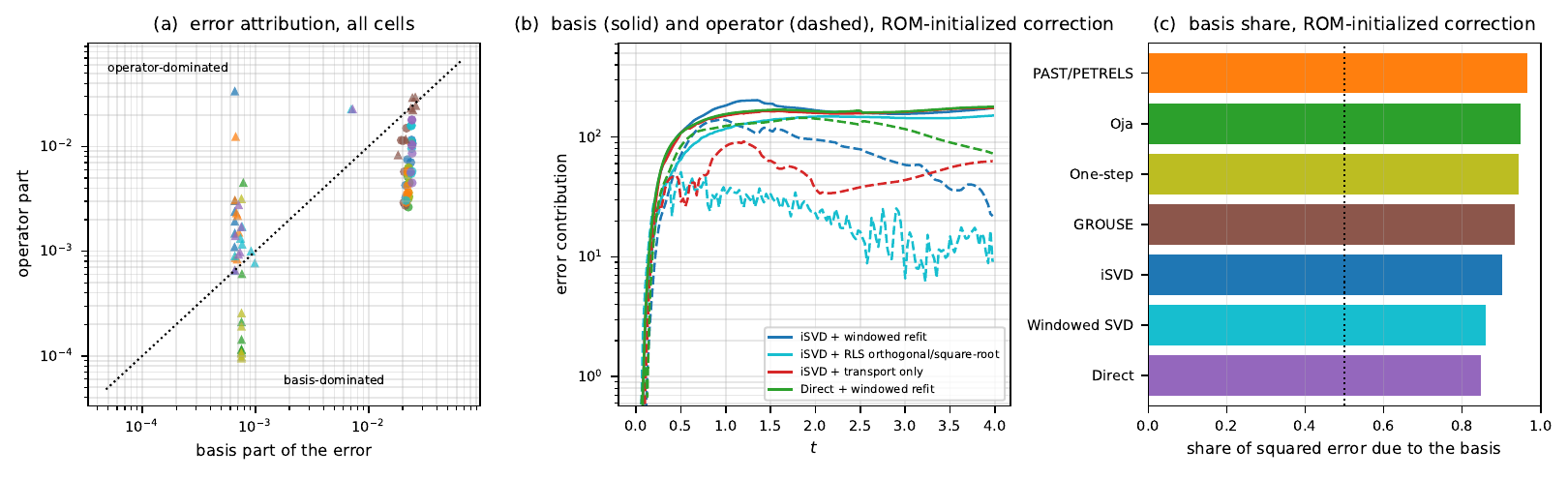}
\caption{Forced two-dimensional turbulence}\end{subfigure}\\[1mm]
\begin{subfigure}{\textwidth}\centering
\includegraphics[width=0.855\textwidth]{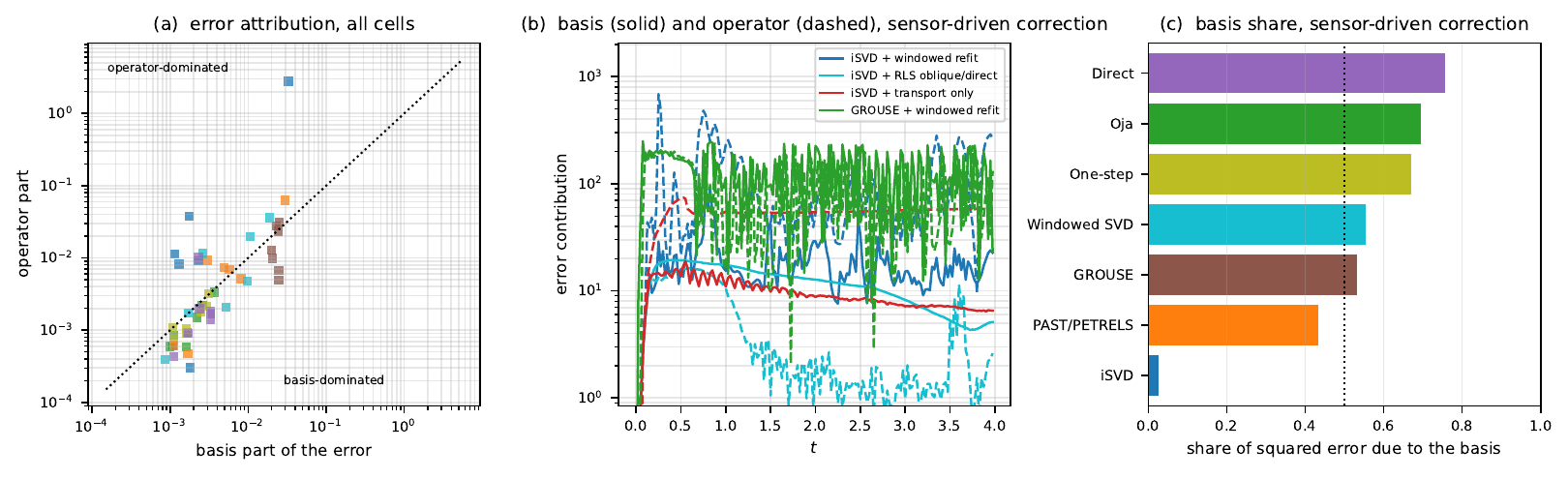}
\caption{Digital twin, sensor-driven correction}\end{subfigure}\\[1mm]
\begin{subfigure}{\textwidth}\centering
\includegraphics[width=0.855\textwidth]{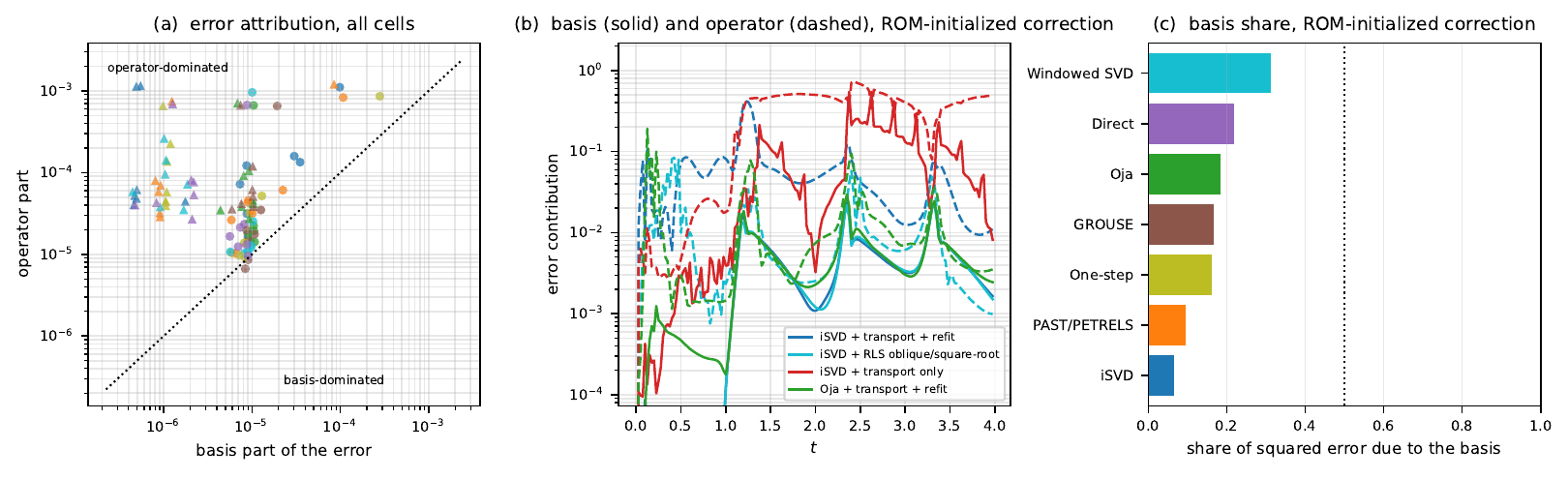}
\caption{FitzHugh--Nagumo benchmark}\end{subfigure}
\caption[]{Error attribution for every tuned cell (continued).}
\end{figure}

\clearpage
\bibliographystyle{elsarticle-num}
\bibliography{refs}

\end{document}